\documentclass[11pt]{article}

\usepackage[a4paper,margin=1in]{geometry}
\usepackage[T1]{fontenc}
\usepackage{lmodern}
\usepackage{microtype}
\usepackage{amsmath,amssymb,amsthm,mathtools}
\usepackage{enumitem}
\usepackage{hyperref}

\hypersetup{
  hidelinks,
  pdfauthor={Leonid Mytnik and Ed Perkins},
  pdfsubject={2020 Mathematics Subject Classification. Primary 60H15. Secondary 35R60, 60J35, 60J60.},
  pdfkeywords={Stochastic heat equation, space-time white noise, weak existence, uniqueness in law},
  pdftitle={Weak Well-Posedness for Stochastic Heat Equations with Degenerate Concave Diffusion Coefficients}
}

\allowdisplaybreaks
\numberwithin{equation}{section}

\newtheorem{theorem}{Theorem}[section]
\newtheorem{proposition}[theorem]{Proposition}
\newtheorem{lemma}[theorem]{Lemma}
\newtheorem{corollary}[theorem]{Corollary}
\theoremstyle{definition}
\newtheorem{assumption}[theorem]{Assumption}
\theoremstyle{remark}
\newtheorem{remark}[theorem]{Remark}

\newcommand{\T}{\mathbb T}
\newcommand{\R}{\mathbb R}
\newcommand{\N}{\mathbb N}
\newcommand{\Z}{\mathbb Z}
\newcommand{\E}{\mathbb E}
\newcommand{\Pp}{\mathbb P}
\newcommand{\1}{\mathbf 1}
\newcommand{\dd}{\,\mathrm d}
\newcommand{\cF}{\mathcal F}
\newcommand{\cL}{\mathcal L}
\newcommand{\cH}{\mathcal H}
\newcommand{\cN}{\mathcal N}
\newcommand{\Lip}{\operatorname{Lip}}
\newcommand{\ii}{\mathrm i}
\newcommand{\eps}{\varepsilon}
\newcommand{\norm}[1]{\lVert #1\rVert}
\newcommand{\abs}[1]{\lvert #1\rvert}

\title{\textbf{Weak Well-Posedness for Stochastic Heat Equations with Degenerate Concave Diffusion Coefficients}}
\author{%
  {\normalsize\itshape Communicated by}\thanks{%
    On the use of AI.
    The main idea of the proof of uniqueness in law, namely to compare
    an arbitrary weak solution with a lattice approximation by means of
    the backward equation for the approximating system, is due to
    ChatGPT (OpenAI). The mathematical arguments were developed in the
    course of extensive discussions with ChatGPT, which also assisted in
    checking the proofs, reviewing the relevant literature and preparing
    the manuscript. The authors take full responsibility for the entire
    contents of this paper.}\\[5pt]
  \begin{tabular}[t]{@{}c@{\hspace{2.5em}}c@{}}
    Leonid Mytnik & Ed Perkins\\[2pt]
    {\small Technion -- Israel Institute of Technology} &
    {\small University of British Columbia}\\[1pt]
    {\small\href{mailto:leonidm@technion.ac.il}{\texttt{leonidm@technion.ac.il}}} &
    {\small\href{mailto:perkins@math.ubc.ca}{\texttt{perkins@math.ubc.ca}}}
  \end{tabular}}
\date{}

\begin{document}
\maketitle

\begin{abstract}
Let $\T=\R/\mathbb Z$.  We consider nonnegative weak solutions, in the
probabilistic sense, of
\[
  \partial_tU=\frac12\partial_{xx}U+\sigma(U)\,\dot W
\]
on the one-dimensional torus.  We call $\sigma$ the noise coefficient and
write $A=\sigma^2$ for the diffusion coefficient.  We
assume that $A$ is finite, nondecreasing and concave, that $A(0)=0$, and that
$A$ is positive on $(0,\infty)$.  It is therefore continuous on
$(0,\infty)$, but may be discontinuous at zero.  We prove weak existence
and uniqueness in law, including both the power noise coefficient
$\sigma(r)=r^\gamma$, $0<\gamma\le1/2$, whose diffusion coefficient is
$A(r)=r^{2\gamma}$, and diffusion coefficients discontinuous at zero, such as
$A(r)=(a_*+br^\alpha)\mathbf1_{(0,\infty)}(r)$, with $a_*>0$.  The choice
$b=0$ gives a step diffusion coefficient.

Uniqueness is proved by comparing an arbitrary solution with smooth
regularized lattice diffusions and using semigroup derivative estimates
that are uniform in the lattice mesh.  Existence is obtained by compactness
from approximations with continuous diffusion coefficients.  When $A$ is
discontinuous at zero, an additional
identification argument shows that the limiting predictable bracket density
vanishes on the zero set of the solution.
\end{abstract}

\begingroup
\small
\begin{quote}
\end{quote}
\endgroup

\setcounter{tocdepth}{2}
\tableofcontents

\section{Introduction}

We study weak well-posedness for the one-dimensional stochastic heat equation
\begin{equation}\label{eq:spde-intro}
  \partial_tU(t,x)=\frac12\partial_{xx}U(t,x)
       +\sigma(U(t,x))\,\dot W(t,x),
  \qquad (t,x)\in(0,\infty)\times\T,
\end{equation}
where $\T=\mathbb R/\mathbb Z$, $\dot W$ is space-time white noise, and
$\sigma:[0,\infty)\to[0,\infty)$.  We call $\sigma$ the \emph{noise
coefficient} and write
\[
 A:=\sigma^2
\]
for the \emph{diffusion coefficient}: in every
finite-dimensional generator below, $A$ is the coefficient of the
second-order term.  All structural hypotheses are imposed on $A$, and all
solutions considered below are nonnegative.  The normalization of the
heat coefficient to $1/2$ loses no generality: a deterministic time change
reduces any positive constant heat coefficient to this case and multiplies
$A$ by a positive constant, preserving all our assumptions.

The basic motivating example is a diffusion coefficient that may be discontinuous at zero:
\begin{equation}\label{eq:motivating-jump}
 A(0)=0,\qquad A(r)=a_*+b r^\alpha\quad(r>0),
 \qquad a_*,b\ge0,\quad a_*+b>0,\quad {0<\alpha\le1}.
\end{equation}
Equivalently,
$\sigma(r)=\sqrt{a_*+br^\alpha}\,\mathbf1_{(0,\infty)}(r)$; when $b=0$,
$\sigma=\sqrt{a_*}\,\mathbf1_{(0,\infty)}$ is a step noise coefficient.
When $a_*=0$, this family gives the power coefficients
$\sigma(r)=\sqrt b\,r^{\alpha/2}$.  When $a_*>0$, the noise vanishes at zero
but remains bounded away from zero at every positive height, however small.

\begin{assumption}[Concave diffusion coefficient, possibly discontinuous at zero]\label{ass:diffusion}
We assume that $A(0)=0$, $A(r)>0$ for $r>0$, and that $A$ is finite,
nondecreasing, and concave; that is, for every $r,s\ge0$ and
$\theta\in[0,1]$,
\begin{equation}\label{eq:Jensen-concavity}
 A(\theta r+(1-\theta)s)
 \ge \theta A(r)+(1-\theta)A(s).
\end{equation}
In particular, $A$ is continuous on $(0,\infty)$, but it may have a jump
discontinuity at zero.  We write
\[
 a_*:=A(0+)=\lim_{r\downarrow0}A(r)\in[0,A(1)].
\]
If $a_*=0$, the noise coefficient $\sigma=\sqrt A$ is continuous at
zero.  If $a_*>0$, then $\sigma(0)=0$ but
$\lim_{r\downarrow0}\sigma(r)=\sqrt{a_*}$, so the noise coefficient is
discontinuous there.
\end{assumption}

Write $C_+(\T)=\{f\in C(\T):f\ge0\}$.  Let $p_t$ be the heat kernel on
$\T$ for $\frac12\partial_{xx}$ and let $S_t$ be the associated semigroup.

For $u_0\in C_+(\T)$, a nonnegative \emph{weak solution} of
\eqref{eq:spde-intro} consists of a filtered probability space carrying a
space-time white noise $W$ relative to the filtration and a predictable
process with continuous paths
\[
 U\in C([0,\infty),C_+(\T))
\]
such that, for every $T<\infty$,
\[
 \int_0^T\int_\T \sigma(U_s(x))^2\,\dd x\,\dd s<\infty
 \qquad\text{almost surely},
\]
and, on one event of probability one, the jointly continuous version of the
stochastic convolution satisfies
\begin{equation}\label{eq:mild}
 U_t(x)=S_tu_0(x)+\int_0^t\int_\T p_{t-s}(x-y)
 \sigma(U_s(y))\,W(\dd s,\dd y)
\end{equation}
for every $t\ge0$ and $x\in\T$.

Formula~\eqref{eq:mild} is the mild (variation-of-constants) formulation of
the equation.  Throughout, ``weak'' is probabilistic: the probability space
and driving white noise are part of the unknown.  We henceforth call an object
satisfying the preceding definition simply a \emph{solution}.
Theorem~\ref{thm:main} below proves weak existence and uniqueness in law; it does not
assert strong existence or pathwise uniqueness.
Uniqueness in law means that any two solutions with the same initial law
have the same law as random elements of $C([0,\infty),C_+(\T))$.

More generally, if $\mu$ is a Borel probability measure on
$E:=C_+(\T)$, a solution with initial law $\mu$ is defined in the same way,
with an $\mathcal F_0$-measurable $E$-valued random variable $U_0$ of law
$\mu$ and with $u_0$ replaced by $U_0$ in \eqref{eq:mild}.  No moment
condition on $\mu$ is imposed.

The main result is the following.

\begin{theorem}[Weak existence and uniqueness in law]\label{thm:main}
Suppose Assumption~\ref{ass:diffusion} holds.  For every
$u_0\in C_+(\T)$, equation~\eqref{eq:spde-intro} has a nonnegative weak
solution.  Moreover, uniqueness in law holds for $U$ as a random element of
\[
 C([0,\infty),C_+(\T)).
\]
The same existence and uniqueness conclusion holds for every Borel
probability initial law $\mu$ on $C_+(\T)$.
\end{theorem}

Together, weak existence and uniqueness in law constitute \emph{weak
well-posedness} in the terminology of the title.  If $\mathbf P_u$ denotes the
unique deterministic-start path law, the arbitrary-start law is the mixture
\[
 \mathbf P_\mu=\int_{C_+(\T)}\mathbf P_u\,\mu(\dd u).
\]
The Borel-kernel and disintegration details are proved in
Lemma~\ref{lem:overview-solution-law}.

When $A$ is continuous at zero, we can use the compact support property
established by Shiga~\cite{Shiga1994} to extend our weak well-posedness
result from $\T$ to $\R$ for compactly supported initial data.

\begin{corollary}[Power noise coefficients with exponent at most $1/2$]\label{cor:power}
Let $0<\gamma\le1/2$.  Consider the equation
\begin{equation}\label{eq:power-spde}
 \partial_tU=\frac12\partial_{xx}U+U^\gamma\dot W{.}
\end{equation}
For every Borel probability law $\mu$ on $C_+(\T)$, there exists
a nonnegative weak solution with initial law $\mu$, and its law on
$C([0,\infty),C_+(\T))$ is unique.
\end{corollary}

\begin{corollary}[Diffusion coefficients discontinuous at zero and step coefficients]
\label{cor:jump-example}
Let $a_*>0$, $b\ge0$, $0<\alpha\le1$, and set
 \[
 A(0)=0,\qquad A(r)=a_*+b r^\alpha\quad(r>0).
 \]
For every Borel probability law $\mu$ on $C_+(\T)$, there exists
a nonnegative weak solution with initial law $\mu$, and its law on
$C([0,\infty),C_+(\T))$ is unique.
\end{corollary}

When $a_*>0$, the discontinuity at zero in \eqref{eq:motivating-jump}
creates an existence issue in addition to the uniqueness problem.  Compactness of solutions with
continuous diffusion coefficients initially yields a limiting martingale measure with a
\emph{predictable bracket density} $q(t,x)$, defined by
\[
 \langle M(\phi),M(\psi)\rangle_t
 =\int_0^t\int_\T q(s,x)\phi(x)\psi(x)\,\dd x\,\dd s
\]
for smooth test functions $\phi$ and $\psi$.  Convergence identifies
$q=A(U)$ away from the zero set but, when $a_*>0$, does not by itself identify
$q$ on $\{U=0\}$.  The additional task is to prove
\[
 q=0\qquad\text{almost everywhere on }\{(t,x):U_t(x)=0\}.
\]
If $A$ is continuous at zero, the existence approximation already identifies
$q=A(U)$ almost everywhere for $\Pp\otimes dt\otimes dx$, including on $\{U=0\}$.

The zero set is dynamically different from the absorbing boundary of a
scalar driftless stochastic differential equation.  A nonnegative scalar local martingale started
from zero remains there.  In the SPDE, unless the entire spatial profile
vanishes, the heat operator can transport mass from neighboring points into a
spatial zero.  The jump of $A$ at zero makes this distinction especially
pronounced.

For globally Lipschitz $\sigma$, Walsh's stochastic-integral theory gives
existence and pathwise uniqueness \cite[Sections~2--3]{Walsh1986}.  The
threshold for rough multiplicative noise coefficients driven by space-time
white noise differs sharply from the scalar
SDE threshold.  Pathwise uniqueness is known when $\sigma$ is H\"older
continuous with exponent greater than $3/4$ \cite{MytnikPerkins2011}.
The critical case of H\"older exponent $3/4$ has
recently been settled by Li, Xiong and Yang~\cite{LiXiongYang2026Critical}.  For the
signed equation with $\sigma(r)=|r|^\gamma$, the zero solution is not unique in
law when $0<\gamma<3/4$ \cite{MuellerMytnikPerkins2014}; this does not settle
uniqueness in the nonnegative class.
Under uniform nondegeneracy, Han proves uniqueness in law for globally
H\"older noise with exponent $\beta>2/3$ \cite{Han2026Elliptic}; a subsequent
preprint treats every positive H\"older exponent
\cite[Theorem~1.1]{Han2026FullHolder}. The uniform nondegeneracy assumption
excludes the vanishing noise $\sqrt{A_\nu}$ at zero.

For the power noise coefficient $\sigma(r)=r^\gamma$, weak uniqueness among
nonnegative solutions when $1/2<\gamma<1$ was proved in
\cite{Mytnik1998}.  At
$\gamma=1/2$, a nonnegative solution is the density of one-dimensional
super-Brownian motion and its law is fixed by the classical branching
martingale problem \cite{KonnoShiga1988}.  The cited results do not cover
nonnegative solutions in the range $0<\gamma<1/2$.  Nonnegativity alone
is not a universal substitute for regularity.  For $0<\gamma<1/2$, pathwise
nonuniqueness was proved on $\R$, from the zero initial condition, in the presence of a
smooth, compactly supported, nonzero immigration function
\cite{BurdzyMuellerPerkins2010}.  At $\gamma=1/2$, Chen proved pathwise
nonuniqueness for certain one-dimensional super-Brownian SPDEs with
immigration, despite uniqueness in law \cite{Chen2015}.
Li and Sun~\cite{LiSun2026} have recently proved
pathwise nonuniqueness among nonnegative solutions on $\R$ for
$\sigma(u)=\sqrt u$ without immigration and with initial condition
$u_0(x)=(1-|x|)^+$.

In a recent preprint, Li, Xiong and Yang~\cite{LiXiongYang2026Branching}
establish weak well-posedness on $\R$ for noise coefficients of the form
$\sigma(x,u)=\sqrt{uG(x,u)}$, where $G$ is bounded, continuous, strictly
positive and locally Lipschitz in $x$, uniformly for $u$ in bounded
intervals. Their assumptions require no concavity
but exclude the cases $A(u)=u^{2\gamma}$, $0<\gamma<1/2$, and $A(0+)>0$
considered here, since in both cases $A(u)/u\to\infty$ as $u\downarrow0$.

Related work treats irregular drift coefficients.  For the additive
stochastic heat equation on $\R$, regularization by noise yields
stochastic-flow, path-by-path, and distributional-drift uniqueness results
\cite{ButkovskyMytnik2019,ButkovskyMytnik2025}.  Moment or extended
super-Brownian dualities treat structured irregular drifts with Wright--Fisher
or square-root noise \cite{BarnesMytnikSun2024,MytnikWeinberger2026}.  Those
results concern drift irregularity; here the irregular object is the noise
coefficient through $A=\sigma^2$.

Analogous questions of weak existence and uniqueness in law have been
studied for systems of interacting diffusions indexed by discrete sets.
For finite sets of sites, Athreya, Barlow, Bass and Perkins established
uniqueness in law for classes of super-Markov chains
\cite{AthreyaBarlowBassPerkins2002}. Bass and Perkins obtained
finite-dimensional well-posedness under local H\"older conditions that allow
the drift at a zero coordinate to be nonnegative
\cite[Corollary~1.3]{BassPerkins2003}. They later extended their method to
systems indexed by a countably infinite set of sites \cite{BassPerkins2004}.

We use a finite system of this kind to prove uniqueness in law for the
stochastic heat equation~\eqref{eq:spde-intro}. We approximate the torus
by a periodic grid of mesh $h=1/N$ and the diffusion coefficient $A$ by a
smooth function $A_\nu$. The equation at site $i$ is
\[
 dX_i(t)=\frac{X_{i+1}(t)-2X_i(t)+X_{i-1}(t)}{2h^2}\,dt
       +\sqrt{\frac{A_\nu(X_i(t))}{h}}\,dB_i(t),
 \qquad i=0,\ldots,N-1.
\]
Here the indices are taken modulo $N$, and the $B_i$ are independent
Brownian motions. The drift couples nearest neighbors, and the noise
coefficient at site $i$ depends only on $X_i(t)$.

For each fixed $\nu$, the coefficients of our regularized lattice equation
satisfy the local hypotheses of the finite-dimensional result
\cite[Corollary~1.3]{BassPerkins2003}.
Indeed, the ratio $A_\nu(r)/r$ is positive for $r>0$ and extends smoothly
to $r=0$ with value $A_\nu'(0)>0$. For the chord construction, this ratio
is constant near zero. The linear migration drift satisfies
$b_i(z)=\sum_{j\ne i}q_{ij}z_j\ge0$ on the face $z_i=0$, where $q_{ij}$
is the migration rate from $i$ to $j$. For the singular examples
$A(r)=r^{2\gamma}$ with $0<\gamma<1/2$ and
$A(r)=a_*\mathbf1_{(0,\infty)}(r)$ with $a_*>0$, the ratio $A(r)/r$
diverges as $r\downarrow0$. The proof of Theorem~\ref{thm:finite-graph}
therefore treats the passage from $A_\nu$ to $A$ separately.

For the fixed coefficient approximation, write $P_t^h$ for the transition
semigroup of the interacting diffusions on the periodic grid of mesh $h$ and $Z_s$ for the projection of a weak solution of \eqref{eq:spde-intro}
onto this grid at time $s$. For a terminal time $T$ and a smooth test
function $F$, applying It\^o's formula to $s\mapsto(P_{T-s}^hF)(Z_s)$
requires the first and second derivatives of $P_{T-s}^hF$ with respect
to the initial configuration (Lemma~\ref{lem:projected-identity}).

Semigroup differentiability through a square-root boundary is also classical.
Dorea and Ethier establish scalar differentiability-preserving results
\cite{Dorea1976,Ethier1978}, and explicit CIR derivative identities and
regularity at zero appear in \cite{Alfonsi2005,AlfonsiLombardo2024}.
Hutzenthaler and Pieper prove $C^m$ preservation, $m\le2$, for diagonal
square-root systems on a compact cube, with constants that can be independent
of the number of coordinates \cite[Theorem~4.1]{HutzenthalerPieper2021}.
Pop's Kimura theory gives local positive-time smoothness through coordinate
faces \cite[Theorems~1.1 and~1.5]{Pop2017}; for sufficiently smooth initial
data, its estimates also include the initial time
\cite[Theorems~1.2 and~1.4]{Pop2017}. The localization needed for our
unbounded orthant $\R_+^E$, with $E$ finite, is described in
Subsection~\ref{sec:finite-backward-regularity}. These results give the qualitative regularity needed for It\^o's formula.
Physical space has dimension one, but the lattice backward equation has
$N=h^{-1}$ state variables. We obtain the needed uniform comparison of
physical derivative indices from the conservative migration structure.

More generally, let $P_t$ denote the transition semigroup of the interacting
diffusions $X=(X_k)_{k\in E}$ indexed by a finite set of sites $E$ with
symmetric migration operator $Q$. At site $k$, the variance per unit time
at level $r$ is $a_k(r)=\lambda_k A_\nu(r)$ for the fixed smooth
approximation $A_\nu$. For a test function $f$ on $\R_+^E$ and initial
configuration $z$, $(P_t f)(z)=\E_z[f(X_t)]$.
The migration walk $I$ has generator $Q$ and jumps from $k$ to $\ell\ne k$
at rate $q_{k\ell}$. Taking $E$ to be the periodic grid of mesh $h$,
$Q=\tfrac12\Delta_h$ and $\lambda_k=h^{-1}$ gives the grid semigroup $P_t^h$.
The walk then jumps at rate $1/(2h^2)$ in each direction.
{A \emph{random-walk representation of semigroup derivatives}
expresses a derivative of $P_t f$ with respect to its initial state as an
expectation over an auxiliary random walk.}
The walk records which coordinate is being differentiated.
Subsection~\ref{sec:finite-label-representation} constructs the auxiliary processes.

For example, $\partial_i(P_t f)(z)$ measures the effect of varying the
initial coordinate $z_i$. Start $I$ at $i$. Its site $I_s$ at time $s$
is the \emph{derivative label}.

The auxiliary diffusion $\widehat X$ starts at $z$ and follows the same
equations as $X$, with one extra drift term in the coordinate occupied by
the walk. Thus, for each $k\in E$,
\[
 d\widehat X_k(s)=\left[(Q\widehat X(s))_k+
       \mathbf1_{\{I_s=k\}}\,\frac12 a_k'(\widehat X_k(s))\right]ds
       +\sqrt{a_k(\widehat X_k(s))}\,dB_k(s),
 \qquad \widehat X(0)=z,
\]
where the $B_k$ are independent Brownian motions, independent of $I$.
At time $t$, the site $I_t$ selects the derivative of $f$, and
$\widehat X(t)$ is the configuration at which we evaluate it. Averaging
over the walk and the Brownian motions gives
$\partial_i(P_t f)(z)=\E[\partial_{I_t}f(\widehat X(t))]$.

For the Hessian entry $\partial_{ij}(P_t f)(z)$, start two independent
copies $I,J$ of the same walk at $i,j$, independently of the Brownian
motions. Both walks act on a single auxiliary diffusion $\widehat X$.
Each adds the drift shown above at its current site, so the extra drift
doubles when they meet. Their terminal sites select
$\partial_{I_tJ_t}f(\widehat X(t))$. This time the average includes a
Feynman--Kac weight, initially one. While both walks occupy site $k$, the
logarithm of the weight changes at rate $a_k''(\widehat X_k)/2$.
The walks can separate again, and the weight stays constant while they are
apart. Proposition~\ref{prop:finite-trotter} states both formulas, and Appendix~\ref{app:trotter} proves them.

Cox, Fleischmann and Greven separate migration and independent coordinate
noise by Trotter splitting; its migration Hessian formula uses two transition
kernels \cite[Section~2.3, (13)--(14)]{CoxFleischmannGreven1996}.
Theorem~1.1 of Deuschel~\cite{Deuschel2005} implies our
representation for the first derivatives of the semigroup.
See also Dembo and Deuschel~\cite{DemboDeuschel2007}.
Griego--Hersh random-evolution theory supplies the general construction of
semigroups switched by finite-state chains \cite{GriegoHersh1969,GriegoHersh1971}.
Identifying that auxiliary semigroup with the derivatives, including their
right-boundary values and initial trace, is a further step, proved in
Appendices~\ref{app:scalar} and~\ref{app:trotter}.

Second-order representations and spatial Hessian regularity are known in
other settings. For linear branching, Jacka and Tribe give derivatives of every
order and continuity in their spatial insertion points
\cite[Lemma~11]{JackaTribe2003}. Br\'ehier and Debussche bound SPDE Hessians in
negative Sobolev directions \cite[Theorem~4.3, (29)]{BrehierDebussche2018},
but their theorem assumes a $C_b^3$ scalar noise coefficient, which excludes
$\sqrt{A_\nu}$ at zero. Dario and Wu establish spatial regularity of a two-index
heat kernel along an autonomous field
\cite[Section~5.4, Proposition~5.4.3]{DarioWu2024}.
These results are relevant precedents, but they do not directly state the
mesh-uniform comparison for our nonlinear state-label system.

The contribution developed here is the continuum-to-lattice comparison for
the singular concave coefficients in Assumption~\ref{ass:diffusion}, including
the possible jump at zero. Its model-specific semigroup ingredients are the
closed-orthant two-label identity, the constant-one derivative contractions,
and the global nearby-index modulus of Proposition~\ref{prop:collision}.
The last estimate uses synchronous state coupling and one-dimensional walk
bounds; its constant may depend on $\nu$ but is uniform in $h$ and the initial
configuration. These ingredients are proved in the precise form needed here.
We attribute qualitative square-root boundary regularity, Trotter splitting,
and the general random-evolution mechanism to the preceding literature;
we make no claim that spatial Hessian regularity in general is new.

\paragraph{Proof strategy and the role of concavity.}
The uniqueness proof does not use duality.  It compares an arbitrary
solution of the SPDE with regularized lattice diffusions whose noise
coefficients are $\sqrt{A_\nu}$, where $A_\nu\le A$ are smooth concave
approximations.

To make this comparison, we first average the SPDE solution over small
spatial intervals and evaluate the averages at lattice points.  This gives
a finite-dimensional process.  The backward equation for the regularized
lattice diffusion and It\^o's formula then give an identity comparing
expectations for the two processes.  The difference consists of errors
caused by spatial averaging, discretization, and replacing $A$ by $A_\nu$.

Controlling these errors requires derivatives of the lattice semigroup
that remain bounded as the mesh is refined.
Concavity has two key roles in the derivative estimates.
$A_\nu''\le0$ makes the two-label Feynman--Kac weight at most one, and
the decreasing function $A_\nu'$ makes the common derivative-label drift
contractive under synchronous state coupling. One-dimensional walk estimates
then give a global modulus for nearby Hessian entries, including configurations
with zero coordinates. The state and weight comparisons are proved in
Appendix~\ref{app:hessian-modulus}. Taking $\eps_h=\sqrt h$ makes all spatial
errors vanish; the heat and coefficient-averaging errors are of order
$h^{1/4}$ for fixed $\nu$ and positive initial time.

We then remove the coefficient regularization.  Since the approximations
lie below $A$, we have $0\le A-A_\nu\le A$, and dominated convergence
removes the remaining error even when $A$ jumps at zero.  Thus any two
solutions with the same initial condition have the same law at every fixed
time.  A standard criterion for martingale problems
\cite[Theorem~4.4.2 and Corollary~4.4.3]{EthierKurtz1986} then gives
uniqueness in law on path space.

For existence, we first solve equations with continuous diffusion coefficients
$A_n\le A$ and use uniform estimates to take a compactness limit.  If $A$ is
continuous at zero, this immediately identifies the predictable
bracket density $q$ of the limiting martingale measure.  If
$A(0+)>0$, convergence away from zero leaves the value of $q$ on the zero
set unidentified.
A conditional Gaussian argument identifies $q=0$ there:
after freezing the recent noise coefficient at a past-measurable value,
a Gaussian density bound rules out positive bracket density on the zero
set. This is Lemma~\ref{lem:exist-tangency}.

The manuscript is organized as follows.  Section~\ref{sec:solution-class}
develops the regularized finite-dimensional diffusions and their semigroup
derivative estimates.  Sections~\ref{sec:proof-overview}
and~\ref{sec:projection} prove uniqueness through the continuum-to-lattice
comparison.  Section~\ref{sec:existence} proves existence and identifies the
limiting bracket density on the zero set.  Appendix~\ref{app:scalar} proves
Lemma~\ref{lem:finite-scalar-semigroups}, Appendix~\ref{app:trotter} proves
Proposition~\ref{prop:finite-trotter}, including its boundary and
initial-trace justifications. Appendix~\ref{app:hessian-modulus} proves
Proposition~\ref{prop:collision} by synchronous coupling and one-dimensional
heat-kernel estimates.

Unless stated otherwise, $C$ denotes a finite constant that may change from
line to line.  Subscripts display the variable dependencies relevant to the
argument; fixed data such as $A$, $u_0$, the mollifier, and the torus
normalization may be suppressed.  A constant never depends on $h$, $\eta$, or
$\nu$ unless that dependence is displayed or explicitly stated.

\section{Regularization and finite-dimensional diffusions}\label{sec:solution-class}

We introduce a counterpart of the stochastic heat equation
\eqref{eq:spde-intro} on a finite set $E$ of sites.  Symmetric migration
between sites replaces heat flow, and independent Brownian motions drive
the local noises, whose coefficients are determined by $A$.
Theorem~\ref{thm:finite-graph} states that, under
Assumption~\ref{ass:diffusion}, this system has a nonnegative weak solution
from every deterministic nonnegative initial state, and that its law is
unique.  The proof uses smooth concave regularizations and develops
semigroup derivative estimates that will also be used in the SPDE
comparison.

Subsection~\ref{sec:finite-problem} introduces the finite-dimensional
equation and explains the role of the coefficient at zero.
Subsection~\ref{sec:finite-regularization} constructs smooth concave
approximations from below.
Subsection~\ref{sec:finite-regularized-bounds} constructs the regularized
diffusions and states the derivative bounds that guide the subsequent
analysis.

The proof of these bounds begins in
Subsection~\ref{sec:finite-scalar-identities} with the one-coordinate
derivative identities.
Subsection~\ref{sec:finite-label-representation} combines them with
migration to obtain the derivative-label representation and prove the
bounds.  Subsection~\ref{sec:finite-backward-regularity} then establishes
the backward regularity needed for It\^o's formula.
Finally, Subsection~\ref{sec:finite-wellposedness-proof} proves weak
existence by compactness and uniqueness by an It\^o comparison followed
by removal of the regularization.

\subsection{Finite-dimensional problem and boundary behavior}
\label{sec:finite-problem}

Let $E$ be finite, let $q_{ij}=q_{ji}\ge0$ for $i\ne j$, and
let $\lambda_i>0$.  For $z=(z_i)_{i\in E}\in\R_+^E$, put
\begin{equation}\label{eq:finite-migration-drift}
 b_i(z)=\sum_{j\ne i}q_{ij}(z_j-z_i),\qquad i\in E.
\end{equation}
Let $Q$ be the symmetric conservative matrix
\[
 Q_{ij}=q_{ij}\quad(i\ne j),\qquad
 Q_{ii}=-\sum_{j\ne i}q_{ij}.
\]
Then $b(z)=Qz$.
Consider
\begin{equation}\label{eq:finite-graph}
 dX_i(t)=b_i(X(t))\,dt+\sqrt{\lambda_iA(X_i(t))}\,dB_i(t),
 \qquad {X_i(t)\ge0,}\quad i\in E.
\end{equation}

For $k=0,1,2$, let $C_b^k(\R_+^E)$ be the bounded functions that are
continuous on the closed orthant and whose partial derivatives of orders
$1,\ldots,k$ on $(0,\infty)^E$ extend boundedly and continuously to the
closed orthant; the order-zero requirement is the continuity of the function
itself.  If $z_i=0$, derivatives with respect to $z_i$ are taken from
the right, because the function is defined only for nonnegative values of
that coordinate.  We also allow complex-valued functions, requiring their
real and imaginary parts to belong to the same class.  Differentiation and
It\^o's formula are then applied to these two parts separately.

To apply It\^o's formula to $f\in C_b^2(\R_+^E)$, we first work on a
compact subset $K$ of the closed orthant and extend $f$ to a $C^2$ function
on an open neighborhood of $K$.  The extension is constructed one
coordinate at a time across zero, preserving the function and its first
and second derivatives at the boundary.  If a compactly supported
extension is needed, we multiply it by a smooth function that equals one
on a neighborhood of $K$ and vanishes outside a larger neighborhood.
This function is the cutoff: multiplication by it leaves the function
and all derivatives used in It\^o's formula unchanged on $K$.
The extension imposes no boundary condition and adds no local-time term. With this convention, It\^o's formula applies directly to $f\in C_b^2(\R_+^E)$.

A weak solution of \eqref{eq:finite-graph} consists of a filtered probability
space carrying independent standard Brownian motions $(B_i)_{i\in E}$ and an
adapted continuous $\R_+^E$-valued process $X$ satisfying the system in
integral form.  Equivalently, after compact localization, $X$ solves the
martingale problem on $C_b^2(\R_+^E)$ for
\begin{equation}\label{eq:finite-L}
 \cL g(z)=\sum_{i\in E}b_i(z)\partial_i g(z)
 +\frac12\sum_{i\in E}\lambda_iA(z_i)\partial_{ii}g(z).
\end{equation}
This equivalence is the standard correspondence between diffusion SDEs
and their martingale problems, applied after stopping on compact sets;
see \cite[Theorem~5.3.3]{EthierKurtz1986}.  To apply the whole-space result, extend the coefficients by
$\widetilde b_i(z)=b_i(z^+)$ and $\widetilde A(r)=A(r^+)$, taking positive
parts coordinatewise.  Along an orthant-valued path the coefficients agree
with the originals.  Restriction and the local extension of test functions
above give the same stopped martingale identities.  Localized coordinate
and coordinate-product tests determine the drift and diagonal covariations,
so the cited result supplies independent Brownian drivers on an enlargement.
The same argument applies with a continuous drift $d$ in place of $b$.

We call
\eqref{eq:finite-graph} \emph{weakly well posed} if a solution exists for
every deterministic initial state and uniqueness in law holds for $X$ on
$C([0,\infty),\R_+^E)$.

\begin{theorem}[Finite-dimensional weak existence and uniqueness in law]
\label{thm:finite-graph}
Under Assumption~\ref{ass:diffusion}, the finite-dimensional
diffusion~\eqref{eq:finite-graph} admits a weak solution from every
deterministic initial state, and uniqueness in law holds.
\end{theorem}

\begin{remark}[Scope of the finite-dimensional theorem]
\label{rem:finite-novelty}
When $\sqrt A$ is $1/2$-H\"older continuous, the Yamada--Watanabe
criterion gives strong existence and pathwise uniqueness
\cite{YamadaWatanabe1971}.  We use it for the regularized equations below.
Theorem~\ref{thm:finite-graph} includes the singular regimes
$A(r)=r^{2\gamma}$, $0<\gamma<1/2$, and
$A(r)=a_*\mathbf1_{(0,\infty)}(r)$, $a_*>0$.  Konarovskyi~\cite[Theorem~2.1]{Konarovskyi2020}
proved weak existence for a special case of~\eqref{eq:finite-graph} with
$A(r)=\mathbf1_{(0,\infty)}(r)$ and symmetric nearest-neighbor migration
on a finite interval of $\mathbb Z$.
To our knowledge, uniqueness in law for both singular coefficients is new
for general symmetric conservative migration~\eqref{eq:finite-migration-drift}.
For each fixed $\nu$, the regularized finite system satisfies the local
coefficient hypotheses of \cite[Corollary~1.3]{BassPerkins2003} because the ratio
$A_\nu(r)/r$ has a smooth positive extension to $r=0$, and $b_i(z)\ge0$
on the face $z_i=0$.
For the two singular examples above, $A(r)/r$ is unbounded at zero.
We obtain well-posedness in these cases by comparison and removal of
the ordered regularization $A_\nu\le A$.

The semigroup analysis uses diagonal coordinatewise concave coefficients and
symmetric conservative migration, a more specific structure than the general
state-dependent systems of \cite{BassPerkins2003,BassPerkins2004}.
Scalar differentiability, multidimensional square-root $C^2$ preservation,
and local Kimura boundary regularity have the precedents
\cite{Dorea1976,Ethier1978,HutzenthalerPieper2021,Pop2017}.
The additional estimates used here exploit concavity and stochastic migration
kernels to retain constants independent of the mesh. The nearby-index estimate
in Proposition~\ref{prop:collision} is proved for the full nonlinear $A_\nu$;
it does not use the globally linear branching transform.
\end{remark}

\begin{remark}[Why the value at zero is part of the model]
\label{rem:finite-sticky-boundary}
The value of a diffusion coefficient at one state is irrelevant only when
the solution spends zero Lebesgue time there.  At a sticky or absorbing
boundary it can change both uniqueness and existence.  Three scalar facts
fix the convention used in this paper.

First, without the nonnegative constraint consider the equation
\begin{equation}\label{eq:signed-indicator-sde}
 dX_t=\mathbf1_{\{X_t\ne0\}}\,dB_t,\qquad X_0=0.
\end{equation}
The unconstrained equation admits the following family of delayed weak
solutions.  For every finite deterministic $c\ge0$, keep $X$ at zero up to
time $c$ and then set $X_t=B_t-B_c$.  The Brownian zero set after $c$ has
Lebesgue measure zero, so each delayed process solves
\eqref{eq:signed-indicator-sde}.  For $c=\infty$, take $X\equiv0$.  The
stochastic differential alone does not select a boundary law.

Second, the nonnegative constraint changes the answer.  A solution of
\begin{equation}\label{eq:absorbed-indicator-sde}
 dX_t=\mathbf1_{\{X_t>0\}}\,dB_t,\qquad X_t\ge0,\quad X_0=x\ge0,
\end{equation}
is Brownian motion until its first hit of zero and is absorbed afterwards:
after the hit it is a nonnegative local martingale started from zero and must
therefore vanish.  In particular, the only solution from zero is $X\equiv0$.
If the value at zero is instead replaced by one, the equation becomes
$dY_t=dB_t$ and has no nonnegative solution from
zero without a reflection term.  Thus changing the value at zero
changes the state-space problem, not merely a null set in the formula.

Third, migration into a zero coordinate produces sticky rather than absorbed
behavior.  For the step diffusion coefficient
$A(r)=a_*\mathbf1_{(0,\infty)}(r)$, the scalar analogue of a zero lattice
coordinate whose neighbors carry mass is
\begin{equation}\label{eq:scalar-sticky-toy}
 dZ_t=c\,dt+\sqrt{a_*}\mathbf1_{\{Z_t>0\}}\,dB_t,
 \qquad Z_t\ge0,\quad {Z_0=0,}\quad c>0.
\end{equation}
The strict inequality is essential: replacing it by
$\mathbf1_{\{Z_t\ge0\}}\equiv1$ gives a drifted Brownian motion, which cannot
remain nonnegative.  Equation~\eqref{eq:scalar-sticky-toy} is obtained by a
bounded Girsanov tilt from the sticky-reflected equation
\begin{equation}\label{eq:sticky-reflected-sde}
 dZ_t=c\mathbf1_{\{Z_t=0\}}\,dt
      +\sqrt{a_*}\mathbf1_{\{Z_t>0\}}\,dB_t.
\end{equation}
Starting from zero, Tanaka's formula for the right local time at zero gives,
almost surely for every $t>0$,
\[
 L_t^0(Z)=2c\int_0^t\mathbf1_{\{Z_s=0\}}\,ds>0.
\]
Indeed, if the occupation integral vanished up to $t$, the martingale
$\int_0^\cdot\mathbf1_{\{Z_s=0\}}\,dB_s$ would have zero bracket and
would vanish up to $t$.  Equation~\eqref{eq:sticky-reflected-sde} would
then give $Z_s=\sqrt{a_*}B_s$ for $0\le s\le t$, whereas Brownian motion
started at zero visits the negative half-line immediately.  The Girsanov
equivalence transfers strict positivity to \eqref{eq:scalar-sticky-toy}.
See \cite[Section~3, equations~(3.1)--(3.2)]{EngelbertPeskir2014}.
This is the one-dimensional model for inward lattice migration at zero.

The same occupation phenomenon occurs for the analogue of
\eqref{eq:power-spde} on $\R$ with immigration, which plays the role of
$c$ in \eqref{eq:scalar-sticky-toy}.  If $0<\gamma<1/2$ and
$\psi\in C_c^\infty(\R)$ is nonnegative and nonzero, then every nonnegative
solution $V\in C([0,\infty),C_{\mathrm{rap}}(\R))$ of
\[
 \partial_tV=\tfrac12\partial_{xx}V+V^\gamma\dot W+\psi,\qquad V_0=0,
\]
satisfies, almost surely for every $t>0$,
\[
 \int_0^t\1_{\{V_s\equiv0\}}\,ds>0;
\]
see \cite[Theorem~3]{BurdzyMuellerPerkins2010}.  Here
$C_{\mathrm{rap}}(\R)$ denotes the continuous functions that decay faster
than every exponential.

The boundary value matters for the SPDE as well.  Suppose
$A(0)=0<A(0+)=a_*$ and define the modified coefficient $\bar A$ by
$\bar A(0)=a_*$ and $\bar A(r)=A(r)$ for $r>0$.
The equation with diffusion coefficient $A$ has the zero solution from
$u_0\equiv0$.  In contrast, the equation with diffusion coefficient
$\bar A$ has no nonnegative finite-mass solution on a positive
deterministic interval: its total mass would be a nonnegative continuous
local martingale whose bracket grows at rate at least $a_*$, contradicting
the Dambis--Dubins--Schwarz representation.

For any continuous nonnegative spatial profile $v$ and smooth test function
$\phi$, the prescribed quadratic-variation densities differ by
\[
 \int_\T[\bar A(v(x))-A(v(x))]\phi(x)^2\,\dd x
 =a_*\int_\T\mathbf1_{\{v(x)=0\}}\phi(x)^2\,\dd x.
\]
Along the same nonnegative path $U$, the difference of the accumulated
quadratic variations up to time $t$ is therefore
\begin{equation}\label{eq:zero-set-bracket-difference}
 a_*\int_0^t\int_\T\mathbf1_{\{U_s(x)=0\}}\phi(x)^2\,\dd x\,\dd s.
\end{equation}
For $\phi\equiv1$ and every $t>0$, Subsection~\ref{sec:zero-occupation}
shows that this quantity is strictly positive with positive probability.
\end{remark}

\subsection{Smooth concave regularization}
\label{sec:finite-regularization}

We first construct smooth concave coefficients $A_\nu\le A$.
Their linear behavior at zero gives noise coefficients $\sqrt{A_\nu}$
with square-root behavior there.  The Yamada--Watanabe criterion gives pathwise-unique nonnegative strong solutions for the regularized system \cite{YamadaWatanabe1971}.  The ordering will allow us to remove
the coefficient error by dominated convergence in
Subsection~\ref{sec:finite-wellposedness-proof}, even when $A$ jumps at zero.

For $r\ge1$, concavity gives $A(r)\le rA(1)$, while for $0\le r\le1$ monotonicity gives $A(r)\le A(1)$. Hence
\begin{equation}\label{eq:A-linear-growth}
 A(r)\le A(1)(1+r),\qquad r\ge0.
\end{equation}
Decreasing increments also give
\begin{equation}\label{eq:A-modulus-concave}
 |A(r)-A(s)|\le A(|r-s|),\qquad r,s\ge0.
\end{equation}
When $a_*>0$, estimate~\eqref{eq:A-modulus-concave} does not by itself
give a small error when two heights are close: as $|r-s|$ tends to zero
through positive values, its right side tends to $a_*>0$.
The uniqueness proof therefore first compares values of the smooth
coefficient $A_\nu$, with $\nu$ fixed.  Smoothness gives an error that
vanishes as the heights approach each other; the remaining difference
$A-A_\nu$ is removed afterward by dominated convergence.

\begin{proposition}[Smooth concave approximations from below]\label{prop:regularization-general}
Under Assumption~\ref{ass:diffusion}, there is a family
$(A_\nu)_{0<\nu\le1}$ of functions in $C^\infty([0,\infty))$ such that,
for every fixed $\nu$,
\[
 A_\nu(0)=0,\qquad A_\nu(r)>0\quad(r>0),\qquad
 A_\nu'\ge0,\qquad A_\nu''\le0,
\]
and $\|A_\nu^{(k)}\|_\infty<\infty$ for every integer $k\ge1$.  Moreover,
\begin{equation}\label{eq:pointwise-A-approx}
 0\le A_\nu\le A,\qquad
 A_\nu(r)\longrightarrow A(r)\quad\text{for every }r\ge0
 \quad(\nu\downarrow0),
\end{equation}
with convergence uniform on compact subsets of $(0,\infty)$.  Every family satisfying the preceding conditions also satisfies
\begin{equation}\label{eq:regularization-slope}
 c_\nu:=A_\nu'(0)\in(0,\infty),\qquad
 A_\nu(r)=c_\nu r+O_\nu(r^2)\quad(r\downarrow0).
\end{equation}
\end{proposition}

We put
\begin{equation}\label{eq:Dnu-def}
 D_\nu(r):=A(r)-A_\nu(r)\ge0.
\end{equation}
By \eqref{eq:pointwise-A-approx}, $D_\nu\to0$ pointwise as
$\nu\downarrow0$, and $0\le D_\nu\le A$.  This upper bound will be used
when applying dominated convergence.
When $A(0+)>0$, uniform convergence on a neighborhood of zero is impossible for these continuous approximations.

\begin{proof}
Fix $\delta>0$ and replace the graph of $A$ on $[0,\delta]$ by the chord
joining $(0,0)$ to $(\delta,A(\delta))$; namely, set
\[
 B_\delta(r)=
 \begin{cases}
   \dfrac{A(\delta)}{\delta}r,&0\le r\le\delta,\\[2mm]
   A(r),&r\ge\delta.
 \end{cases}
\]
Concavity and $A(0)=0$ give $B_\delta\le A$, while
\[
 A'_+(\delta)\le \frac{A(\delta)}{\delta}.
\]
The left slope of $B_\delta$ at $r=\delta$ is $A(\delta)/\delta$,
whereas its right slope is $A'_+(\delta)$.  Thus the slope of $B_\delta$
does not increase where the two pieces meet.  Since each piece is
concave, $B_\delta$ is concave on $[0,\infty)$.
Let $d_\delta=B'_{\delta,+}$, choose $0<\eta<\delta/2$, and let
$\rho_\eta$ be a smooth probability density supported in $(-\eta,0)$.  Set
\[
 d_{\delta,\eta}(r)
 :=\int_{-\eta}^0\rho_\eta(z)d_\delta(r-z)\,dz,
 \qquad r\ge0.
\]
Since $-\eta<z<0$, the argument $r-z$ lies in $(r,r+\eta)$, which
is contained in $[0,\infty)$.  The integral therefore averages values of
$d_\delta$ to the right of $r$, without extending $d_\delta$ to negative
arguments.  Because $d_\delta$ is nonnegative and nonincreasing, this
averaging gives a smooth, nonnegative, nonincreasing function
$d_{\delta,\eta}$ with $d_{\delta,\eta}\le d_\delta$ at every $r\ge0$.
Moreover, $d_\delta$ equals $A(\delta)/\delta$ on $[0,\delta)$, so
$d_{\delta,\eta}$ equals $A(\delta)/\delta$ on $[0,\delta-\eta]$.  Define
\[
 A_{\delta,\eta}(r)=\int_0^r d_{\delta,\eta}(s)\,ds.
\]
Fubini's theorem also gives the useful identity
\[
 A_{\delta,\eta}(r)
 =\int_{-\eta}^0\rho_\eta(z)
   \bigl[B_\delta(r-z)-B_\delta(-z)\bigr]\,{dz}.
\]
Then $A_{\delta,\eta}$ is smooth, nondecreasing and concave, and is exactly
linear on $[0,\delta-\eta]$ because $d_{\delta,\eta}$ is constant there.
It remains nonlinear in general at larger heights, and satisfies
\[
 0\le A_{\delta,\eta}\le B_\delta\le A.
\]
Choose $\delta=\delta(\nu)\downarrow0$ and
$\eta=\eta(\nu)\downarrow0$ so that
\[
 \eta(\nu)<\frac12\delta(\nu){\le\frac12},
 \qquad \frac{\eta(\nu)}{\delta(\nu)}\longrightarrow0.
\]
Fix $\varepsilon\in(0,1)$ and let $\omega_{A,\varepsilon}$ be the
modulus of continuity of $A$ on $[\varepsilon,\varepsilon^{-1}+1]$.
For $\delta<\varepsilon$ and $\eta<\delta/2$, the preceding identity gives
\begin{align*}
 \sup_{r\in[\varepsilon,\varepsilon^{-1}]}
 |A_{\delta,\eta}(r)-A(r)|
 &\le \sup_{r\in[\varepsilon,\varepsilon^{-1}]}
      \int_{-\eta}^0\rho_\eta(z)|B_\delta(r-z)-A(r)|\,dz\\
 &\qquad+\int_{-\eta}^0\rho_\eta(z)B_\delta(-z)\,dz\\
 &\le\omega_{A,\varepsilon}(\eta)
       +\int_{-\eta}^0\rho_\eta(z)\frac{A(\delta)|z|}{\delta}\,dz\\
 &\le\omega_{A,\varepsilon}(\eta)+A(\delta)\frac{\eta}{\delta}
 \le\omega_{A,\varepsilon}(\eta)+A(1)\frac{\eta}{\delta}
 \longrightarrow0.
\end{align*}
The $A(\delta)\eta/\delta$ term controls the subtracted $B_\delta(-z)$ when $A(0+)>0$.  Thus $A_\nu:=A_{\delta(\nu),\eta(\nu)}$ converges to $A$ pointwise and
uniformly on compact subsets of $(0,\infty)$.

For each integer $k\ge1$, differentiating the convolution and using
$\int_{-\eta}^0\rho_\eta^{(k)}(z)\,dz=0$ gives
\begin{align*}
 A_{\delta,\eta}^{(k)}(r)
 &=\frac{d^k}{dr^k}\int_0^\infty\rho_\eta(r-u)B_\delta(u)\,du\\
 &=\int_0^\infty\rho_\eta^{(k)}(r-u)B_\delta(u)\,du\\
 &=\int_{-\eta}^0\rho_\eta^{(k)}(z)
        [B_\delta(r-z)-B_\delta(r)]\,dz.
\end{align*}
Concavity and $B_\delta(0)=0$ imply
$0\le B_\delta(r-z)-B_\delta(r)\le B_\delta(-z)$ for $z<0$.  Consequently,
\[
 \|A_{\delta,\eta}^{(k)}\|_\infty
 \le\int_{-\eta}^0|\rho_\eta^{(k)}(z)|B_\delta(-z)\,dz<\infty.
\]
For any admissible $A_\nu$, concavity and positivity give
$A_\nu'(0)\ge A_\nu(r)/r>0$ for every $r>0$.  Taylor's formula at zero
now gives \eqref{eq:regularization-slope}.
\end{proof}

\begin{remark}[Approximations when $A$ is continuous or discontinuous at zero]\label{rem:examples-A}
Assume in addition that $A\in C([0,\infty))\cap C^\infty((0,\infty))$,
that
\[
 \sup_{r\ge\varepsilon}|A^{(k)}(r)|<\infty
 \qquad(\varepsilon>0,\ k\ge1),
\]
and that $A$ is strictly increasing on $[0,1+\delta]$ for some $\delta>0$.
Then, for every $0<\nu\le1$, an admissible approximation is
\[
 A_\nu(r)=A(r+\nu)-A(\nu).
\]
Concavity gives $A_\nu\le A$, continuity at zero gives
$A_\nu(r)\to A(r)$, and concavity gives
\[
 A_\nu'(0)=A'(\nu)\ge
 \frac{A(1+\delta)-A(\nu)}{1+\delta-\nu}>0.
\]
If $A$ is strictly increasing only near zero, the same formula works for
all sufficiently small $\nu>0$.  Rescaling $\nu$ then gives a family
indexed by $(0,1]$.  In particular, this provides an explicit
construction for $A(r)=r^{2\gamma}$, $0<\gamma\le1/2$.
At each $r>0$ the shift converges to $A(r)-A(0+)$.  At a jump we therefore
use the chord construction of Proposition~\ref{prop:regularization-general}.
If $A(0+)=a_*>0$, the chord construction has slope
$A(\delta)/\delta\sim a_*/\delta$, which diverges as the interval modified
near zero shrinks.  This causes no problem because the proof first sends the lattice
mesh to zero with $\nu$ fixed and only then lets $\nu\downarrow0$.
\end{remark}

\subsection{Regularized diffusions and derivative bounds}
\label{sec:finite-regularized-bounds}

Here and below, $C_0(S)$ denotes the continuous functions on a locally compact
state space $S$ that vanish at infinity.

\begin{lemma}[The canonical regularized finite-dimensional diffusion]\label{lem:finite-regularized}
Recall that $\lambda_i>0$ for each $i\in E$.
Let $d=(d_i)_{i\in E}:\R_+^E\to\R^E$ be globally Lipschitz and satisfy
$d_i(z)\ge0$ whenever $z_i=0$.  For every fixed $\nu\in(0,1]$ and
$z\in\R_+^E$, the following assertions hold.
\begin{enumerate}[label=\textup{(\roman*)}]
\item The system
\begin{equation}\label{eq:finite-graph-nu}
 dX_i^\nu(t)=d_i(X^\nu(t))\,dt
 +\sqrt{\lambda_iA_\nu(X_i^\nu(t))}\,dB_i(t),
 \qquad X^\nu(0)=z,\quad i\in E,
\end{equation}
has a unique nonnegative, nonexplosive strong solution.  Its transition
operators $P_t^\nu f(z):=\E_z f(X^\nu(t))$ map $C_0(\R_+^E)$ into itself
and are strongly continuous there in the supremum norm.
\item The martingale problem for
\begin{equation}\label{eq:finite-Lnu}
 \cL_\nu g(z)=\sum_{i\in E}d_i(z)\partial_i g(z)
 +\frac12\sum_{i\in E}\lambda_iA_\nu(z_i)\partial_{ii}g(z)
\end{equation}
is well posed among continuous $\R_+^E$-valued processes and characterizes
the law of $X^\nu$.  In particular, for every $g\in C_b^2(\R_+^E)$,
\[
 M_t^g:=g(X^\nu(t))-g(z)-\int_0^t\cL_\nu g(X^\nu(s))\,ds
\]
is a martingale.
\end{enumerate}
\end{lemma}

\begin{proof}
Extend the coefficients to $\R^E$ by $d(x)=d(x^+)$ and
$A_\nu(r)=A_\nu(r^+)$.  Since $A_\nu'\le A_\nu'(0)=c_\nu$,
\[
 \left|\sqrt{\lambda_iA_\nu(r^+)}-
              \sqrt{\lambda_iA_\nu(s^+)}\right|^2
 \le\lambda_i c_\nu|r-s|.
\]
The coefficients are continuous and have linear growth, so a weak solution
exists.  The diagonal $1/2$-H\"older diffusion bound and Lipschitz drift
give pathwise uniqueness by the Yamada--Watanabe criterion; weak existence
then gives strong existence
\cite[Theorem~1 and Corollary~1]{YamadaWatanabe1971}.

The orthant is invariant.  The preceding square-root bound implies that
the local time at zero of each coordinate is zero.  Tanaka's formula for
its negative part, after compact localization, therefore gives
\[
 \E(X_i^\nu(t))^-
 =-\E\int_0^t\1_{\{X_i^\nu(s)<0\}}d_i(X^\nu(s)^+)\,ds\le0,
\]
because $X_i^\nu(s)<0$ implies $(X^\nu(s)^+)_i=0$ and hence
$d_i(X^\nu(s)^+)\ge0$; the stochastic integrand vanishes there.
Linear-growth moment bounds remove the localization and give nonexplosion.

For continuity in the initial state, couple $X^{\nu,x}$ and $X^{\nu,y}$
with the same Brownian motions.  The local time at zero of their coordinate
difference is again zero by the square-root bound.  Tanaka's formula and
the Lipschitz property of $d$ give
\[
 \E\sum_i|X_i^{\nu,x}(t)-X_i^{\nu,y}(t)|
 \le\sum_i|x_i-y_i|+C\int_0^t
       \E\sum_i|X_i^{\nu,x}(s)-X_i^{\nu,y}(s)|\,ds.
\]
Gronwall's lemma gives $\E\|X^{\nu,x}(t)-X^{\nu,y}(t)\|_1\le e^{Ct}\|x-y\|_1$ and hence continuous dependence on the initial state.

To verify the $C_0$ property, let $\widehat z^{\,i}$ be $z$ with its $i$th
coordinate set to zero.  The inward-drift condition and Lipschitz continuity
give
\[
 d_i(z)\ge d_i(\widehat z^{\,i})-Cz_i\ge-Cz_i.
\]
With the same Brownian motion $B_i$, let
\[
 dY_i(t)=-CY_i(t)\,dt
       +\sqrt{\lambda_iA_\nu(Y_i(t))}\,dB_i(t),\qquad Y_i(0)=z_i.
\]
Tanaka's comparison argument gives $X_i^\nu(t)\ge Y_i(t)\ge0$.
Indeed, on $\{Y_i>X_i^\nu\}$ the drift of $Y_i-X_i^\nu$ is at most
$-C(Y_i-X_i^\nu)$, and its local time at zero vanishes by the same
square-root bound.\footnote{See L.~C.~G. Rogers and
D. Williams, \emph{Diffusions, Markov Processes and Martingales},
vol.~2, \emph{It\^o Calculus}, 2nd ed., Theorem~V.43.1.}
The process $N_i(t):=e^{Ct}Y_i(t)$ is a square-integrable martingale,
$\E Y_i(s)=e^{-Cs}z_i$, and $A_\nu(r)\le c_\nu r$.  Thus, if
$z_i>2Re^{Ct}$,
\begin{align*}
 \Pp_z(X_i^\nu(t)\le R)
 &\le\Pp_z(Y_i(t)\le R)\\
 &\le\frac{4}{z_i^2}\E|N_i(t)-z_i|^2\\
 &=\frac{4\lambda_i}{z_i^2}\int_0^t e^{2Cs}
                       \E A_\nu(Y_i(s))\,ds
 \le\frac{C_{t,\nu,\lambda_i}}{z_i}\longrightarrow0.
\end{align*}
The bound is independent of the other initial coordinates and uniform in
$0\le t\le T$ when $z_i>2Re^{CT}$.  Since $E$ is finite, for any compact
$K$ we obtain $\sup_{t\le T}\Pp_z(X^\nu(t)\in K)\to0$ as $|z|\to\infty$.
Together with continuity in the initial state, this proves that $P_t^\nu$
preserves $C_0$.  Stochastic continuity, locally uniform on compact sets of
initial states, gives strong continuity at zero.

For part~\textup{(ii)}, linear growth and Gronwall's lemma give
\[
 \sup_{s\le T}\E_z\sum_iX_i^\nu(s)<\infty,\qquad
 \E_z\int_0^T\sum_i\lambda_iA_\nu(X_i^\nu(s))\,ds<\infty.
\]
These bounds and the bounded derivatives of $g$ make the drift integrable
and the stochastic integral in It\^o's formula a true martingale.
For the converse, the equivalence following \eqref{eq:finite-L} applies
with drift $d$ and coefficient $A_\nu$.  Uniqueness in law of the SDE
proves the assertion. In particular, any continuous solution of the martingale problem from $z$ has the same law on $C([0,\infty),\R_+^E)$ as $X^\nu$.
\end{proof}

From now on, $P_t^\nu$ and $\cL_\nu$ denote the specialization $d=b$,
with $b$ given by \eqref{eq:finite-migration-drift}, unless another drift
is explicitly specified.

For this migration drift, $\sum_i b_i(z)=0$ by symmetry and conservativity
of $Q$.  Thus the total mass $\Sigma_t=\sum_i X_i^\nu(t)$ is a
nonnegative local martingale.  Its bracket is integrable by
Lemma~\ref{lem:finite-regularized} and the linear growth of $A_\nu$, so
$\Sigma$ is a square-integrable martingale for each deterministic starting
state.  Since $A_\nu(r)\le c_\nu r$, It\^o's isometry gives
\[
 \sup_{0\le t\le T}\E_z|\Sigma_t-\Sigma_0|^2
 \le c_\nu T\max_i\lambda_i\,\Sigma_0.
\]
For $\Sigma_0>2R$, Chebyshev's inequality therefore bounds
$\sup_{t\le T}\Pp_z(\Sigma_t\le R)$ by
$4c_\nu T\max_i\lambda_i/\Sigma_0$.

The following lemma states the derivative estimates needed in the
comparison with the unregularized equation~\eqref{eq:finite-graph}.
We give the statement now
so that the purpose of the next two subsections is clear.

\begin{lemma}[Finite-dimensional gradient and Hessian contractions]
\label{lem:finite-hessian}
For every $\nu\in(0,1]$ and $t\ge0$, the semigroup $P_t^\nu$ maps
$C_b^m(\R_+^E)$ into itself for $m=1,2$.  In particular, its derivatives
extend continuously to the closed orthant.  Moreover,
\begin{equation}\label{eq:finite-gradient-contraction}
 \max_{i\in E}\|\partial_iP_t^\nu f\|_\infty
 \le \max_{k\in E}\|\partial_kf\|_\infty,
 \qquad f\in C_b^1(\R_+^E),
\end{equation}
and
\begin{equation}\label{eq:finite-hessian-contraction}
 \max_{i,j\in E}\|\partial_{ij}P_t^\nu f\|_\infty
 \le \max_{k,\ell\in E}\|\partial_{k\ell}f\|_\infty,
 \qquad f\in C_b^2(\R_+^E).
\end{equation}
\end{lemma}

The proof is deferred to Subsection~\ref{sec:finite-label-representation},
where the derivative-label representation will yield both estimates.
Subsection~\ref{sec:finite-scalar-identities} first supplies the
one-coordinate identities used in that representation.

\subsection{One-coordinate derivative identities}
\label{sec:finite-scalar-identities}

We begin the proof of Lemma~\ref{lem:finite-hessian} with the
corresponding one-coordinate identities.  The derivatives of
$P_t^\nu f(z)$ in that lemma are taken with respect to the initial
coordinates $z_i$ and $z_j$ of the regularized system
\eqref{eq:finite-graph-nu}.  In the It\^o comparison of
Section~\ref{sec:projection}, first derivatives multiply drift errors
and second derivatives multiply quadratic-variation errors.

We first omit the migration drift $b$ from \eqref{eq:finite-graph-nu}.
The coordinates then evolve independently, so we can study one coordinate
at a time.  Fix $i\in E$ and put $a=A_\nu$ and $c=\lambda_i$.
Let $B^{[0]},B^{[1]},B^{[2]}$ be independent standard Brownian motions.
For each initial height $r\ge0$, let $Y^{[0]}$ solve
\[
 dY_t^{[0]}=\sqrt{ca(Y_t^{[0]})}\,dB_t^{[0]},
 \qquad Y_0^{[0]}=r.
\]
Zero is absorbing for this diffusion.  Write $\E_r$ for expectation under
its law with initial value $r$; we use the same convention for the
auxiliary diffusions defined next.  For a test function
$g\in C_b^2([0,\infty))$, define
\[
 u(t,r)=\E_r[g(Y_t^{[0]})].
\]
For fixed $t$, the derivatives $\partial_ru(t,r)$ and
$\partial_{rr}u(t,r)$ describe how this expectation changes with the
initial height $r$.  To obtain formulas for these derivatives, we
introduce the auxiliary diffusions $Y^{[1]}$ and $Y^{[2]}$, respectively,
by
\begin{align*}
 dY_t^{[1]}&=\frac c2a'(Y_t^{[1]})\,dt
             +\sqrt{ca(Y_t^{[1]})}\,dB_t^{[1]},
 &Y_0^{[1]}&=r,\\
 dY_t^{[2]}&=ca'(Y_t^{[2]})\,dt
             +\sqrt{ca(Y_t^{[2]})}\,dB_t^{[2]},
 &Y_0^{[2]}&=r.
\end{align*}
Lemma~\ref{lem:finite-regularized} gives unique nonnegative strong
solutions for all three scalar equations. The drifts are Lipschitz
because $a''$ is bounded, and $a'(0)>0$ gives the inward condition at
zero. For the derivative auxiliaries $Y^{[1]}$ and $Y^{[2]}$, zero is
an entrance boundary. Solutions started there leave immediately, and
zero is inaccessible from the interior
(Proposition~\ref{prop:scalar-app-C0} in Appendix~\ref{app:scalar}).

For $t,r\ge0$ and bounded Borel $g$, define
\begin{align*}
 T_{t,i}^{\nu,[0]}g(r)&=\E_r[g(Y_t^{[0]})],\\
 T_{t,i}^{\nu,[1]}g(r)&=\E_r[g(Y_t^{[1]})],\\
 T_{t,i}^{\nu,[2]}g(r)&=\E_r\left[
   \exp\left\{\frac c2\int_0^t a''(Y_s^{[2]})\,ds\right\}
 g(Y_t^{[2]})\right].
\end{align*}

Thus $T^{\nu,[0]}$ and $T^{\nu,[1]}$ are ordinary transition operators,
whereas $T^{\nu,[2]}$ includes the displayed Feynman--Kac weight and is sub-Markov because $a''\le0$.
To explain the additional drifts and this weight, take
$g\in C_b^2([0,\infty))$ and the function
$u(t,r)=T_{t,i}^{\nu,[0]}g(r)=\E_r[g(Y_t^{[0]})]$ defined above.
Its backward equation formally reads
\[
 \partial_tu=\frac c2a\,\partial_{rr}u,
 \qquad u(0,\cdot)=g.
\]
Differentiating this backward equation once and twice with respect to
the initial height $r$, with $v=\partial_ru$ and $w=\partial_{rr}u$, gives
\begin{align*}
 \partial_tv&=\frac c2a\,\partial_{rr}v
              +\frac c2a'\,\partial_rv,
 &v(0,\cdot)&=g',\\
 \partial_tw&=\frac c2a\,\partial_{rr}w
              +ca'\,\partial_rw+\frac c2a''w,
 &w(0,\cdot)&=g''.
\end{align*}
The first operator is the generator of $Y^{[1]}$, and the second is the
generator of $Y^{[2]}$ with potential $ca''/2$.
This differentiation of scalar diffusion generators is classical; see
\cite[Theorem~1 and its proof]{Ethier1978}.
For the globally affine squared coefficient of a CIR process, explicit
higher-derivative formulas and regularity at zero are also available
\cite[Proposition~4.1 and Appendix~A]{Alfonsi2005},
\cite[Proposition~5.10 and equation~(5.13)]{AlfonsiLombardo2024}.
Here $a=A_\nu$ may be nonlinear, including arbitrarily close to zero
for a shifted approximation. The chord approximation is exactly linear on
its initial interval.
The next lemma records the two identities for this full coefficient,
including their right derivatives at zero and their extension to bounded
$C^1$ or $C^2$ tests.

\begin{lemma}[Scalar derivative intertwinings]\label{lem:finite-scalar-semigroups}
The operators $T^{\nu,[0]}$ and $T^{\nu,[1]}$ are Markov $C_0$-Feller
semigroups, and $T^{\nu,[2]}$ is a sub-Markov $C_0$-Feller semigroup on
$[0,\infty)$.  For $t\ge0$,
\begin{equation}\label{eq:finite-scalar-intertwinings}
 \partial_rT_{t,i}^{\nu,[0]}g=T_{t,i}^{\nu,[1]}g',
 \qquad
 \partial_{rr}T_{t,i}^{\nu,[0]}g=T_{t,i}^{\nu,[2]}g''.
\end{equation}
The first identity holds for $g\in C_b^1([0,\infty))$ and the second for
$g\in C_b^2([0,\infty))$, including at $r=0$ in the right-derivative sense.
In particular,
\[
 T_{t,i}^{\nu,[0]}:C_b^m([0,\infty))\longrightarrow C_b^m([0,\infty)),
 \qquad m=1,2,\quad t\ge0.
\]
\end{lemma}

\begin{proof}
The proof, including the right-derivative identities at $r=0$, is given in
Appendix~\ref{app:scalar}.  There it is
proved first at unit rate ($c=1$) by differentiating the scalar resolvent equations
and then passing from resolvents to semigroups.  Multiplying time by
$c=\lambda_i$ gives the operators displayed here.
On smooth compactly supported test functions their generators act by
\[
 \frac c2ah'',\qquad
 \frac c2ah''+\frac c2a'h',\qquad
 \frac c2ah''+ca'h'+\frac c2a''h.
\]
\end{proof}

\subsection{Derivative-label representations}
\label{sec:finite-label-representation}
We now return to the regularized interacting system
\eqref{eq:finite-graph-nu}, including its migration drift ${d(z)=b(z):=Qz}$.
Its transition semigroup is $P_t^\nu$.
The one-coordinate calculation above describes the terms produced by
differentiating the noise coefficient.  Migration also couples the coordinate indices of the
derivatives.  We represent this coupling by an auxiliary Markov chain on
$E$: its current value records which coordinate derivative is being
followed.  We call this index a \emph{derivative label}.  A first
derivative requires one such label, while a second derivative requires two.
The equations below identify their motion and the additional terms that
accompany them.

Appendix~\ref{app:trotter} makes this representation rigorous by a
\emph{split approximation}: over short time steps, it alternates
deterministic migration with independent one-coordinate diffusions.
We first display the differentiated equations to explain the processes
that appear in the representation.  Put
\[
 a_k(r):=\lambda_kA_\nu(r),\qquad
 u(t,z):=P_t^\nu f(z),\qquad
 v_i:=\partial_i u,\qquad w_{ij}:=\partial_{ij}u.
\]
Formal differentiation of $\partial_tu=\cL_\nu u$ in the interior of the
orthant gives the gradient equation
\begin{equation}\label{eq:finite-formal-gradient}
 \partial_tv_i
 =\cL_\nu v_i+\sum_{k\in E}Q_{ki}v_k
   +\frac12a_i'(z_i)\partial_iv_i,
 \qquad v_i(0,z)=\partial_if(z),
\end{equation}
\begin{samepage}
The corresponding Hessian equation, again by formal differentiation, is
\begin{equation}
\begin{aligned}
 \partial_tw_{ij}
 ={}&\cL_\nu w_{ij}
 +\sum_{k\in E}Q_{ki}w_{kj}
 +\sum_{k\in E}Q_{kj}w_{ik} \\
 &+\frac12a_i'(z_i)\partial_iw_{ij}
 +\frac12a_j'(z_j)\partial_jw_{ij}
 +\frac12\1_{\{i=j\}}a_i''(z_i)w_{ij},
 \qquad w_{ij}(0,z)=\partial_{ij}f(z).
\end{aligned}
\label{eq:finite-formal-hessian}
\end{equation}
\end{samepage}
The migration term in the gradient equation has the form
\[
 \sum_kQ_{ki}v_k=\sum_{k\ne i}q_{ik}(v_k-v_i),
\]
because $Q$ is symmetric and conservative.  This is exactly the generator
of a Markov chain that moves the derivative index from $i$ to $k$ at rate
$q_{ik}$.  In the Hessian equation, the first migration sum moves the first
index and the second sum moves the second index.  Their sum is the
generator of two independent copies of this chain, which are the two
derivative labels starting at $i$ and $j$, respectively.  The $a'/2$ terms add drift to the state coordinates
selected by the labels.  When the two labels occupy the same site, the
last term in \eqref{eq:finite-formal-hessian} also contributes the
Feynman--Kac potential $a_i''/2$.

Proposition~\ref{prop:finite-trotter} gives the corresponding representations
on the closed orthant. Its first-derivative formula is the random-walk
representation of \cite[Theorem~1.1]{Deuschel2005}. For the Hessian we use
a joint representation that allows nearby entries to be compared in
Proposition~\ref{prop:collision}.
We now define the auxiliary processes appearing in the representation.  Let
$I$ be the continuous-time Markov chain on $E$ with generator $Q$, independent
of the Brownian motions.  In the two-label process, $I$ and $J$ are independent
copies of this chain and are also independent of the Brownian motions.  The
one-label process $(X,I)$ takes values in $\R_+^E\times E$, and its state
coordinates satisfy
\begin{equation}\label{eq:finite-one-label-state}
 dX_k(t)=\left[b_k(X(t))+
  \frac{\lambda_k}{2}\mathbf1_{\{I_t=k\}}
  A_\nu'(X_k(t))\right]dt
  +\sqrt{\lambda_kA_\nu(X_k(t))}\,dB_k(t).
\end{equation}
The two-label process $(X,I,J,R)$ takes values in
$\R_+^E\times E^2\times[0,1]$.  In this process the state equation is
\begin{equation}\label{eq:finite-two-label-state}
 dX_k(t)=\left[b_k(X(t))+
  \frac{\lambda_k}{2}
  \bigl(\mathbf1_{\{I_t=k\}}+\mathbf1_{\{J_t=k\}}\bigr)
  A_\nu'(X_k(t))\right]dt
  +\sqrt{\lambda_kA_\nu(X_k(t))}\,dB_k(t),
\end{equation}
and the initial weight may be any $R_0=r_0\in[0,1]$. The weight solves
\begin{equation}\label{eq:finite-two-label-weight-ode}
 dR_t=\frac12\mathbf1_{\{I_t=J_t\}}\lambda_{I_t}
       A_\nu''(X_{I_t}(t))R_t\,dt.
\end{equation}
Consequently,
\begin{equation}\label{eq:finite-two-label-weight}
 R_t=r_0\exp\left\{\frac12\int_0^t
 \mathbf1_{\{I_s=J_s\}}\lambda_{I_s}
 A_\nu''(X_{I_s}(s))\,ds\right\}\in[0,1].
\end{equation}
The random set $\{s\ge0:I_s=J_s\}$ is the \emph{same-site set}, and
\[
 \int_0^t\1_{\{I_s=J_s\}}\,ds
\]
is its occupation time up to $t$.  A time in this set is a
\emph{same-site label event}: both derivative indices then select the same scalar
coordinate, so the $A_\nu''$ term in
\eqref{eq:finite-two-label-weight} is active.  This is not coalescence.
The chains $I$ and $J$ remain independent in the Hessian representation and
may separate again after meeting.
Concavity gives $A_\nu''\le0$, and hence
\[
 0\le R_t\le1.
\]
This is the decisive differential use of concavity: the sign makes the
two-label weight contractive, and the Hessian bound in
Lemma~\ref{lem:finite-hessian} follows from this fact.
Thus the label motion is autonomous, whereas the state depends on the current
label locations through the displayed drifts.

Given the independent label chains and Brownian motions, the state
equations have pathwise-unique solutions.  To see this directly, let
$0=\tau_0<\tau_1<\cdots$ be the successive jump times of $I$, or of
$(I,J)$ in the two-label case.  These times are locally finite.  On each
$[\tau_\ell,\tau_{\ell+1})$, the labels are fixed, and the drift is $b$
plus one or two terms of the form $\lambda_kA_\nu'/2$.  It is globally
Lipschitz because $A_\nu''$ is bounded, and it is nonnegative in a zero
coordinate because $A_\nu'(0)\ge0$.  Lemma~\ref{lem:finite-regularized}
therefore applies on each interval.  Concatenating its solutions gives
the pathwise-unique state process.  Conditional on the label paths its
law is unique, so the joint state--label law is unique; the weight is then
determined by \eqref{eq:finite-two-label-weight}.

We write
$\E_{z,i}^{[1]}$ for expectation under the one-label law with
$(X_0,I_0)=(z,i)$, and $\E_{z,i,j}^{[2]}$ for expectation under the
two-label law with $(X_0,I_0,J_0,R_0)=(z,i,j,1)$.  On the event
$\{I_t=k,J_t=\ell\}$, the notation $\partial_{I_t}f$ means $\partial_kf$
and $\partial_{I_tJ_t}f$ means $\partial_{k\ell}f$; similarly,
$X_{I_t}(t)=X_k(t)$.
Write $\mathsf E_1=\R_+^E\times E$ and
$\mathsf E_2=\R_+^E\times E^2\times[0,1]$ for the respective state spaces.

\begin{proposition}[Derivative-label representation on the closed orthant]
\label{prop:finite-trotter}
The one-label process $(X,I)$ and the two-label process $(X,I,J,R)$ defined
in \eqref{eq:finite-one-label-state}--\eqref{eq:finite-two-label-weight} are
Feller.  Their state paths, and the weight path $R$, are continuous; only the
finite-state labels jump.  For every bounded continuous function $\Phi$ on
either product state space, the corresponding map
\[
 [0,\infty)\times\mathsf E_m\ni(t,y)\longmapsto \E_y[\Phi(Z_t)]
\]
is continuous, with $Z=(X,I)$ for $m=1$ and $Z=(X,I,J,R)$ for $m=2$.
For every $t\ge0$,
$z\in\R_+^E$, and $i,j\in E$,
\begin{align}
 \partial_iP_t^\nu f(z)
 &=\E_{z,i}^{[1]}[\partial_{I_t}f(X_t)],
 &&f\in C_b^1(\R_+^E),                                      \label{eq:finite-one-label-formula}\\
 \partial_{ij}P_t^\nu f(z)
 &=\E_{z,i,j}^{[2]}[R_t\partial_{I_tJ_t}f(X_t)],
 &&f\in C_b^2(\R_+^E).                                      \label{eq:finite-two-label-formula}
\end{align}
Both identities include right derivatives at boundary points where one or
more coordinates of $z$ vanish, and their two sides are continuous in
$(t,z)\in[0,\infty)\times\R_+^E$.
\end{proposition}

\begin{proof}
The split-process convergence and passage from the finite-step derivative identities to the displayed formulas, including the boundary traces, are proved in Appendix~\ref{app:trotter}.
The final continuity assertion follows by using
$\Phi(x,k)=\partial_k f(x)$ and
$\Phi(x,k,\ell,r)=r\partial_{k\ell}f(x)$ in the joint continuity statement
for the auxiliary transition operators.
\end{proof}

We can now prove Lemma~\ref{lem:finite-hessian}.
The same representation, with both labels retained, will also be used in
Proposition~\ref{prop:collision} to compare nearby Hessian entries.  The Feller continuity in
Proposition~\ref{prop:finite-trotter} will give joint continuity of the
initial-state derivatives in Subsection~\ref{sec:finite-backward-regularity}.

\begin{proof}[Proof of Lemma~\ref{lem:finite-hessian}]
The one-label identity in Proposition~\ref{prop:finite-trotter} gives
\[
 |\partial_iP_t^\nu f(z)|
 \le \E_{z,i}^{[1]}|\partial_{I_t}f(X_t)|
 \le \max_k\|\partial_kf\|_\infty.
\]
The two-label identity and $0\le R_t\le1$ similarly give
\[
 |\partial_{ij}P_t^\nu f(z)|
 \le \E_{z,i,j}^{[2]}|\partial_{I_tJ_t}f(X_t)|
 \le\max_{k,\ell}\|\partial_{k\ell}f\|_\infty.
\]
Taking suprema proves both assertions.
\end{proof}

\subsection{Backward regularity}
\label{sec:finite-backward-regularity}

The derivative representations from
Subsection~\ref{sec:finite-label-representation} give the time regularity
and backward equation needed for It\^o's formula.
Qualitative smoothness through square-root boundary faces also follows,
for fixed $E$ and $\nu$, from Pop's Kimura estimates after localization
\cite[Theorems~1.1 and~1.5]{Pop2017}.
Theorems~1.2 and~1.4 of the same paper additionally cover the initial trace
for sufficiently smooth data. The localization and the distinction from
our mesh-uniform derivative bounds are explained in
Appendix~\ref{app:trotter}. We retain the direct proof below for bounded
$C^2$ tests.

\begin{lemma}[Backward regularity of the regularized finite-dimensional semigroup]
\label{lem:finite-backward-regularity}
If $f\in C_b^2(\R_+^E)$, $T>0$, and
$u(s,z)=P_{T-s}^\nu f(z)$, then, for every $0<\varepsilon<T$,
$u\in C^{1,2}([0,T-\varepsilon]\times\R_+^E)$, with spatial derivatives
extending continuously from $(0,\infty)^E$ to all of $\R_+^E$, and
\begin{equation}\label{eq:finite-backward-equation}
 \partial_su+\cL_\nu u=0,
 \quad {(s,z)\in[0,T]\times\R_+^E},
 \qquad u(T,\cdot)=f.
\end{equation}
Here $\cL_\nu$ has drift $d=b$ in \eqref{eq:finite-Lnu}.
The time derivative is taken from the right at $s=0$ and from the left at
$s=T$.  In particular, $\partial_s^-u(T,z)=-\cL_\nu f(z)$, and
$u(s,\cdot)\to f$ locally uniformly as $s\uparrow T$.
\end{lemma}

\begin{proof}
Fix $0<\delta<T$.  The one- and two-label formulas
\eqref{eq:finite-one-label-formula}--\eqref{eq:finite-two-label-formula}, the
Feller property in Proposition~\ref{prop:finite-trotter}, and the bound
$0\le R_t\le1$ show that, for $\delta\le t\le T$,
$P_t^\nu f$ has first and second spatial derivatives which are jointly
continuous in $(t,z)$, including when one or more components of $z$ vanish.

We next obtain the time derivative without assuming a boundary condition.
Fix $t\in(0,T]$, a compact set $K\subset\R_+^E$, and write
$g_t=P_t^\nu f$.  The preceding paragraph gives
$g_t\in C_b^2(\R_+^E)$.
Choose a smooth cutoff equal to one on a neighborhood of $K$, extend $g_t$
across the coordinate faces according to the extension convention above,
and apply It\^o's formula to the stopped regularized process.  The moment
bounds permit removal of the stopping time, and yield, locally uniformly for
$z\in K$,
\[
 \lim_{h\downarrow0}\frac{P_h^\nu g_t(z)-g_t(z)}h
 =\cL_\nu g_t(z).
\]
By the semigroup property, $P_h^\nu g_t=P_{t+h}^\nu f$, so the last display is the right time
derivative of $P_t^\nu f$.  Its value
$\cL_\nu P_t^\nu f$ is jointly continuous in $(t,z)$ for $t>0$, because the
coefficients and the first two spatial derivatives are jointly continuous.
An elementary real-analysis lemma says that a continuous right derivative is
the ordinary derivative (integrate it on compact time intervals).  Hence
\[
 \partial_tP_t^\nu f=\cL_\nu P_t^\nu f,
 \qquad t>0,
\]
locally uniformly in $z$.  Substituting $t=T-s$ proves
$\partial_su+\cL_\nu u=0$ on $s<T$.

Finally, the Feller property and local uniformity in the initial state give
$P_r^\nu f\to f$ locally uniformly as $r\downarrow0$.
Appendix~\ref{app:trotter} gives the local-uniform limits
$DP_r^\nu f\to Df$ and $D^2P_r^\nu f\to D^2f$, including on each
coordinate face.  Continuity of the coefficients therefore gives
$\cL_\nu P_r^\nu f\to\cL_\nu f$ locally uniformly.  Integrating the
interior equation and taking its terminal limit yields
\[
 \frac{u(T,z)-u(T-h,z)}h
 =-\frac1h\int_0^h \cL_\nu P_r^\nu f(z)\,dr
 \longrightarrow -\cL_\nu f(z) \qquad(h\downarrow0).
\]
The convergence is locally uniform in $z$.

The terminal estimate also follows directly from
Lemma~\ref{lem:finite-regularized}\textup{(ii)}.  Indeed,
$|\cL_\nu f(z)|\le C_{\nu,Q,\lambda,f}\sum_i z_i$ because $b=Qz$
and $A_\nu(r)\le A_\nu'(0)r$.  For this drift, $\sum_iX_i^\nu$ is
a nonnegative local martingale.  Taking expectations in the martingale
identity for $f$ thus gives
\begin{equation}\label{eq:finite-terminal-estimate}
 |P_h^\nu f(z)-f(z)|\le C_{\nu,Q,\lambda,f}h\sum_i z_i .
\end{equation}
Together with the right derivative at $h=0$, this bound also permits
dominated convergence in
$P_t^\nu[(P_h^\nu f-f)/h]$, giving
$\partial_tP_t^\nu f=P_t^\nu(\cL_\nu f)$ for $t>0$.
\end{proof}

\subsection{Proof of finite-dimensional well-posedness}
\label{sec:finite-wellposedness-proof}

We now prove Theorem~\ref{thm:finite-graph}.  The regularized diffusions
give existence by compactness, while their backward equations and the
derivative bounds identify the law of every weak solution.

\begin{proof}[Proof of Theorem~\ref{thm:finite-graph}]
We begin with existence.  For a sequence $\nu\downarrow0$, let $X^\nu$ be
a weak solution of \eqref{eq:finite-graph-nu} supplied by
Lemma~\ref{lem:finite-regularized} with the linear drift
$d_i=b_i$ from \eqref{eq:finite-migration-drift}.
  Because
$A_\nu\le A\le C_A(1+r)$, the Burkholder--Davis--Gundy and Gronwall
inequalities give, for every $p\ge2$ and $T<\infty$,
\begin{equation}\label{eq:finite-existence-moment}
 \sup_\nu\E\sup_{t\le T}|X^\nu(t)|^p\le C_{p,T,x},
\end{equation}
and, for $0\le s\le t\le T$,
\begin{equation}\label{eq:finite-existence-increments}
 \sup_\nu\E|X^\nu(t)-X^\nu(s)|^p
 \le C_{p,T,x}\bigl(|t-s|^{p/2}+|t-s|^p\bigr).
\end{equation}
Taking $p>2$, the Kolmogorov tightness criterion gives tightness in
$C([0,T],\R_+^E)$; see \cite[Chapter~I, Section~2]{RevuzYor1999}.
Indeed, the increment exponent $p/2>1$ gives a uniform modulus-of-continuity
bound, while \eqref{eq:finite-existence-moment} gives compact containment.

To retain the quadratic variations, set
\[
 a_i^\nu(t):=A_\nu(X_i^\nu(t)),
 \qquad
 Q_i^\nu(t):=\int_0^t a_i^\nu(s)\,ds.
\]
From \eqref{eq:finite-existence-moment} and linear growth,
\begin{equation}\label{eq:finite-density-Lp}
 \sup_\nu\E\|a^\nu\|_{L^p(0,T;\R^E)}^p<\infty.
\end{equation}
For $0\le s\le t\le T$, H\"older's inequality and
\eqref{eq:finite-density-Lp} also give
\begin{equation}\label{eq:finite-bracket-path-increments}
 \sup_\nu\E|Q_i^\nu(t)-Q_i^\nu(s)|^p
 \le |t-s|^{p-1}\sup_\nu\E\int_s^t|a_i^\nu(r)|^p\,dr
 \le C_{p,T,x}|t-s|^{p-1}.
\end{equation}
We extract the joint laws on
\[
 C_{\mathrm{loc}}([0,\infty),\R_+^E)
 \times L^p_{\mathrm{loc}}([0,\infty);\R^E)_{\mathrm w}
 \times C_{\mathrm{loc}}([0,\infty),\R_+^E).
\]
The middle factor carries the weak topology on each finite interval.
Weakly closed bounded balls in $L^p(0,T;\R^E)$ are compact and metrizable.
The preceding bounds give joint tightness on each finite interval and,
by a diagonal choice, on these local spaces.  The Skorokhod representation
theorem in the form of \cite{Jakubowski1998} gives
a subsequence, represented on one probability space, with the original
joint laws and, almost surely, for every $T<\infty$,
\begin{equation}\label{eq:finite-existence-convergence}
 \|X^\nu-X\|_{\infty,T}\longrightarrow0,\qquad
 a^\nu\rightharpoonup a\ \hbox{in }L^p(0,T;\R^E),\qquad
 \|Q^\nu-Q\|_{\infty,T}\longrightarrow0.
\end{equation}
Here and below we use the same notation for the represented variables;
$\|\cdot\|_{\infty,T}$ denotes the uniform norm on $[0,T]$.
We take the continuous representative $a_i^\nu=A_\nu(X_i^\nu)$.
The positive cone of $L^p$ is weakly closed, so $a_i\ge0$ almost everywhere.
Testing the weak convergence against $\mathbf1_{[0,t]}$, and using the
uniform convergence of $Q^\nu$, identifies
\[
 Q_i(t)=\int_0^t a_i(s)\,ds.
\]

Define
\[
 M_i^\nu(t)=X_i^\nu(t)-x_i-\int_0^t b_i(X^\nu(s))\,ds.
\]
Let $M$ be defined by the analogous formula with $X$ in place of $X^\nu$.
Since $b$ is linear,
\[
 \|M^\nu-M\|_{\infty,T}
 \le (1+T\|b\|_{\mathrm{op}})
       \|X^\nu-X\|_{\infty,T}\longrightarrow0
 \qquad\text{almost surely}.
\]
To pass the martingale identities, fix $0\le t_1<\cdots<t_m\le s<t$ and a
bounded continuous function $\Phi$ on $(\R_+^E\times\R_+^E)^m$, and set
\[
 F^\nu=\Phi\bigl((X^\nu(t_k),Q^\nu(t_k))_{k=1}^m\bigr),
 \qquad
 F=\Phi\bigl((X(t_k),Q(t_k))_{k=1}^m\bigr).
\]
Then $F^\nu\to F$ almost surely and, because the represented variables have
the original laws, the two martingale identities are
\begin{samepage}
\begin{align}
 \E[(M_i^\nu(t)-M_i^\nu(s))F^\nu]&=0,
 \label{eq:finite-martingale-increment-nu}\\
 \E\Big[\big\{M_i^\nu(t)M_j^\nu(t)-M_i^\nu(s)M_j^\nu(s)
 &-\mathbf1_{\{i=j\}}\lambda_i
   (Q_i^\nu(t)-Q_i^\nu(s))\big\}F^\nu\Big]=0.
 \label{eq:finite-bracket-increment-nu}
\end{align}
\end{samepage}
The $p>2$ estimates give uniform integrability of the increments and of
the products $M_i^\nu M_j^\nu$, the latter being bounded in $L^{p/2}$.
The $Q^\nu$ terms are uniformly integrable by
\eqref{eq:finite-bracket-path-increments}.  Thus the almost-sure convergence in
\eqref{eq:finite-existence-convergence} passes both martingale identities
to the limit.  Taking rational times, then using path continuity and
the monotone-class theorem for the past of $(X,Q)$, shows that each $M_i$
is a continuous martingale in that filtration, and
\begin{equation}\label{eq:finite-relaxed-characteristics}
 X_i(t)=x_i+\int_0^t b_i(X(s))\,ds+M_i(t),
 \qquad
 \langle M_i,M_j\rangle_t
 =\mathbf1_{\{i=j\}}\lambda_i\int_0^t a_i(s)\,ds.
\end{equation}

We now identify $a$.  Choose $\chi_m\in C_c((0,\infty))$ with
$\chi_m=1$ on $[m^{-1},m]$ and $\chi_m=0$ outside
$[(2m)^{-1},2m]$.  Uniform state convergence and uniform convergence
$A_\nu\to A$ on compact subsets of $(0,\infty)$ imply, almost surely
for every $t\ge0$,
\[
 \chi_m(X_i^\nu(t))a_i^\nu(t)
 =\chi_m(X_i^\nu(t))A_\nu(X_i^\nu(t))
 \longrightarrow\chi_m(X_i(t))A(X_i(t)).
\]
At each sample point where \eqref{eq:finite-existence-convergence} holds,
the paths $X^\nu$ are uniformly bounded on $[0,T]$.  Linear growth therefore
gives a common integrable bound in time.  For any bounded Borel function
$\psi:[0,\infty)\to\R$ and every $0<t\le T$, dominated convergence gives
\begin{equation}\label{eq:finite-cutoff-strong-limit}
 \int_0^t\psi(s)\chi_m(X_i^\nu(s))a_i^\nu(s)\,ds
 \longrightarrow
 \int_0^t\psi(s)\chi_m(X_i(s))A(X_i(s))\,ds.
\end{equation}
On the other hand,
\begin{align*}
 &\left|\int_0^t\psi(s)\chi_m(X_i^\nu(s))a_i^\nu(s)\,ds
       -\int_0^t\psi(s)\chi_m(X_i(s))a_i(s)\,ds\right|\\
 &\quad\le
 \|\psi\|_\infty\|\chi_m(X_i^\nu)-\chi_m(X_i)\|_{\infty,T}
       \int_0^t a_i^\nu(s)\,ds\\
 &\qquad+
 \left|\int_0^t\psi(s)\chi_m(X_i(s))(a_i^\nu(s)-a_i(s))\,ds\right|
 \longrightarrow0.
\end{align*}
The first term tends to zero by uniform state convergence and boundedness
of the weakly convergent sequence in $L^p$; the second tends to zero by
weak convergence.  Together with \eqref{eq:finite-cutoff-strong-limit},
this proves
\[
 \int_0^t\psi(s)\chi_m(X_i(s))a_i(s)\,ds
 =\int_0^t\psi(s)\chi_m(X_i(s))A(X_i(s))\,ds.
\]
Thus $a_i=A(X_i)$ almost everywhere on
$\{m^{-1}\le X_i\le m\}$.  Letting $m\to\infty$ gives
\begin{equation}\label{eq:finite-identify-positive}
 a_i(t)=A(X_i(t))\quad\text{for a.e. }t\text{ on }\{X_i(t)>0\}.
\end{equation}
At zero, the occupation-time formula for the continuous semimartingale
$X_i$ gives
\begin{align}
 \lambda_i\int_0^T\mathbf1_{\{X_i(t)=0\}}a_i(t)\,dt
 &=\int_0^T\mathbf1_{\{X_i(t)=0\}}\,d\langle X_i\rangle_t\notag\\
 &=\int_\R\mathbf1_{\{0\}}(y)L_T^y(X_i)\,dy=0.
 \label{eq:finite-occupation-zero}
\end{align}
See \cite[Chapter~VI]{RevuzYor1999}.  Since $a_i\ge0$ and $\lambda_i>0$,
$a_i=0=A(X_i)$ almost everywhere on $\{X_i=0\}$.  Together with
\eqref{eq:finite-identify-positive}, this identifies $a_i=A(X_i)$
everywhere up to $dt\,d\Pp$-null sets.

We can therefore replace $a_i(s)$ by $A(X_i(s))$ in
\eqref{eq:finite-relaxed-characteristics}.  The equivalence following
\eqref{eq:finite-L} gives a weak solution of
\eqref{eq:finite-graph} on an enlarged probability space carrying additional
independent Brownian motions.  Since the extraction above was made on the
local spaces, this is one solution on $[0,\infty)$.

We now turn to uniqueness.  Fix $\nu\in(0,1]$, and let $X$ be any weak
solution of \eqref{eq:finite-graph} with $X(0)=x$.  There are continuous
local martingales $M_i$, $i\in E$, such that
\begin{equation}\label{eq:finite-X-characteristics}
 X_i(t)=x_i+\int_0^t b_i(X(s))\,ds+M_i(t),\qquad
 \langle M_i,M_j\rangle_t
 =\mathbf1_{\{i=j\}}\lambda_i\int_0^tA(X_i(s))\,ds.
\end{equation}
Symmetry cancels migration after summing over $i$, so $\sum_iX_i$ is a
nonnegative local martingale and hence a supermartingale.
The linear-growth estimate \eqref{eq:A-linear-growth} gives
\begin{equation}\label{eq:finite-mass-bracket-bound}
 \sup_{s\le T}\sum_i\E X_i(s)\le\sum_i x_i,\qquad
 \E\langle M_i\rangle_T
 \le\lambda_iA(1)\E\int_0^T(1+X_i(s))\,ds<\infty.
\end{equation}
In particular, each $M_i$ is a square-integrable martingale.

Fix $0<\varepsilon<T$ and $f\in C_b^2(\R_+^E)$, and put
$u(s,z)=P_{T-s}^\nu f(z)$.  Recall from \eqref{eq:Dnu-def} that
$D_\nu=A-A_\nu\ge0$ tends to zero pointwise.  By
Lemma~\ref{lem:finite-backward-regularity},
$u\in C^{1,2}([0,T-\varepsilon]\times\R_+^E)$ and
$\partial_su+\cL_\nu u=0$.  Apply It\^o's formula, using the extension
convention at the start of this section and first stopping on compact
sets.  This gives
\begin{equation}\label{eq:finite-Ito-differential}
\begin{aligned}
 u(T-\varepsilon,X(T-\varepsilon))
 &=P_T^\nu f(x)
   +\frac12\sum_i\lambda_i\int_0^{T-\varepsilon}
            D_\nu(X_i(s))\partial_{ii}u(s,X(s))\,ds\\
 &\quad+\sum_i\int_0^{T-\varepsilon}\partial_i u(s,X(s))\,dM_i(s).
\end{aligned}
\end{equation}
Lemma~\ref{lem:finite-hessian}, $D_\nu\le A$, and
\eqref{eq:finite-mass-bracket-bound} show that the drift is integrable
and the stochastic integral is a true martingale.  Taking expectations gives
\begin{equation}\label{eq:finite-backward-epsilon}
 \E P_\varepsilon^\nu f(X(T-\varepsilon))-P_T^\nu f(x)
 =\frac12\sum_i\lambda_i\E\int_0^{T-\varepsilon}
       D_\nu(X_i(s))\partial_{ii}P_{T-s}^\nu f(X(s))\,ds.
\end{equation}
The right-hand integrands satisfy
\[
 |D_\nu(X_i(s))\partial_{ii}P_{T-s}^\nu f(X(s))|
 \le A(1)\max_{k,\ell}\|\partial_{k\ell}f\|_\infty(1+X_i(s)),
\]
which is integrable by \eqref{eq:finite-mass-bracket-bound}.
On the left, path continuity and the local-uniform terminal limit in
Lemma~\ref{lem:finite-backward-regularity} give
$P_\varepsilon^\nu f(X(T-\varepsilon))\to f(X_T)$ almost surely.  Since
$\|P_\varepsilon^\nu f\|_\infty\le\|f\|_\infty$, the expectations converge
as well.
Dominated convergence therefore yields
\begin{equation}\label{eq:finite-backward-exact}
 \E f(X_T)-P_T^\nu f(x)
 =\frac12\sum_i\lambda_i\E\int_0^T
       D_\nu(X_i(s))\partial_{ii}P_{T-s}^\nu f(X(s))\,ds.
\end{equation}
Taking absolute values and using \eqref{eq:finite-hessian-contraction} gives
\begin{equation}\label{eq:finite-backward-bound}
 |\E f(X_T)-P_T^\nu f(x)|
 \le\frac12\max_{k,\ell}\|\partial_{k\ell}f\|_\infty
       \sum_i\lambda_i\E\int_0^T D_\nu(X_i(s))\,ds.
\end{equation}
By Proposition~\ref{prop:regularization-general}, $D_\nu(r)\to0$ for
every $r\ge0$ as $\nu\downarrow0$.  Since
$0\le D_\nu(X_i(s))\le A(1)(1+X_i(s))$, dominated convergence and
\eqref{eq:finite-mass-bracket-bound} make the right side tend to zero.
Thus, for every $T\ge0$,
\begin{equation}\label{eq:finite-marginal-limit}
 \E f(X_T)=\lim_{\nu\downarrow0}P_T^\nu f(x).
\end{equation}
The right side is deterministic and independent of the chosen solution.

For a deterministic start, every weak solution solves the $\cL$-martingale
problem on $C_b^2(\R_+^E)$ by \eqref{eq:finite-mass-bracket-bound} and
It\^o's formula.  For general initial laws, take the countable rational
algebra $\mathcal A_0$ generated by $1$, a countable family of smooth
compactly supported tests dense locally in $C^2$, and smooth compactly
supported cutoffs of $x_i$ and $x_ix_j$, one for each polynomial and
each integer $n\ge1$.  Choose each cutoff to agree with its polynomial on
$\{\sum_kx_k\le n\}$ and to vanish on $\{\sum_kx_k\ge n+1\}$.  Each $g\in\mathcal A_0$
is constant outside a compact set, so $\cL g$ is bounded and Borel.
Under every weak solution, with any initial law,
\[
 M_t^g=g(X_t)-g(X_0)-\int_0^t\cL g(X_r)\,\dd r
\]
is a martingale.

Conversely, let $\mathbf P$ solve this countable martingale problem on
$C([0,\infty),\R_+^E)$, first with $X_0=x$ deterministic.
Set $\tau_n=\inf\{t:\sum_iX_i(t)\ge n\}$.
The cutoffs give the martingale identities for $M^g_{t\wedge\tau_n}$
with $g(z)=z_i$ and $g(z)=z_iz_j$, and hence the stopped decomposition
and brackets in \eqref{eq:finite-X-characteristics}.  The sum
$\sum_iX_i(t\wedge\tau_n)$ is a nonnegative martingale.
Fatou's lemma gives $\sum_i\E_{\mathbf P}X_i(t)\le\sum_i x_i$ as
$n\uparrow\infty$.  Thus \eqref{eq:finite-mass-bracket-bound} holds and the
coordinate martingale parts are square-integrable.  Their sum is the
martingale part of the total mass $\Sigma=\sum_iX_i$, so
$\mathbf E_{\mathbf P}\sup_{s\le T}\Sigma_s^2<\infty$ by Doob's inequality.
This bound also removes the stops in the coordinate-product identities:
on $[0,T]$ their absolute values are bounded by
$C_{T,Q,\lambda,A}(1+\sup_{s\le T}\Sigma_s^2)$.
It\^o's formula and \eqref{eq:finite-mass-bracket-bound} now give the full
$C_b^2(\R_+^E)$ martingale problem.  By the equivalence following
\eqref{eq:finite-L}, $\mathbf P$ is the law of a weak solution.
In particular, \eqref{eq:finite-marginal-limit} holds under
$\mathbf P$.  Since $C_c^\infty(\R^E)$ determines probability measures,
the one-time marginal law is unique for every deterministic initial state.

For a general initial law $\mu$, let $(\mathbf P_x)_x$ be a regular
conditional distribution of $\mathbf P$ given $X_0=x$.  For rational
$0\le s<t$, take $H$ to be the indicator of a member of a countable
generating $\pi$-system of cylinder events for the canonical past at $s$.
Fix $g\in\mathcal A_0$.
For every bounded Borel function $a$, the martingale identity gives
\[
 0=\mathbf E_{\mathbf P}[a(X_0)H(M_t^g-M_s^g)]
   =\int a(x)\mathbf E_{\mathbf P_x}[H(M_t^g-M_s^g)]\,\mu(\dd x).
\]
Countability gives one $\mu$-null exceptional set outside which all these
identities hold.  A monotone-class argument and continuity of $M^g$
show that $\mathbf P_x$ solves the same countable martingale problem
from $x$, for $\mu$-almost every $x$.  Its one-time laws are therefore
given by \eqref{eq:finite-marginal-limit}.

Consequently, if $\mathbf P$ and $\mathbf Q$ solve the $\cL$-martingale
problem on $\mathcal A_0$ and have the same initial law $\mu$, then, for every bounded
Borel $\Phi$ and $t\ge0$,
\[
 \mathbf E_{\mathbf P}\Phi(X_t)
 =\int\mathbf E_{\mathbf P_x}\Phi(X_t)\,\mu(\dd x)
 =\int\mathbf E_{\mathbf Q_x}\Phi(X_t)\,\mu(\dd x)
 =\mathbf E_{\mathbf Q}\Phi(X_t).
\]
For each $g\in\mathcal A_0$, both $g$ and $\cL g$ are bounded, so this
disintegration requires no moment assumption on $\mu$.  The one-time
marginal criterion \cite[Theorem~4.4.2 and Corollary~4.4.3]{EthierKurtz1986}
now gives $\mathbf P=\mathbf Q$.
Thus the full path law is unique, and in particular so is the law of every
weak solution of \eqref{eq:finite-graph}.
\end{proof}

\section{Key propositions and proof of the uniqueness part of the main theorem}
\label{sec:proof-overview}

Throughout this section, the \emph{one-time marginal law} at a deterministic
time $T$ is the law of the random function $U_T(\cdot)\in C_+(\T)$.
We now isolate four results
from which the uniqueness assertion of Theorem~\ref{thm:main} follows.
After stating them and proving the finite-dimensional input, we complete the
uniqueness deduction; Section~\ref{sec:projection} supplies the comparison
estimates used in that deduction.

The finite-dimensional calculation above is the model.  When $A$ is continuous at
zero, one can choose smooth concave diffusion coefficients $A_\nu$ with $A_\nu\to A$
locally uniformly on $[0,\infty)$.  When $A(0)=0<A(0+)$, such convergence at
zero is impossible.  We instead use $A_\nu\le A$, the
coefficient-regularization gap $D_\nu:=A-A_\nu$, and dominated convergence, just as in
\eqref{eq:finite-backward-exact}.

We do not discretize the equation with the possibly singular noise
coefficient $\sigma=\sqrt A$.  We first replace its diffusion coefficient $A$ by the
smooth concave approximation $A_\nu$ from
Proposition~\ref{prop:regularization-general}; the regularized noise
coefficient is $\sqrt{A_\nu}$.  This is what we mean by
\emph{regularization}.  Since
\[
 \sqrt{A_\nu(r)}\sim\sqrt{c_\nu}\,r^{1/2}\qquad(r\downarrow0),
\]
the Yamada--Watanabe criterion gives a canonical regularized lattice diffusion for every
fixed $\nu$.  More precisely, the sign $A_\nu''\le0$ makes the two-label
Feynman--Kac weight sub-Markov and gives the Hessian contraction used below.
We first
send the lattice mesh $h$ to zero with $\nu$ fixed and only afterwards send
$\nu$ to zero.

To compare an SPDE solution with the regularized lattice diffusion, use
the periodic grid
\[
 h=N^{-1},\qquad \Lambda_h=\{0,\ldots,N-1\},\qquad
 \xi_i=ih\in\T,
\]
where $N\ge2$ is an integer.  Fix a nonnegative, symmetric function
$\rho\in C_c^\infty(\R)$ supported in $(-1/4,1/4)$ with
$\int_\R\rho=1$, and define its periodic rescaling by
\[
 \rho_\eps(x)=\sum_{k\in\Z}\eps^{-1}
 \rho\!\left(\frac{x+k}{\eps}\right),\qquad x\in\T,\quad 0<\eps<1.
\]
For an averaging scale $0<\eps_h<1$, we first form the spatially averaged profile
\[
 (\rho_{\eps_h}*U_t)(x)
 =\int_\T\rho_{\eps_h}(x-y)U_t(y)\,\dd y.
\]
Since the kernel is nonnegative and has integral one, this is a weighted
average of the values of $U_t$ within distance $\eps_h/4$ of $x$.
We then evaluate this averaged profile at each grid point $\xi_i$,
obtaining the finite vector
\[
 \bigl((\rho_{\eps_h}*U_t)(\xi_i)\bigr)_{i\in\Lambda_h}.
\]
Each component is thus a local spatial average centered at one grid
point.  This is the projection used in \eqref{eq:overview-projection}.

Choose the averaging scale in the window
\[
 h^{4/7}\ll\eps_h\ll1,\qquad \eps_h=\sqrt h.
\]
The lower bound on the window size makes the heat-operator error
$C h^2\eps_h^{-7/2}$ vanish. The global Hessian modulus of
Proposition~\ref{prop:collision} controls the covariances of overlapping
averages whenever $\eps_h\to0$; it imposes no additional lower bound on
the exponent of a power scale. Also $h/\eps_h\to0$, so the averaging
window contains many grid cells and the partition error vanishes.
The choice $\eps_h=\sqrt h$ balances the heat error and the
coefficient-averaging error at order $h^{1/4}$.

\subsection{The continuum and lattice inputs}

The first input consists of estimates for solutions with a fixed deterministic
initial profile, independently of any approximation.

\begin{proposition}[Universal continuum estimates]
\label{prop:overview-continuum-input}
Fix a deterministic initial profile $u_0\in C_+(\T)$.
Every nonnegative solution $U$ of \eqref{eq:spde-intro} started from $u_0$
satisfies, for every $t\ge0$ and $x\in\T$,
\begin{equation}\label{eq:overview-first-moment}
 \E U_t(x)\le (S_tu_0)(x).
\end{equation}
Moreover, for every $T<\infty$,
\begin{equation}\label{eq:overview-A-moment}
 \sup_{0\le t\le T}\sup_{x\in\T}\E A(U_t(x))<\infty.
\end{equation}
For every $0<\eta<T$, there is $C_{\eta,T}<\infty$ such that
\begin{equation}\label{eq:overview-spatial-input}
 \sup_{\eta\le t\le T}\E|U_t(x)-U_t(y)|^2
 \le C_{\eta,T}d_\T(x,y),
 \qquad x,y\in\T,
\end{equation}
and
\begin{equation}\label{eq:overview-initial-input}
 \E\|U_t-u_0\|_{L^1(\T)}\longrightarrow0
 \qquad(t\downarrow0).
\end{equation}
Finally, for $0\le a\le b\le T$, with
\begin{equation}\label{eq:overview-D-functional}
 \mathfrak D_{\nu,a,b}(U)
 :=\E\int_a^b\int_\T [A(U_s(x))-A_\nu(U_s(x))]\,\dd x\,\dd s,
\end{equation}
one has
\begin{equation}\label{eq:overview-D-vanishing}
 \mathfrak D_{\nu,0,T}(U)\longrightarrow0
 \qquad(\nu\downarrow0).
\end{equation}
\end{proposition}

For example, if $A(r)=r$ and $U_0(x)=Z$ for an almost surely finite
$Z\ge0$ with $\E Z=\infty$, then $\E A(U_0(x))=\infty$ in
\eqref{eq:overview-A-moment}. The extension of Theorem~\ref{thm:main}
to arbitrary initial laws follows by disintegration in
Lemma~\ref{lem:overview-solution-law}.

For the second input, use the grid defined above and let
\[
 \Delta_hx_i=h^{-2}(x_{i+1}-2x_i+x_{i-1}).
\]
All lattice indices in this formula and below are interpreted modulo $N$.
For a fixed regularization parameter $\nu\in(0,1]$, the regularized lattice diffusion is
\begin{equation}\label{eq:overview-lattice}
 dX_i^{h,\nu}=\frac12\Delta_hX_i^{h,\nu}\,dt
 +h^{-1/2}\sqrt{A_\nu(X_i^{h,\nu})}\,dB_i.
\end{equation}
Its semigroup is $P_t^{h,\nu}$.  For a smooth real function $\varphi$, define
\begin{equation}\label{eq:overview-F}
 F_h^\varphi(x)=\exp\left\{\ii h\sum_{i\in\Lambda_h}\varphi(\xi_i)x_i\right\}.
\end{equation}
The exponential is chosen because its expectations are characteristic
functionals and hence determine the law.  The derivative estimate below is
not specifically Fourier analytic: the same calculation applies to
$G(h\sum_i\varphi(\xi_i)x_i)$ when $G\in C_b^2(\R)$.

The second input supplies the finite-dimensional backward function used to
test every SPDE solution.  Here \emph{weak-Feller} means that $P_t$ maps
bounded continuous functions to bounded continuous functions; it is not a
claim about strong continuity on $C_b$.

\begin{proposition}[Mesh-uniform backward lattice calculus]
\label{prop:overview-lattice-input}
The following assertions hold for every $h=N^{-1}$ and $\nu\in(0,1]$.
\begin{enumerate}[label=\textup{(\roman*)}]
\item For every $x\in\R_+^{\Lambda_h}$, the lattice equation
\eqref{eq:overview-lattice} has a unique nonnegative strong solution and
defines a stochastically continuous weak-Feller semigroup $P^{h,\nu}$.
\item For every smooth real $\varphi$, $t\ge0$,
$x\in\R_+^{\Lambda_h}$, and $i,j\in\Lambda_h$,
\begin{equation}\label{eq:overview-derivatives}
 |\partial_iP_t^{h,\nu}F_h^\varphi(x)|\le h\|\varphi\|_\infty,
 \qquad
 |\partial_{ij}P_t^{h,\nu}F_h^\varphi(x)|
 \le h^2\|\varphi\|_\infty^2.
\end{equation}
\item For $T>0$,
\[
 V_h^\nu(t,z):=P_{T-t}^{h,\nu}F_h^\varphi(z),
 \qquad 0\le t\le T,
\]
is $C^{1,2}$ on $[0,T)\times\R_+^{\Lambda_h}$, its first and second
spatial derivatives extend continuously from the interior to all of
$\R_+^{\Lambda_h}$, including boundary points where one or more coordinates
vanish, and
\begin{equation}\label{eq:overview-backward-equation}
\partial_tV_h^\nu(t,z)
+\frac12\sum_i(\Delta_hz)_i\partial_iV_h^\nu(t,z)
+\frac1{2h}\sum_iA_\nu(z_i)\partial_{ii}V_h^\nu(t,z)=0
\end{equation}
for $t<T$. It also holds at $t=T$ with the time derivative
taken from the left. Moreover,
$V_h^\nu(t,\cdot)\to F_h^\varphi$ locally uniformly as $t\uparrow T$.
\end{enumerate}
\end{proposition}

\begin{proof}
Take
\[
 E=\Lambda_h,\qquad Q=\frac12\Delta_h,\qquad
 \lambda_k=h^{-1}\quad(k\in\Lambda_h).
\]
Then $Q$ is symmetric and conservative, $b_k(x)=(\Delta_hx)_k/2$, and
\eqref{eq:finite-graph-nu} is exactly \eqref{eq:overview-lattice}.
Lemma~\ref{lem:finite-regularized} gives the unique nonnegative strong
solution.  The continuity in the initial state proved there is precisely the
weak-Feller property, and continuity of the paths gives stochastic continuity.  This
proves part~\textup{(i)}.

Write $\varphi_k=\varphi(\xi_k)$.  Since $|F_h^\varphi|=1$,
\[
 \partial_kF_h^\varphi=\ii h\varphi_kF_h^\varphi,
 \qquad
 \partial_{k\ell}F_h^\varphi=-h^2\varphi_k\varphi_\ell F_h^\varphi.
\]
The derivative-label identities, and hence
Lemma~\ref{lem:finite-hessian}, extend by complex linearity.  Applying the
same absolute-value argument gives \eqref{eq:overview-derivatives} with the
displayed constants.  This proves part~\textup{(ii)}; no heat-kernel estimate
or additional label argument beyond Lemma~\ref{lem:finite-hessian} is needed
here.  Finally,
Lemma~\ref{lem:finite-backward-regularity}, with the same specialization and
applied to the real and imaginary parts of $f=F_h^\varphi$, gives the
closed-orthant regularity, backward equation, and local-uniform terminal
convergence in part~\textup{(iii)}.
\end{proof}

\subsection{The continuum-to-lattice comparison and uniqueness on path space}

The next proposition is the bridge from an SPDE solution to the
regularized lattice semigroup.  It compares expectations; it does not claim
that an SPDE solution is the pathwise limit of lattice solutions.  For a solution $U$ started from a deterministic profile $u_0$, define
\begin{equation}\label{eq:overview-projection}
 Z_i^{h,U}(t)=(\rho_{\eps_h}*U_t)(\xi_i).
\end{equation}
Here $i$ ranges over the whole lattice; in vector notation,
\[
 Z_t^{h,U}:=\bigl(Z_i^{h,U}(t)\bigr)_{i\in\Lambda_h}
 \in\R_+^{\Lambda_h}.
\]
Testing the mild equation against the smooth function
$y\mapsto\rho_{\eps_h}(\xi_i-y)$---equivalently, using the
distributional-in-space formulation of the SPDE---gives, for every $i$,
\[
 Z_i^{h,U}(t)=Z_i^{h,U}(0)
 +\frac12\int_0^t(\rho_{\eps_h}''*U_s)(\xi_i)\,\dd s
 +M_i^{h,U}(t).
\]
Here $M^{h,U}$ is a continuous local martingale for the original completed,
right-continuous filtration; thus the display is an identity of continuous
semimartingales, not a pointwise PDE identity.  Its predictable covariations
satisfy
\[
 \dd\langle M_i^{h,U},M_j^{h,U}\rangle_t
 =\left[\int_\T
 \rho_{\eps_h}(\xi_i-y)\rho_{\eps_h}(\xi_j-y)A(U_t(y))\,\dd y
 \right]\dd t.
\]
The matrix whose $(i,j)$ entry is the quantity in square brackets is the
\emph{predictable covariance-density matrix of the projected martingale}; we
also call it the projected diffusion matrix.  Thus $Z^{h,U}$ is a
finite-dimensional semimartingale.  Set
\[
 V_h^\nu(t,z):=P_{T-t}^{h,\nu}F_h^\varphi(z),
 \qquad 0\le t\le T.
\]
Apply It\^o's formula first on $[\eta,T-a]$, where $a>0$, and then let
$a\downarrow0$.  Using the backward equation for $V_h^\nu$ gives
\begin{equation}\label{eq:overview-Ito-differential}
 \dd V_h^\nu(t,Z_t^{h,U})
 =\bigl(\cH_h^U(t)+\cN_h^U(t)\bigr)\,\dd t+\dd\mathcal M_t,
\end{equation}
where
\begin{equation}\label{eq:overview-heat-defect}
 \cH_h^U(t)
 =\frac12\sum_i\partial_iV_h^\nu(t,Z_t^{h,U})
 \left[(\rho_{\eps_h}''*U_t)(\xi_i)
       -\Delta_hZ_i^{h,U}(t)\right]
\end{equation}
and
\begin{equation}\label{eq:overview-noise-defect}
\begin{aligned}
 \cN_h^U(t)={}&\frac12\sum_{i,j}
 \left[\int_\T
 \rho_{\eps_h}(\xi_i-y)\rho_{\eps_h}(\xi_j-y)A(U_t(y))\,\dd y
 \right]
 \partial_{ij}V_h^\nu(t,Z_t^{h,U})\\
 &-\frac1{2h}\sum_i A_\nu(Z_i^{h,U}(t))
 \partial_{ii}V_h^\nu(t,Z_t^{h,U}).
\end{aligned}
\end{equation}
We call $\cH_h^U$ the heat defect and $\cN_h^U$ the diffusion-matrix defect.
The gradient bound makes the localized stochastic integral square-integrable,
hence a true martingale.  Integrating
\eqref{eq:overview-Ito-differential} over $[\eta,T]$ and taking expectations
therefore gives the next identity.
\begin{equation}\label{eq:overview-master}
 \E F_h^\varphi(Z_T^{h,U})
 -\E P_{T-\eta}^{h,\nu}F_h^\varphi(Z_\eta^{h,U})
 =\E\int_\eta^T(\cH_h^U+\cN_h^U)\,\dd t.
\end{equation}
The main point is to control the defect integral by the
coefficient-regularization gap in \eqref{eq:overview-D-functional}.
Fix $\nu\in(0,1]$ and take $\eps_h=\sqrt h$. The global comparison in
Proposition~\ref{prop:collision} applies for every remaining semigroup time
in $[0,T]$, so no auxiliary short coupling time is required.
Let
\begin{equation}\label{eq:overview-lattice-reference}
 z_0^h(i)=(\rho_{\eps_h}*u_0)(\xi_i),
 \qquad
 \mathcal R_{h,\eta}^\nu(u_0;T,\varphi)
 :=P_{T-\eta}^{h,\nu}F_h^\varphi(z_0^h).
\end{equation}
This deterministic quantity is the common lattice reference value for all
solutions starting from $u_0$.

\begin{proposition}[Comparison with the deterministic lattice reference value]
\label{prop:overview-comparison}
Let $U$ be any nonnegative solution starting from deterministic
$u_0$, let $T>0$, and let $\varphi\in C^\infty(\T)$ be real.  For every fixed
$\nu\in(0,1]$ and $0<\eta<T$, with $h=N^{-1}$ and
$\eps_h={\sqrt h}$,
\begin{equation}\label{eq:overview-errors-vanish}
 \limsup_{h\downarrow0}
 \E\int_\eta^T\bigl(|\cH_h^U(t)|+|\cN_h^U(t)|\bigr)\,\dd t
 \le C_\varphi\mathfrak D_{\nu,\eta,T}(U).
\end{equation}
With the reference value from
\eqref{eq:overview-lattice-reference}, one also has
\begin{equation}
\begin{aligned}
 &\limsup_{h\downarrow0}
 \left|
 \E e^{\ii\langle U_T,\varphi\rangle}
 -\mathcal R_{h,\eta}^\nu(u_0;T,\varphi)
 \right|\\
 &\qquad\le
 C_{T,\varphi}\mathfrak D_{\nu,\eta,T}(U)
 +\|\varphi\|_\infty
   \E\|U_\eta-u_0\|_{L^1(\T)}.
\end{aligned}
\label{eq:overview-fixed-eta-comparison}
\end{equation}
Consequently,
\begin{equation}\label{eq:overview-central-comparison}
 \limsup_{\eta\downarrow0}\limsup_{h\downarrow0}
 \left|
 \E e^{\ii\langle U_T,\varphi\rangle}
 -\mathcal R_{h,\eta}^\nu(u_0;T,\varphi)
 \right|
 \le C_{T,\varphi}\mathfrak D_{\nu,0,T}(U).
\end{equation}
The constants multiplying the coefficient-regularization gap are independent of the
SPDE solution, $h$, $\eta$, and $\nu$.
\end{proposition}

For a power scale $\eps_h=h^\kappa$, the remaining restrictions are
$0<\kappa<4/7$: the scale tends to zero, $h/\eps_h\to0$, and
$h^2\eps_h^{-7/2}\to0$. We use $\kappa=1/2$.

The global Hessian estimate applies at zero and at arbitrarily large
configurations, so the mixed-error proof requires no small-positive-state
or upper-state cutoff. A possible jump of $A$ at zero is handled by the
prescribed value $A(0)=0$, integrability of $A(U)$, and the later removal
of $D_\nu=A-A_\nu$ by dominated convergence. No continuity of $A$ at zero
is used.

The final input promotes equality of the one-time marginal laws to uniqueness
in law for the solution process.  For
$\phi_1,\ldots,\phi_m\in C^\infty(\T)$ and
$f\in C_c^\infty(\R^m)$, set
\[
 F(u)=f\bigl(\langle u,\phi_1\rangle,\ldots,
                 \langle u,\phi_m\rangle\bigr)
\]
and define the continuum cylinder generator by
\begin{equation}\label{eq:overview-cylinder-generator}
\begin{aligned}
 \cL^{\rm cyl}F(u)={}&\frac12\sum_{j=1}^m f_j
       \langle u,\phi_j''\rangle\\
 &+\frac12\sum_{j,k=1}^m f_{jk}
       \int_\T A(u(x))\phi_j(x)\phi_k(x)\,\dd x,
\end{aligned}
\end{equation}
where the derivatives of $f$ are evaluated at the vector of pairings.

\begin{lemma}[One-time marginal laws determine the solution law]
\label{lem:overview-solution-law}
Let $E=C_+(\T)$ and let $U$ be the coordinate process on
$\Omega_E=C([0,\infty),E)$.  There is a countable separating algebra
$\mathcal D_0$ of smooth cylinder functions on $E$, containing the constants,
with the following properties.  For a continuous $E$-valued path, set
\[
 \tau_n=\inf\{t\ge0:\|U_t\|_\infty\ge n\},
 \qquad \inf\varnothing:=\infty,
\]
and, for $F\in\mathcal D_0$, put
\begin{equation}\label{eq:localized-cylinder-martingale}
 M_t^{F,n}=F(U_{t\wedge\tau_n})-F(U_0)
 -\int_0^{t\wedge\tau_n}\cL^{\rm cyl}F(U_s)\,\dd s.
\end{equation}
For a Borel probability measure $\mu$ on $E$, a solution of the localized
$(\cL^{\rm cyl},\mathcal D_0)$-martingale problem with initial law $\mu$ is a
probability law $\mathbf P$ on $\Omega_E$ such that
$\mathbf P\circ U_0^{-1}=\mu$ and every $M^{F,n}$ is a martingale for the
completed, right-continuous augmentation of the canonical filtration
$\mathcal F_t^U=\sigma(U_s:0\le s\le t)$.  No moment condition on $\mu$ is
imposed.
\begin{enumerate}[label=\textup{(\roman*)}]
\item The law of every nonnegative weak solution solves this localized
martingale problem.  Conversely, every solution of this localized martingale
problem has, after enlargement of the filtered probability space, a
representation of the form~\eqref{eq:mild}, with its specified initial law,
and hence is a weak solution in the sense of the Introduction.
\item Suppose that, from every deterministic $u\in E$, all solutions of the
localized $(\cL^{\rm cyl},\mathcal D_0)$-martingale problem with $U_0=u$ have
the same one-time marginal law for every $t\ge0$.  Then any two solutions with
the same Borel probability initial law $\mu$ have the same law on
$C([0,\infty),E)$.  No moment assumption on $\mu$ is required.
\end{enumerate}
\end{lemma}

\begin{proof}
Choose a countable family of smooth spatial tests dense in $C^2(\T)$.
For every finite tuple from it, use cylinder functions whose outer
functions belong to a countable family in $C_c^\infty(\R^m)$ dense in
$C^2$ on compact sets. Include smooth cutoffs of $z_i$ and $z_i z_j$
that agree with these polynomials on every prescribed integer ball.
Take the rational algebra generated by these cylinders and $1$.
It separates continuous fields. Before $\tau_n$ each tuple of pairings
stays in a deterministic ball, so the cutoff tests give its drift and
all its covariations.
\smallskip\noindent\emph{Forward implication in part~\textup{(i)}.}
On each stopped interval, stochastic Fubini turns the mild equation into the
distributional-in-space equation.  Its coordinate martingales satisfy
\[
 \langle M^\phi,M^\psi\rangle_t
 =\int_0^t\int_\T A(U_s(x))\phi(x)\psi(x)\,\dd x\,\dd s,
\]
and It\^o's formula gives \eqref{eq:overview-cylinder-generator}.  Stopping at
$\tau_n$ gives \eqref{eq:localized-cylinder-martingale} for every
$F\in\mathcal D_0$.

\smallskip\noindent\emph{Converse implication in part~\textup{(i)}.}
The stopped identities and approximation in $\mathcal D_0$ recover the
coordinate local martingales $M^\phi$ and all cross-brackets, first for the
countable test family and then, by density, for every smooth $\phi,\psi$.
For every $T,n<\infty$, monotonicity of $A$ gives the pathwise bound
\begin{equation}\label{eq:localized-A-integrability}
 \int_0^{T\wedge\tau_n}\int_\T A(U_s(x))\,\dd x\,\dd s
 \le T A(n)<\infty.
\end{equation}
Thus the stopped coordinate martingales are square-integrable without any
integrability assumption on $U_0$.  They extend to stopped orthogonal
martingale measures with covariance
\[
 \1_{\{s\le\tau_n\}}A(U_s(x))\,\dd s\,\dd x.
\]
The stopped measures are consistent in $n$; since path continuity implies
$\tau_n\uparrow\infty$, patching them produces an orthogonal local martingale
measure $M$ with covariance measure $A(U_s(x))\,\dd s\,\dd x$.

On an enlargement carrying an independent white noise $\widetilde W$, define
\[
 W(\dd s,\dd x)
 =\1_{\{A(U_s(x))>0\}}A(U_s(x))^{-1/2}M(\dd s,\dd x)
  +\1_{\{A(U_s(x))=0\}}\widetilde W(\dd s,\dd x).
\]
Then $W$ is space-time white noise and
$M(\dd s,\dd x)=\sqrt{A(U_s(x))}\,W(\dd s,\dd x)$.  The added independent
noise fills only the zero-bracket set, where multiplication by
$\sqrt{A(U)}$ makes it invisible.  Testing with the backward heat semigroup
now gives \eqref{eq:mild}; see \cite[Sections~2--3]{Walsh1986}.  This
reconstruction is needed for the converse identification of the martingale
problem with the SPDE solution class; part~\textup{(ii)} itself uses only the
stopped martingale identities.

\smallskip\noindent\emph{Disintegration and part~\textup{(ii)}.}
Let $\mathbf P$ solve the localized cylinder martingale problem with initial
law $\mu$, and disintegrate it on the Polish canonical path space:
\[
 \mathbf P=\int_E\mathbf P_u\,\mu(\dd u),\qquad
 \mathbf P_u(U_0=u)=1
\]
for $\mu$-almost every $u$.  Let $H$ range over a countable algebra of bounded
cylinder functions of finitely many past coordinates at rational times.  For
every $F\in\mathcal D_0$, $n\in\N$, rational $0\le s<t$, and bounded Borel
$b:E\to\R$, the stopped martingale identity gives
\begin{equation}\label{eq:localized-disintegration-identity}
\begin{aligned}
 0
 &=\mathbf E_{\mathbf P}
   \left[b(U_0)H(M_t^{F,n}-M_s^{F,n})\right]\\
 &=\int_E b(u)\,\mathbf E_{\mathbf P_u}
   \left[H(M_t^{F,n}-M_s^{F,n})\right]\mu(\dd u).
\end{aligned}
\end{equation}
Hence the inner expectation vanishes for $\mu$-almost every $u$.
Countability gives one exceptional $\mu$-null set valid simultaneously for
every $F,n,s,t,$ and $H$.  The monotone-class theorem and continuity of the
stopped processes extend the identities to all bounded canonical-past tests
and all times.  Thus $\mathbf P_u$ solves the deterministic-start localized
martingale problem for $\mu$-almost every $u$.

It follows that any two solutions $\mathbf P$ and $\mathbf Q$ with initial
law $\mu$ have the same one-time marginals.  Indeed, for every bounded Borel
$\Phi:E\to\R$,
\[
 \mathbf E_{\mathbf P}\Phi(U_t)
 =\int_E\mathbf E_{\mathbf P_u}\Phi(U_t)\,\mu(\dd u)
 =\int_E\mathbf E_{\mathbf Q_u}\Phi(U_t)\,\mu(\dd u)
 =\mathbf E_{\mathbf Q}\Phi(U_t).
\]
No first moment of $\mu$ is used: the conditional identities are stopped and
the mixture identity uses bounded tests.  In particular,
$\int_E\|u\|_\infty\mu(\dd u)$ may be infinite.  Such a moment would be
needed only for an unstopped $L^1$ identity involving unbounded coordinate
functions.

To recover joint laws, suppose two solutions agree at observation times
$t_1<\cdots<t_k=s$. Tilt each law by the same bounded nonnegative
function $H$ of these observations, dividing by its common positive
expectation. Under each tilted law the path shifted to $s$ solves the
localized problem with the tilted law of $U_s$ as its initial law.
For the shifted identity, multiply each increment by $H$ and a bounded
test of the shifted path up to the start of that increment. Restrict
first to $\{\sup_{v\le s}\|U_v\|_\infty<N\}$ with $N>n$. On this
event, stopping the future path at its exit from level $n$ occurs no
later than the original exit from level $N$, so optional stopping gives
the identity. Let $N\uparrow\infty$. The increments stopped at level $n$
are bounded on every finite time interval, and path continuity removes
the restriction on the past.
The two tilted initial laws agree. One-time uniqueness for this common
initial law gives equal expectations of $H\Phi(U_{s+t})$ for every
bounded Borel $\Phi$ and $t>0$. Induction gives all finite-dimensional
laws, which determine the law on the continuous path space.
Finally, once deterministic-start path laws are unique, the map
$u\mapsto\mathbf P_u$ can be chosen Borel.  Indeed, the countable stopped
martingale relations define a Borel graph in the product of $E$ and the
space of probability laws on $\Omega_E$, and each nonempty deterministic
section is the singleton $\{\mathbf P_u\}$.  Therefore
\[
 \mathbf P_\mu:=\int_E\mathbf P_u\,\mu(\dd u)
\]
is well defined and solves the localized martingale problem with initial law
$\mu$.  Part~\textup{(i)} reconstructs from it a weak SPDE solution.  This
also proves the arbitrary-initial-law assertion in Theorem~\ref{thm:main}
once deterministic-start existence has been established.
\end{proof}

\subsection{Proof of the uniqueness assertion in
Theorem~\ref{thm:main}}

\begin{proof}
Let $U$ and $\widetilde U$ be two solutions starting from the same
deterministic initial condition $u_0$.  Fix $T>0$, a smooth real $\varphi$, and
$\nu\in(0,1]$.  For every $h$ and $\eta$, both solutions are compared with
the same deterministic quantity
$\mathcal R_{h,\eta}^\nu(u_0;T,\varphi)$.  For fixed $\eta$, the triangle
inequality and \eqref{eq:overview-fixed-eta-comparison}, applied first to
$U$ and then to $\widetilde U$, give after $h\downarrow0$
\begin{align*}
 &\left|\E e^{\ii\langle U_T,\varphi\rangle}
       -\E e^{\ii\langle\widetilde U_T,\varphi\rangle}\right|\\
 &\quad\le C_{T,\varphi}
 \left[\mathfrak D_{\nu,\eta,T}(U)
       +\mathfrak D_{\nu,\eta,T}(\widetilde U)\right]\\
 &\qquad+\|\varphi\|_\infty
 \left[\E\|U_\eta-u_0\|_{L^1(\T)}
       +\E\|\widetilde U_\eta-u_0\|_{L^1(\T)}\right].
\end{align*}
The common lattice quantity has canceled; in particular, its convergence is
neither asserted nor needed.  Letting $\eta\downarrow0$, using
Proposition~\ref{prop:overview-continuum-input} and monotone convergence for
the nonnegative coefficient-regularization gap, gives
\begin{align*}
 &\left|\E e^{\ii\langle U_T,\varphi\rangle}
       -\E e^{\ii\langle\widetilde U_T,\varphi\rangle}\right|\\
 &\qquad\le C_{T,\varphi}
 \left[\mathfrak D_{\nu,0,T}(U)
       +\mathfrak D_{\nu,0,T}(\widetilde U)\right].
\end{align*}
Now let $\nu\downarrow0$.
Proposition~\ref{prop:overview-continuum-input} makes the right side vanish.
Thus the characteristic functionals agree for every smooth real
$\varphi$.  A countable smooth Fourier family and all of its finite real
linear combinations determine probability laws on $C_+(\T)$, so $U_T$ and
$\widetilde U_T$ have the same law for every $T$ and every deterministic
initial condition.  Lemma~\ref{lem:overview-solution-law} now gives uniqueness
in law on $C([0,\infty),C_+(\T))$.

The order of limits is therefore
\[
 h\downarrow0,\qquad \eta\downarrow0,\qquad \nu\downarrow0;
\]
no joint $(h,\nu)$ limit is used.  Weak existence is proved separately in
Section~\ref{sec:existence}.
\end{proof}

\section{Proof of Proposition~\ref{prop:overview-comparison}}
\label{sec:projection}

This section proves the comparison estimate that drives the uniqueness
argument.  The goal is concrete.  For an arbitrary SPDE solution $U$ and
test function $\varphi$, we compare
\(\E e^{\ii\langle U_T,\varphi\rangle}\) with the deterministic lattice
quantity $\mathcal R_{h,\eta}^\nu(u_0;T,\varphi)$ from \eqref{eq:overview-lattice-reference}.
The same lattice quantity is used for every solution with initial condition
$u_0$, so it cancels when two solutions are compared.

The comparison has four steps.
\begin{enumerate}[label=\textup{\arabic*.}]
\item Average $U$ over a spatial window $\eps_h$ and evaluate the
averaged profile at the grid points of mesh $h$.  This produces a
finite-dimensional semimartingale $Z^h$.
\item Evaluate the backward lattice function
$P_{T-t}^{h,\nu}F_h^\varphi$ at $Z_t^h$.
\item Apply It\^o's formula.  The backward lattice equation cancels the main
terms, leaving only a heat-operator error and a diffusion-matrix error.
\item Choose $\eps_h$ so that both errors vanish as $h\downarrow0$, apart
from the coefficient-regularization gap $D_\nu$.  This gap
vanishes only afterward, as $\nu\downarrow0$.
\end{enumerate}

\subsection{Key inputs and proof of
Proposition~\ref{prop:overview-comparison}}
\label{sec:projection-key-inputs}

We retain the notation of Section~\ref{sec:proof-overview} and fix
$U,\nu,T,\varphi$ as in Proposition~\ref{prop:overview-comparison}.
For brevity, write $Z^h=Z^{h,U}$, $\cH_h=\cH_h^U$, and
$\cN_h=\cN_h^U$.  The projected coordinate
\[
 Z_i^h(t)=(\rho_{\eps_h}*U_t)(\xi_i)
\]
is the average of the random function $U_t(\cdot)$ near the lattice point $\xi_i$.
The projection is called \emph{mesoscopic} because its window is much larger
than one lattice cell but still tends to zero.  We use the scale window
\[
 {h^{4/7}\ll\eps_h\ll1.}
\]
Thus $Z^h=(Z_i^h)_i$ is a finite vector that retains local information about
$U_t(\cdot)$ while smoothing enough to compare the continuum and discrete heat
operators.  Set
\[
 V_h^\nu(t,z)=P_{T-t}^{h,\nu}F_h^\varphi(z).
\]
For $0\le t<T$, the heat defect is defined by
\[
 \cH_h(t)
 :=\frac12\sum_i\partial_iV_h^\nu(t,Z_t^h)
 \left[(\rho_{\eps_h}''*U_t)(\xi_i)
       -(\Delta_hZ_t^h)_i\right].
\]
The diffusion-matrix defect is defined by
\[
\begin{aligned}
 \cN_h(t):={}&\frac12\sum_{i,j}
 \left[\int_\T
 \rho_{\eps_h}(\xi_i-y)\rho_{\eps_h}(\xi_j-y)A(U_t(y))\,\dd y
 \right]\partial_{ij}V_h^\nu(t,Z_t^h)\\
 &-\frac1{2h}\sum_iA_\nu(Z_i^h(t))
       \partial_{ii}V_h^\nu(t,Z_t^h).
\end{aligned}
\]
These are the scalar error terms from
\eqref{eq:overview-heat-defect}--\eqref{eq:overview-noise-defect}, with the
superscript $U$ omitted.  In $\cH_h$, the first derivatives of $V_h^\nu$
weight the differences between the continuum and lattice heat drifts.
In $\cN_h$, its second derivatives weight the entries of the difference
between the projected covariance-density matrix and the lattice diagonal
matrix with entries $h^{-1}A_\nu(Z_i^h(t))$.

Here
\[
 D_\nu(r)=A(r)-A_\nu(r)\ge0
\]
is the coefficient-regularization gap, and
\[
 \mathfrak D_{\nu,a,b}(U)
 =\E\int_a^b\!\int_\T D_\nu(U_s(x))\,\dd x\,\dd s
\]
is its expected space-time integral.  Until the final scale choice, write
\begin{equation}\label{eq:eps-choice-general}
 \eps_h=h^\kappa,\qquad 0<\kappa<\frac47.
\end{equation}

Propositions~\ref{prop:overview-continuum-input}
and~\ref{prop:overview-lattice-input} supply the continuum bounds and backward
semigroup calculus.  The lemmas below control the heat error and the three
diffusion-matrix errors.

The first new input is the exact bridge between an SPDE solution and the
regularized lattice semigroup.

\begin{lemma}[Projected It\^o identity]\label{lem:projected-identity}
For every fixed $\nu\in(0,1]$ and $0<\eta<T$, $Z^h$ is a nonnegative
finite-dimensional continuous semimartingale and
\begin{equation}\label{eq:error-identity}
\begin{aligned}
 &\E F_h^\varphi(Z_T^h)
 -\E P_{T-\eta}^{h,\nu}F_h^\varphi(Z_\eta^h)\\
 &\qquad=\E\int_\eta^T\bigl(\cH_h(s)+\cN_h(s)\bigr)\,\dd s.
\end{aligned}
\end{equation}
\end{lemma}

Equation~\eqref{eq:error-identity} is the comparison identity: after taking
expectations, the backward lattice evolution cancels and only the two defects
remain.  The square-integrability of the stochastic integral and removal of
the terminal strip are proof details, not additional conclusions of the
lemma; they are verified in Subsection~\ref{sec:projected-identity}.

The heat defect is controlled by the following consistency estimate.

\begin{lemma}[Heat defect]\label{lem:heat-defect}
For every $0<\eta<T$,
\begin{equation}\label{eq:heat-error-bound}
 \E\int_\eta^T|\cH_h(s)|\,\dd s
 \le C_{\eta,T,\varphi}h^2\eps_h^{-7/2}.
\end{equation}
\end{lemma}

The proof is given in Subsection~\ref{sec:heat-error}.
This estimate bounds the drift mismatch.  Substituting $\eps_h=h^\kappa$
gives $h^2\eps_h^{-7/2}=h^{2-7\kappa/2}$, which tends to zero when
$\kappa<4/7$.

To state the diffusion-matrix estimates, define the normalized Hessian
for a lattice state $z\in\R_+^{\Lambda_h}$ by
\begin{equation}\label{eq:K-def}
 K_{ij}^{h,\nu}(t,z)
 :=h^{-2}\partial_{ij}P_t^{h,\nu}F_h^\varphi(z),
 \qquad i,j\in\Lambda_h.
\end{equation}
Proposition~\ref{prop:overview-lattice-input}\textup{(ii)} gives
\begin{equation}\label{eq:K-bound}
 |K_{ij}^{h,\nu}(t,z)|\le\|\varphi\|_\infty^2.
\end{equation}
This uniform bound is the only Hessian input needed for the coefficient
and partition terms below.

For a spatial point $x\in\T$, define the deterministic nonnegative
kernel weights
\begin{equation}\label{eq:omega}
 \omega_i^h(x)=h\rho_{\eps_h}(\xi_i-x),
 \qquad S_h(x)=\sum_{i\in\Lambda_h}\omega_i^h(x).
\end{equation}
The factor $h$ is the width of one grid cell.  Thus $S_h(x)$ is the
Riemann sum $h\sum_i\rho_{\eps_h}(\xi_i-x)$ for the integral
$\int_\T\rho_{\eps_h}(y-x)\,\dd y=1$.
The proof of Lemma~\ref{lem:part-defect}, in
Subsection~\ref{sec:diffusion-matrix}, gives
$\|S_h-1\|_\infty\le C h/\eps_h$.  Consequently, the total weight
$S_h(x)$ tends to one uniformly in $x$ as $h/\eps_h\to0$.

In the following decomposition we suppress the evaluations
\[
 U=U_t(x),\qquad \omega_i^h=\omega_i^h(x),\qquad
 Z_i^h=Z_i^h(t),\qquad
 K_{ij}^{h,\nu}=K_{ij}^{h,\nu}(T-t,Z_t^h).
\]
The diffusion-matrix defect has the exact decomposition
\begin{equation}\label{eq:N-split}
 \cN_h=\cN_h^{\rm mix}+\cN_h^{\rm coef}+\cN_h^{\rm part},
\end{equation}
where
\begin{equation}\label{eq:N-mix}
 \cN_h^{\rm mix}
 =\frac12\int_\T A(U)
 \sum_i\omega_i^h\sum_j\omega_j^h
 \bigl(K_{ij}^{h,\nu}-K_{ii}^{h,\nu}\bigr)\,\dd x,
\end{equation}
\begin{equation}\label{eq:N-coef}
 \cN_h^{\rm coef}
 =\frac12\int_\T\sum_i\omega_i^h
 \bigl[A(U)-A_\nu(Z_i^h)\bigr]K_{ii}^{h,\nu}\,\dd x,
\end{equation}
and
\begin{equation}\label{eq:N-part}
 \cN_h^{\rm part}
 =\frac12\int_\T A(U)(S_h-1)
 \sum_i\omega_i^hK_{ii}^{h,\nu}\,\dd x.
\end{equation}

The decomposition isolates three sources of error.
\begin{enumerate}[label=\textup{(\roman*)}]
\item The \emph{mixed term} contains the off-diagonal entries of the projected
diffusion matrix.  They arise because
two overlapping averages $Z_i^h$ and $Z_j^h$ are driven by the same white
noise.  The regularized lattice diffusion has diagonal noise, so this term is small only
if $K_{ij}^{h,\nu}\approx K_{ii}^{h,\nu}$ for nearby $i$ and $j$.
\item The \emph{coefficient term} compares the true diffusion coefficient $A(U(x))$ with
the regularized diffusion coefficient evaluated at the local average,
$A_\nu(Z_i^h)$.  It contains $D_\nu(U)$ and a smoothing
error $A_\nu(U)-A_\nu(Z_i^h)$.
\item The \emph{partition term} measures the deviation of the total
kernel weight $S_h(x)=\sum_i\omega_i^h(x)$ from one.  This is a
deterministic Riemann-sum error.
\end{enumerate}
The two direct terms satisfy the following bounds.

\begin{lemma}[Coefficient defect]\label{lem:coef-defect}
For every fixed $\nu\in(0,1]$ and $0<\eta<T$,
\begin{equation}\label{eq:coef-bound}
 \E\int_\eta^T|\cN_h^{\rm coef}(s)|\,\dd s
 \le C_\varphi\mathfrak D_{\nu,\eta,T}(U)
 +C_{\eta,T,\varphi}c_\nu\eps_h^{1/2},
\end{equation}
where $c_\nu=A_\nu'(0)$.  Moreover,
\begin{equation}\label{eq:coefficient-Dnu-limit}
 \mathfrak D_{\nu,\eta,T}(U)\longrightarrow0
 \qquad(\nu\downarrow0).
\end{equation}
\end{lemma}

\begin{lemma}[Partition defect]\label{lem:part-defect}
For every $0<\eta<T$,
\begin{equation}\label{eq:part-bound}
 \E\int_\eta^T|\cN_h^{\rm part}(s)|\,\dd s
 \le C_{\eta,T,\varphi}\frac h{\eps_h}.
\end{equation}
\end{lemma}

Lemma~\ref{lem:coef-defect} says that, after
$h\downarrow0$ with $\nu$ fixed, only
$\mathfrak D_{\nu,\eta,T}(U)$ remains; this is a deterministic nonnegative
number and tends to zero when $\nu\downarrow0$.  Lemma~\ref{lem:part-defect}
says that the partition-of-unity error vanishes because $h/\eps_h\to0$.

The mixed term requires more than the bound \eqref{eq:K-bound}.  That bound
bounds the two entries separately and therefore yields only
\[
 |K_{ij}^{h,\nu}-K_{ii}^{h,\nu}|
 \le 2\|\varphi\|_\infty^2,
\]
which does not become small when $i$ and $j$ are nearby.  This is the one
place in the main comparison proof where the exact two-label representation
is used.  Specializing \eqref{eq:finite-two-label-formula} gives
\begin{equation}\label{eq:K-two-label}
 K_{ij}^{h,\nu}(t,z)
 =-\E_{z,i,j}^{[2]}\!\left[
 R_t\,\varphi(\xi_{I_t})\varphi(\xi_{J_t})
 F_h^\varphi(X_t)\right],
\end{equation}
where
\[
 R_t=\exp\left\{\frac1{2h}\int_0^t
 \1_{\{I_s=J_s\}}A_\nu''(X_{I_s}(s))\,ds\right\},
 \qquad 0\le R_t\le1.
\]

The two representations in this comparison share a first label $I$, started
at $i$. Their alternative second labels $J^{(0)},J^{(1)}$, started at
$i,j$, are run independently until they meet and together afterward.
Take $I$ independent of this coupled pair. For each $r=0,1$, the marginal
$(I,J^{(r)})$ has the independent-walk law required by
\eqref{eq:K-two-label}. Drive the two corresponding state processes from
the same initial configuration with the same Brownian motions.

The events $I=J^{(r)}$ activate the weight inside each individual Hessian
representation; they do not coalesce those labels. Coalescence of the
\emph{alternative} labels $J^{(0)},J^{(1)}$ is a comparison coupling.
The two state processes can still differ after this meeting. Concavity
controls that difference by a conditional Tanaka estimate, and the
one-dimensional heat kernel controls its contribution to the weight.

Define the increasing modulus on $[0,1/2]$ by
\begin{equation}\label{eq:hessian-log-modulus}
 \omega_{\log}(0)=0,\qquad
 \omega_{\log}(r)=r(1+|\log r|)\quad(0<r\le1/2).
\end{equation}

\begin{proposition}[Global comparison of nearby Hessian entries]
\label{prop:collision}
Fix $\nu\in(0,1]$, $T>0$, and a smooth real $\varphi$ on $\T$.
There is $C_{\nu,T,\varphi}<\infty$, independent of $h,i,j$ and the initial
configuration, such that for all $z\in\R_+^{\Lambda_h}$ and $0\le t\le T$,
\begin{equation}\label{eq:collision-bound-new}
 |K_{ij}^{h,\nu}(t,z)-K_{ii}^{h,\nu}(t,z)|
 \le C_{\nu,T,\varphi}
 \omega_{\log}\!\left(d_\T(\xi_i,\xi_j)\right).
\end{equation}
The coefficient dependence can be taken through the bounds on
$A_\nu',A_\nu'',A_\nu'''$. In particular, no positive lower bound or
upper bound on the coordinates of $z$ is imposed.
\end{proposition}

The proof in Appendix~\ref{app:hessian-modulus} uses the full nonlinear
$A_\nu$, not a globally linear branching approximation. It combines the
closed-orthant representation with standard one-dimensional walk estimates.
Related boundary differentiability and Hessian regularity have the precedents
discussed in the Introduction; the mesh-uniform modulus
\eqref{eq:collision-bound-new} is proved here as a specific deduction for
this coupled state--label system.

\begin{corollary}[Off-diagonal diffusion-matrix defect]
\label{cor:mixed-defect}
Fix $\nu\in(0,1]$. Suppose that $\eps_h\to0$ and $h/\eps_h\to0$.
For every $0<\eta<T$, for all sufficiently small $h$,
\begin{equation}\label{eq:mixed-defect-vanishing}
 \E\int_\eta^T|\cN_h^{\rm mix}(s)|\,\dd s
 \le C_{\nu,T,\varphi}\eps_h(1+|\log\eps_h|)
 \E\int_\eta^T\!\int_\T A(U_s(x))\,\dd x\,\dd s
 \longrightarrow0.
\end{equation}
\end{corollary}

The global estimate is applied directly to the random vector $Z_s^h$.
The nonnegative averaging weights sum to the uniformly bounded function
$S_h$, and indices with overlapping weights are separated by
$O(\eps_h)$. Integrability of $A(U)$ then suffices; no state cutoffs or
short terminal strip are needed for this mixed term.

The heat defect requires $\kappa<4/7$, and the averaging and partition
errors require $0<\kappa<1$. Hence \eqref{eq:eps-choice-general} is
sufficient. Choose
\begin{equation}\label{eq:balanced-scales}
 \eps_h=\sqrt h.
\end{equation}
The four vanishing mesh terms are then
\begin{equation}\label{eq:rates-main}
 \begin{aligned}
 h^2\eps_h^{-7/2}&=h^{1/4},&
 c_\nu\eps_h^{1/2}&=c_\nu h^{1/4},\\
 h/\eps_h&=h^{1/2},&
 \eps_h(1+|\log\eps_h|)&\le C h^{1/2}(1+|\log h|).
 \end{aligned}
\end{equation}
The constants in the mixed bound may depend on $\nu$, which is fixed
while $h\downarrow0$. The coefficient multiplying the surviving
$\mathfrak D_\nu$ term remains independent of $\nu$.

\begin{proposition}[Projection error at fixed regularization]
\label{prop:projection-error}
For every fixed $\nu\in(0,1]$ and $0<\eta<T$,
\begin{equation}\label{eq:projection-error-fixed-nu}
 \limsup_{h\downarrow0}
 \E\int_\eta^T\bigl(|\cH_h(s)|+|\cN_h(s)|\bigr)\,\dd s
 \le C_\varphi\mathfrak D_{\nu,\eta,T}(U).
\end{equation}
Consequently,
\begin{equation}\label{eq:projection-error-iterated}
 \lim_{\nu\downarrow0}\limsup_{h\downarrow0}
 \E\int_\eta^T\bigl(|\cH_h(s)|+|\cN_h(s)|\bigr)\,\dd s=0.
\end{equation}
\end{proposition}

\begin{proof}
Combine Lemmas~\ref{lem:heat-defect}, \ref{lem:coef-defect}, and
\ref{lem:part-defect} with Corollary~\ref{cor:mixed-defect}.  At fixed $\eta$
and $\nu$, the mesh terms $h^{1/4}$, $c_\nu h^{1/4}$,
$h^{1/2}$, and $C_{\nu,T,\varphi}h^{1/2}(1+|\log h|)$ vanish.
Their constants may depend on $\eta$ and, for the mixed term, on $\nu$.
 The only residual is
$C_\varphi\mathfrak D_{\nu,\eta,T}(U)$, whose coefficient is independent of
$\eta$ by Lemma~\ref{lem:coef-defect}.  It tends to zero as $\nu\downarrow0$
by Proposition~\ref{prop:overview-continuum-input}.
\end{proof}

\begin{proof}[Proof of Proposition~\ref{prop:overview-comparison}]
The first assertion is Proposition~\ref{prop:projection-error}.  For the
reference-value assertion, there are two replacements.  First, the projected
It\^o identity replaces the continuum terminal functional by the backward
lattice semigroup evaluated at the random vector $Z_\eta^h$.  Second, the
gradient bound replaces $Z_\eta^h$ by the deterministic projection $z_0^h$ of
the initial condition.  The latter quantity is the common lattice reference value and is
independent of the SPDE solution.

Fix $\nu\in(0,1]$.  Lemma~\ref{lem:projected-identity} and
Proposition~\ref{prop:projection-error} give
\begin{equation}\label{eq:backward-limit-fixed-nu}
 \limsup_{h\downarrow0}
 \left|
 \E F_h^\varphi(Z_T^h)
 -\E P_{T-\eta}^{h,\nu}F_h^\varphi(Z_\eta^h)
 \right|
 \le C_\varphi\mathfrak D_{\nu,\eta,T}(U).
\end{equation}

The projected exponential linear functional converges to the continuum one.
Since $h/\eps_h\to0$ and $\eps_h\to0$,
\begin{equation}\label{eq:Fourier-convergence}
 F_h^\varphi(Z_T^h)\longrightarrow
 e^{\ii\langle U_T,\varphi\rangle}
\end{equation}
in probability and therefore in $L^1$.

The backward lattice semigroup is Lipschitz in the physical discrete $L^1$
norm:
\begin{equation}\label{eq:lattice-lipschitz}
 \left|P_t^{h,\nu}F_h^\varphi(x)-P_t^{h,\nu}F_h^\varphi(y)\right|
 \le h\|\varphi\|_\infty\sum_i|x_i-y_i|.
\end{equation}
Let $z_0^h(i)=(\rho_{\eps_h}*u_0)(\xi_i)$.  The Riemann-sum approximation
and Proposition~\ref{prop:overview-continuum-input} give
\begin{equation}\label{eq:initial-comparison}
\begin{aligned}
 &\left|\E P_{T-\eta}^{h,\nu}F_h^\varphi(Z_\eta^h)
 -P_{T-\eta}^{h,\nu}F_h^\varphi(z_0^h)\right|\\
 &\qquad\le \|\varphi\|_\infty(1+o_h(1))
 \E\|U_\eta-u_0\|_{L^1(\T)}.
\end{aligned}
\end{equation}
Combining \eqref{eq:backward-limit-fixed-nu}--\eqref{eq:initial-comparison},
using \eqref{eq:Fourier-convergence}, and recalling
\eqref{eq:overview-lattice-reference}, gives
\begin{align*}
 &\limsup_{h\downarrow0}
 \left|\E e^{\ii\langle U_T,\varphi\rangle}
 -\mathcal R_{h,\eta}^\nu(u_0;T,\varphi)\right|\\
 &\qquad\le
 C_{T,\varphi}\mathfrak D_{\nu,\eta,T}(U)
 +\|\varphi\|_\infty
 \E\|U_\eta-u_0\|_{L^1(\T)},
\end{align*}
which is \eqref{eq:overview-fixed-eta-comparison}.  Taking the upper limit as
$\eta\downarrow0$, Proposition~\ref{prop:overview-continuum-input} yields
\begin{align*}
 &\limsup_{\eta\downarrow0}\limsup_{h\downarrow0}
 \left|\E e^{\ii\langle U_T,\varphi\rangle}
 -\mathcal R_{h,\eta}^\nu(u_0;T,\varphi)\right|\\
 &\qquad\le C_{T,\varphi}\mathfrak D_{\nu,0,T}(U),
\end{align*}
which is \eqref{eq:overview-central-comparison}.
\end{proof}

\subsection{Proof of Proposition~\ref{prop:overview-continuum-input}:
estimates for solutions with {deterministic initial data}}
\label{sec:continuum-estimates}

We now prove the estimates collected in
Proposition~\ref{prop:overview-continuum-input}. Fix a deterministic initial profile $u_0\in C_+(\T)$ throughout this subsection.

The linear-growth bound \eqref{eq:A-linear-growth} will be used repeatedly.
The increment inequality \eqref{eq:A-modulus-concave} is retained as a
structural concavity estimate, but when $A$ is discontinuous at zero it is
not used as a modulus tending to zero.

\begin{lemma}[Automatic first-moment and diffusion-coefficient bounds]\label{lem:first-moment}
Every nonnegative solution $U$ started from $u_0$ satisfies, for all $t\ge0$ and $x\in\T$,
\begin{equation}\label{eq:first-moment-auto}
 \E U_t(x)\le(S_tu_0)(x).
\end{equation}
Consequently, for every $T<\infty$,
\begin{equation}\label{eq:A-moment}
 \sup_{0\le t\le T}\sup_{x\in\T}\E A(U_t(x))<\infty.
\end{equation}
\end{lemma}

\begin{proof}
Fix $t>0$ and $x\in\T$. For $0\le s<t$, set
\[
 N_s^{t,x}:=\int_\T U_s(y)p_{t-s}(x-y)\,\dd y.
\]
First fix $b<t$ and define
\[
 \tau_M=\inf\{s\ge0:\|U_s\|_\infty\ge M\}.
\]
On $0\le s\le b\wedge\tau_M$, the kernel
$(r,y)\mapsto p_{t-r}(x-y)$ and its spatial derivatives are bounded and
square-integrable, while the stopped integrand is bounded. Stochastic Fubini
applied to the stopped mild equation, equivalently the weak formulation with
the time-dependent backward test function $p_{t-r}(x-\cdot)$, gives
\begin{equation}\label{eq:backward-kernel-localized}
 N_{s\wedge\tau_M}^{t,x}=(S_tu_0)(x)
 +\int_0^{s\wedge\tau_M}\int_\T
 p_{t-r}(x-y)\sqrt{A(U_r(y))}\,W(\dd r,\dd y),
 \qquad 0\le s\le b.
\end{equation}
Since $U$ has continuous $C(\T)$-valued paths,
$\tau_M\uparrow\infty$ almost surely. Letting $M\uparrow\infty$ shows that
$N^{t,x}$ is a continuous local martingale on every compact subinterval of
$[0,t)$. Since $U\ge0$ and the heat kernel is nonnegative, it is a
nonnegative local martingale and hence a supermartingale. Therefore
\[
 \E N_s^{t,x}\le N_0^{t,x}=(S_tu_0)(x),
 \qquad s<t.
\]
Moreover,
\[
 |N_s^{t,x}-U_t(x)|
 =|S_{t-s}U_s(x)-U_t(x)|
 \le\|U_s-U_t\|_\infty+|S_{t-s}U_t(x)-U_t(x)|,
\]
which tends to zero almost surely as $s\uparrow t$. Fatou's lemma proves
\eqref{eq:first-moment-auto}. Finally, \eqref{eq:A-linear-growth} gives
\[
 \E A(U_t(x))\le A(1)\bigl(1+\E U_t(x)\bigr),
\]
and the uniform compact-time bound follows.
\end{proof}

\begin{lemma}[Spatial increments and the concave diffusion-coefficient modulus]\label{lem:spatial-inc}
Let $U$ be a nonnegative solution started from $u_0$.
For every $0<\eta<T<\infty$, there is $C_{\eta,T}<\infty$ such that
\begin{equation}\label{eq:spatial-inc}
 \sup_{\eta\le t\le T}\E|U_t(x)-U_t(y)|^2
 \le C_{\eta,T}d_\T(x,y),
 \qquad x,y\in\T.
\end{equation}
Consequently,
\begin{equation}\label{eq:spatial-A-inc}
 \sup_{\eta\le t\le T}
 \E A\bigl(|U_t(x)-U_t(y)|\bigr)
 \le A\bigl(C_{\eta,T}d_\T(x,y)^{1/2}\bigr).
\end{equation}
\end{lemma}

\begin{proof}
The deterministic term $S_tu_0$ is smooth for $t\ge\eta$. For the
stochastic convolution, It\^o isometry and
Lemma~\ref{lem:first-moment} give
\[
\begin{aligned}
 &\E\left|\int_0^t\int_\T
 [p_{t-s}(x-z)-p_{t-s}(y-z)]\sqrt{A(U_s(z))}
 \,W(\dd s,\dd z)\right|^2\\
 &\quad\le C_T\int_0^t\int_\T
 [p_{t-s}(x-z)-p_{t-s}(y-z)]^2\,\dd z\,\dd s.
\end{aligned}
\]
The one-dimensional heat-kernel estimate
\[
 \int_0^T\int_\T[p_r(x-z)-p_r(y-z)]^2\,\dd z\,\dd r
 \le C_Td_\T(x,y)
\]
yields \eqref{eq:spatial-inc}. Since $A$ is concave and increasing, Jensen
and Cauchy--Schwarz give
\[
 \E A(|U_t(x)-U_t(y)|)
 \le A\bigl(\E|U_t(x)-U_t(y)|\bigr)
 \le A\bigl(C_{\eta,T}d_\T(x,y)^{1/2}\bigr),
\]
which is \eqref{eq:spatial-A-inc}.
\end{proof}

\begin{lemma}[$L^1$ continuity at the initial time]\label{lem:l1initial}
For every solution $U$ started from $u_0$,
\begin{equation}\label{eq:l1initial}
 \E\|U_t-u_0\|_{L^1(\T)}\longrightarrow0,
 \qquad t\downarrow0.
\end{equation}
\end{lemma}

\begin{proof}
The deterministic term converges uniformly. For the stochastic convolution,
Cauchy--Schwarz, It\^o isometry, Lemma~\ref{lem:first-moment}, and
$\|p_r\|_2^2\asymp r^{-1/2}$ give a bound of order $t^{1/4}$ in
$L^1(\Omega\times\T)$.
\end{proof}

\begin{proof}[Proof of Proposition~\ref{prop:overview-continuum-input}]
The first-moment, spatial-increment, and initial-time assertions are precisely
Lemmas~\ref{lem:first-moment}, \ref{lem:spatial-inc}, and
\ref{lem:l1initial}. For the remaining assertion,
$D_\nu(r)=A(r)-A_\nu(r)\to0$ for every $r\ge0$ and
\[
 0\le D_\nu(U_s(x))\le A(U_s(x))
 \le A(1)(1+U_s(x)).
\]
Lemma~\ref{lem:first-moment} makes the right side integrable on
$\Omega\times[0,T]\times\T$. Dominated convergence therefore proves
\eqref{eq:overview-D-vanishing}.
\end{proof}

\subsection{Proof of Lemma~\ref{lem:projected-identity}}
\label{sec:projected-identity}

The proof has three parts: derive the finite-dimensional dynamics of the
averaged coordinates, apply the backward equation to identify the two
defects, and verify that the localized stochastic integral has zero
expectation.

\begin{proof}
\emph{Projected dynamics.}
Use the periodic mollifier fixed in Section~\ref{sec:proof-overview}.  With
$\eps_h$ as in \eqref{eq:eps-choice-general}, define the projected coordinates
\begin{equation}\label{eq:Z-projection}
  Z_i^h(t)=(\rho_{\eps_h}*U_t)(\xi_i).
\end{equation}
Write
\[
 Z_t^h=\bigl(Z_i^h(t)\bigr)_{i\in\Lambda_h}\in\R_+^{\Lambda_h}.
\]
Because the mollifier test functions are smooth, $Z^h$ is a
finite-dimensional semimartingale:
\begin{equation}\label{eq:Z-SDE}
  \dd Z_i^h(t)
  =\frac12(\rho_{\eps_h}''*U_t)(\xi_i)\dd t+\dd M_i^h(t).
\end{equation}
Its bracket is
\begin{equation}\label{eq:Z-bracket}
  \dd\langle M_i^h,M_j^h\rangle_t
  =\left[\int_\T\rho_{\eps_h}(\xi_i-y)\rho_{\eps_h}(\xi_j-y)
  A(U_t(y))\dd y\right]\dd t.
\end{equation}

\smallskip\noindent\emph{Backward comparison.}
Fix a regularization parameter $\nu\in(0,1]$; it remains fixed while $h\downarrow0$. Define the backward function
\begin{equation}\label{eq:backward-V}
  V_h^{\nu}(t,z)=P_{T-t}^{h,\nu}F_h^\varphi(z).
\end{equation}
For readability, the superscript $\nu$ on $V_h^{\nu}$ and on the associated defects is suppressed when no ambiguity is possible.
Fix $0<\eta<T$ and first work on $[\eta,T-a]$, where
$0<a<T-\eta$.  Proposition~\ref{prop:overview-lattice-input}\textup{(iii)},
together with the closed-orthant extension convention from
Section~\ref{sec:solution-class}, permits the ordinary time-dependent It\^o
formula after a compact state localization; no boundary local-time term is
created when a coordinate of $Z^h$ is zero.  The backward equation cancels
the lattice-generator terms and leaves the following heat defect:
\begin{equation}\label{eq:heat-defect}
  \cH_h
  =\frac12\sum_i\partial_iV_h
  \left[(\rho_{\eps_h}''*U)(\xi_i)-\Delta_hZ_i^h\right]
\end{equation}
and the diffusion-matrix defect is
\begin{equation}\label{eq:noise-defect}
\begin{aligned}
  \cN_h
  ={}&\frac12\sum_{i,j}
  \left[\int_\T\rho_{\eps_h}(\xi_i-y)\rho_{\eps_h}(\xi_j-y)A(U(y))\dd y\right]
  \partial_{ij}V_h\\
  &-\frac1{2h}\sum_i A_{\nu}(Z_i^h)\partial_{ii}V_h.
\end{aligned}
\end{equation}

\smallskip\noindent\emph{Localization and the terminal limit.}
The martingale part is
\[
 \mathcal M_t=\sum_i\int_\eta^t\partial_iV_h(s,Z_s^h)\,dM_i^h(s).
\]
Using the gradient estimate in \eqref{eq:overview-derivatives} and
$S_h(y)=\sum_i h\rho_{\eps_h}(\xi_i-y)$,
the nonnegative complex bracket is
\[
 d\langle\mathcal M,\overline{\mathcal M}\rangle_s
 =\int_\T A(U_s(y))
  \left|\sum_i\partial_iV_h(s,Z_s^h)
  \rho_{\eps_h}(\xi_i-y)\right|^2\,dy\,ds.
\]
Consequently,
\[
 \E\langle\mathcal M,\overline{\mathcal M}\rangle_{T-a}
 \le \|\varphi\|_\infty^2
 \E\int_\eta^{T-a}\int_\T A(U_s(y))S_h(y)^2\,dy\,ds<\infty.
\]
The last bound follows from the uniform boundedness of $S_h$, the linear
growth of $A$, and Lemma~\ref{lem:first-moment}.  Hence $\mathcal M$ is a
square-integrable martingale with mean zero, also when the upper endpoint is
$T$.

For completeness, the finite-variation terms have an integrable bound that
is uniform in $a$.  For fixed $h$ and $\eps_h$,
\[
 |(\rho_{\eps_h}''*U_s)(\xi_i)|
 \le \|\rho_{\eps_h}''\|_\infty\|U_s\|_{L^1},
 \qquad
 \rho_i\rho_j\le C_{\eps_h}(\rho_i+\rho_j),
\]
where $\rho_i(y)=\rho_{\eps_h}(\xi_i-y)$.  These estimates, the linear
growth of $A$ and $A_\nu$, the first-moment bound, and both derivative bounds
in Proposition~\ref{prop:overview-lattice-input}\textup{(ii)} dominate the
drift and bracket terms in It\^o's formula.  They therefore permit removal of
the compact state localization and passage $a\downarrow0$.  Finally,
Proposition~\ref{prop:overview-lattice-input}\textup{(iii)}, continuity of
$Z^h$, and $|V_h^\nu|\le1$ give
\[
 V_h^\nu(T-a,Z_{T-a}^h)\longrightarrow F_h^\varphi(Z_T^h)
 \quad\hbox{in }L^1.
\]
Taking expectations now yields \eqref{eq:error-identity}.
\end{proof}

\subsection{Proof of Lemma~\ref{lem:heat-defect}}
\label{sec:heat-error}

The discrete Laplacian is a second-order approximation to the continuum
Laplacian.  Because the error kernel has integral zero, it acts on spatial
increments of $U$ rather than on $U$ itself; the $1/2$-H\"older estimate in
Lemma~\ref{lem:spatial-inc} then supplies the power of $\eps_h$.

Set
\begin{equation}\label{eq:D-kernel}
  D_{h,\eps}=\rho_\eps''-\Delta_h\rho_\eps.
\end{equation}
It has zero integral. Taylor's formula gives
\begin{equation}\label{eq:fourth-remainder}
  D_{h,\eps}(x)
  =h^2\int_{-1}^1q_0(r)\rho_\eps^{(4)}(x+rh)\dd r
\end{equation}
for a bounded deterministic function $q_0$.

\begin{proof}
Because $\int D_{h,\eps}=0$,
\[
  (D_{h,\eps}*U_s)(\xi_i)
  =\int_\T D_{h,\eps}(x_i-y)\bigl[U_s(y)-U_s(x_i)\bigr]\dd y.
\]
By Lemma~\ref{lem:spatial-inc},
\[
  \E\abs{U_s(y)-U_s(x_i)}\le C_{\eta,T}\abs{y-x_i}^{1/2}.
\]
The shift in \eqref{eq:fourth-remainder} must be retained.  Uniformly for
$|r|\le1$, the scaling of $\rho_\eps^{(4)}$ and $h\le\eps$ give
\[
 \int\abs{\rho_\eps^{(4)}(z)}\abs{z-rh}^{1/2}\,dz
 \le C\bigl(\eps^{-7/2}+h^{1/2}\eps^{-4}\bigr)
 \le C\eps^{-7/2}.
\]
Thus each coordinate error is bounded by $Ch^2\eps^{-7/2}$. There are
$h^{-1}$ coordinates, while the gradient estimate in
\eqref{eq:overview-derivatives} contributes a factor $h$.
\end{proof}

Therefore the heat error vanishes if
\begin{equation}\label{eq:q-upper}
  \kappa<\frac47.
\end{equation}

\subsection{Proofs of Lemmas~\ref{lem:coef-defect} and
\ref{lem:part-defect}}
\label{sec:diffusion-matrix}

We first verify the diffusion-matrix decomposition used in their statements.
Using \eqref{eq:K-def}, the diffusion-matrix error becomes
\begin{equation}\label{eq:noise-K}
\begin{aligned}
  \cN_h
  ={}&\frac12\int_\T A(U)
  \sum_{i,j}\omega_i^h\omega_j^hK_{ij}^{h,\nu}\dd x\\
  &-\frac12\int_\T\sum_i\omega_i^h A_{\nu}(Z_i^h)K_{ii}^{h,\nu}\dd x.
\end{aligned}
\end{equation}
Adding and subtracting the diagonal term with coefficient $A(U)$ and then
using $\sum_j\omega_j^h=S_h$ gives exactly
\eqref{eq:N-split}--\eqref{eq:N-part}.

\begin{proof}[Proof of Lemma~\ref{lem:coef-defect}]
Separate $D_\nu(U)$ from the local-averaging error by writing
\[
 |A(U)-A_\nu(Z_i)|
 \le D_\nu(U)+|A_\nu(U)-A_\nu(Z_i)|.
\]
Because $A_\nu$ is concave and increasing, it is globally Lipschitz with constant $c_\nu=A_\nu'(0)$. If $\omega_i^h(x)\ne0$, the spatial increment estimate gives
\[
 \E|U_s(x)-Z_i^h(s)|
 \le C_{\eta,T}\eps_h^{1/2}.
\]
Hence
\[
 \E|A_\nu(U_s(x))-A_\nu(Z_i^h(s))|
 \le c_\nu C_{\eta,T}\eps_h^{1/2}.
\]
By \eqref{eq:K-bound} and the uniform boundedness of
$S_h=\sum_i\omega_i^h$,
\[
 |\cN_h^{\rm coef}|
 \le C_\varphi\int_\T
 \left[D_\nu(U)S_h+
       \sum_i\omega_i^h|A_\nu(U)-A_\nu(Z_i^h)|\right]\dd x.
\]
Taking expectations, integrating in time, and using the preceding local
average estimate gives \eqref{eq:coef-bound}.  Notice that the
coefficient of the residual $D_\nu$ term depends only on the normalized
Hessian bound and the partition weights, and is therefore independent of
$\eta$. Only the mesh term involving the spatial increment estimate has an
$\eta$-dependent constant. Finally,
\eqref{eq:coefficient-Dnu-limit} follows from
\eqref{eq:overview-D-vanishing}, since
$\mathfrak D_{\nu,\eta,T}\le\mathfrak D_{\nu,0,T}$.
\end{proof}

\begin{proof}[Proof of Lemma~\ref{lem:part-defect}]
The periodic Riemann-sum estimate gives
\[
  \norm{S_h-1}_\infty\le C h/\eps_h.
\]
Using \eqref{eq:K-bound} and $\sum_i\omega_i^h=S_h$ in
\eqref{eq:N-part} gives
\[
 |\cN_h^{\rm part}|
 \le C_\varphi\|S_h-1\|_\infty
       \int_\T A(U)S_h\,\dd x.
\]
The functions $S_h$ are uniformly bounded, and
Lemma~\ref{lem:first-moment} makes the expected space-time integral of
$A(U)$ finite.  This proves \eqref{eq:part-bound}.
\end{proof}

Only the mixed Hessian term remains.

\subsection{Proof of Corollary~\ref{cor:mixed-defect}}
\label{sec:collision}

\begin{proof}
The support of the mollifier gives
\begin{equation}\label{eq:label-separation}
 \omega_i^h(x)\omega_j^h(x)\ne0
 \quad\Longrightarrow\quad
 d_\T(\xi_i,\xi_j)\le C_\rho\eps_h.
\end{equation}
For all sufficiently small $h$, the increasing modulus
\eqref{eq:hessian-log-modulus} therefore satisfies
\[
 \omega_{\log}\!\left(d_\T(\xi_i,\xi_j)\right)
 \le C_\rho\eps_h(1+|\log\eps_h|)
\]
on the support of the product of weights.
Proposition~\ref{prop:collision} applies to every $Z_s^h\ge0$ and every
remaining time $T-s\in[0,T]$. Using
$\sum_{i,j}\omega_i^h(x)\omega_j^h(x)=S_h(x)^2$ in
\eqref{eq:N-mix} gives the pathwise bound
\[
 |\cN_h^{\rm mix}(s)|
 \le C_{\nu,T,\varphi}\eps_h(1+|\log\eps_h|)
       \int_\T A(U_s(x))S_h(x)^2\,\dd x.
\]
Since $\|S_h-1\|_\infty\le Ch/\eps_h$, the functions $S_h$ are uniformly
bounded. Taking expectations and integrating gives
\eqref{eq:mixed-defect-vanishing}. The expected integral of $A(U)$ is
finite by the first-moment estimate and linear growth of $A$.
This reasoning includes zero coordinates and the endpoint $s=T$.
\end{proof}

\section{Weak existence and identification at the zero set}\label{sec:existence}

We prove existence by compactness of solutions with continuous concave
diffusion coefficients.  The compactness limit initially solves a relaxed martingale
problem with predictable bracket density $q$.  The main task {(Lemma~\ref{lem:exist-tangency})} is to prove
$q=0$ almost everywhere on the zero set $\{U=0\}$.
Concavity enters this construction through the ordered approximations
$A_n\le A$ and their common linear-growth bound.  Once the resulting bounds on
$q$ are available, the proof of Lemma~\ref{lem:exist-tangency} uses the
mild representation of $U$, predictability of $q$, and its expected
space-time integrability.

\subsection{Existence approximants and uniform estimates}\label{sec:exist-approximants}

Fix $\nu_n\downarrow0$ and write $A_n=A_{\nu_n}$.  Thus $n$ indexes the
approximating coefficient $A_n$, {the corresponding} solution $U^n$, and, below, its bracket
density $q_n$.  For every $n$ {we claim that} there exists a
nonnegative {continuous} solution {of}
\begin{equation}\label{eq:exist-approx}
 U^n_t(x)=S_tu_0(x)+
 \int_0^t\int_\T p_{t-s}(x-y)
 \sqrt{A_n(U^n_s(y))}\,W^n(ds,dy){,\qquad\text{a.s. for all }t\ge0,\ x\in\T.}
\end{equation}
{To see this, extend $\sqrt{A_n}$ continuously to the line by setting it
equal to zero on $(-\infty,0)$. The existence argument of Shiga
\cite[Theorem~1.1(i)]{Shiga1994} applies on the torus using the periodic
heat kernel in the approximation and compactness estimates. It gives a
nonnegative continuous solution of \eqref{eq:exist-approx}.}

The estimate needed uniformly in $n$ {follows from \eqref{eq:A-linear-growth} and Proposition~\ref{prop:regularization-general}, which give}
{
\begin{equation}
 A_n(r)\le A(r)\le C(1+r).
 \label{eq:exist-linear-bound}
\end{equation}}
For $p\ge2$ and a finite $N$ put
\[
 F_{p,N}(t)=1+\max_{1\le n\le N}\sup_{x\in\T}\E|U_t^n(x)|^p.
\]
The heat-kernel estimates, Burkholder--Davis--Gundy, and
{\eqref{eq:exist-linear-bound}} give, on every fixed interval $[0,T]$,
{
\begin{equation}
 F_{p,N}(t)\le C_{p,T}+C_{p,T}\int_0^t(t-s)^{-1/2}F_{p,N}(s)\,\dd s.
 \label{eq:exist-volterra}
\end{equation}}
Writing $k(t)=t^{-1/2}$, one has
\[
 (k*k)(t)=\int_0^t(t-s)^{-1/2}s^{-1/2}\,\dd s=\pi.
\]
Substituting {\eqref{eq:exist-volterra}} once into itself {leads} to
$F_{p,N}(t)\le C_{p,T}+C_{p,T}\int_0^tF_{p,N}(s)\,\dd s$.  The fixed-coefficient moment estimates make $F_{p,N}$ locally bounded. {Indeed, the proof of Lemma~\ref{lem:first-moment} gives the first-moment bound.
By \eqref{eq:exist-linear-bound} and the Burkholder--Davis--Gundy inequality,
a bound for the $p/2$ moment gives a bound for the $p$ moment when $p\ge2$.} Gronwall's lemma gives a bound independent of $N$. Letting $N\uparrow\infty$ yields,
for every $p<\infty$ and $T<\infty$ (with $p<2$ following by {Jensen's}
inequality),
\begin{equation}\label{eq:exist-moment}
 \sup_n\sup_{0\le t\le T}\sup_{x\in\T}
 \E|U^n_t(x)|^p<\infty.
\end{equation}
Moreover, {for $p\ge1$,}
\begin{align}
 \E|U^n_t(x)-U^n_t(y)|^p
 &\le C_{p,T}d_\T(x,y)^{p/2}
 +C_{p,T}|S_tu_0(x)-S_tu_0(y)|^p,
 \label{eq:exist-space-inc}\\
 \E|U^n_t(x)-U^n_s(x)|^p
 &\le C_{p,T}|t-s|^{p/4}
 +C_{p,T}|S_tu_0(x)-S_su_0(x)|^p.
 \label{eq:exist-time-inc}
\end{align}
For the stochastic terms one uses {the Burkholder--Davis--Gundy inequality and the heat-kernel estimates}
\begin{align*}
 \int_0^t\int_\T
 |p_r(x-z)-p_r(y-z)|^2\,dz\,dr&\le C d_\T(x,y),\\
 \shortintertext{{and}}
 \int_0^s\|p_{t-r}-p_{s-r}\|_2^2\,dr
 +\int_s^t\|p_{t-r}\|_2^2\,dr&\le C|t-s|^{1/2}.
\end{align*}
Taking $p$ sufficiently large and using uniform continuity of
$(t,x)\mapsto S_tu_0(x)$ gives tightness {of $\{U^n\}$} in
$C([0,T],C_+(\T))$.

Set
\[
 q_n(t,x)=A_n(U^n_t(x)).
\]
For every $p>1$, {\eqref{eq:exist-linear-bound}} and \eqref{eq:exist-moment} give
\begin{equation}\label{eq:exist-q-bound}
 \sup_n\E\int_0^T\int_\T q_n(t,x)^p\,dx\,dt<\infty.
\end{equation}

\subsection{The relaxed martingale limit}

\begin{proposition}[Relaxed compactness]\label{prop:exist-relaxed}
Fix $p>2$.  There exist integers $n_k\uparrow\infty$, a nonnegative continuous
field $U$, and a nonnegative predictable bracket density $q$ such that, on
every finite interval $[0,T]$,
\[
 (U^{n_k},q_{n_k})\Longrightarrow(U,q)
 \quad\text{in}\quad
 C([0,T],C_+(\T))\times L^p([0,T]\times\T)_{\mathrm w}.
\]
Relative to the completed, right-continuous canonical filtration {$(\mathcal F^{U,q}_t)$} specified in
the proof, $M(\phi)$ in \eqref{eq:relaxed-martingale-new} is a continuous
square-integrable martingale on every finite time interval, for every
$\phi\in C^\infty(\T)$, and its predictable cross-covariation with $M(\psi)$
is \eqref{eq:relaxed-bracket-new}.  Explicitly,
\begin{align}
 M_t(\phi)
 &=\langle U_t,\phi\rangle-\langle u_0,\phi\rangle
 -\frac12\int_0^t\langle U_s,\phi''\rangle\,ds,
 \label{eq:relaxed-martingale-new}\\
 \langle M(\phi),M(\psi)\rangle_t
 &=\int_0^t\int_\T q_s(x)\phi(x)\psi(x)\,dx\,ds.
 \label{eq:relaxed-bracket-new}
\end{align}
Furthermore, {$\E\|q\|_{L^p([0,T]\times\T)}^p<\infty$ and}
\begin{equation}\label{eq:q-away-zero-new}
 q=A(U)\qquad
 \Pp\otimes dt\otimes dx\text{-a.e. on }\{U>0\}.
\end{equation}
On an extension of the filtered space there is a space-time white noise $W$,
relative to the extended filtration, such that
\begin{equation}\label{eq:exist-relaxed-mild}
 U_t(x)=S_tu_0(x)+
 \int_0^t\int_\T p_{t-s}(x-y)\sqrt{q_s(y)}\,W(ds,dy){,\qquad\text{a.s. for all }t\ge0,\ x\in\T.}
\end{equation}
\end{proposition}

\begin{proof}
Use \eqref{eq:exist-q-bound} with the fixed $p>2$.  {By diagonalization we may work throughout} on a fixed interval $[0,T]$ and consider the joint laws of $({U^n,q_n})$ on
\[
 C([0,T],C_+(\T))\times L^p([0,T]\times\T)_{\mathrm w}.
\]
{Closed norm balls} in the second factor are weakly compact {by Alaoglu's theorem} and
metrizable. Markov's inequality and
\eqref{eq:exist-q-bound}{, together with the tightness of $\{U^n\}$ from Subsection~\ref{sec:exist-approximants},} therefore give tightness on this product
space.  For readability, relabel the resulting {convergent} subsequence
as $n$.  A {Jakubowski--}Skorokhod representation yields
\[
 U^n\longrightarrow U\quad\text{uniformly}{\text{ in } C([0,T],C_+(\T))},\qquad
 q_n\rightharpoonup q\quad\text{weakly in }L^p{([0,T]\times\T),\quad\text{a.s.}}
\]
Put the limiting law on the canonical $(U,q)$-space and let
$\mathcal F_t^{U,q}$ be the completed, right-continuous filtration generated
by the coordinates $U_s$, $s\le t$, and by
\[
 \int_0^s\int_\T q_r(x)g(x)\,dx\,dr,
 \qquad s\le t,
\]
for $g$ in a fixed countable dense subset of $L^{p'}(\T)${, where $p'=p/(p-1)$ is the exponent conjugate to $p$.}

For $\phi,\psi$ in a countable dense subset of $C^\infty(\T)$, the processes
\[
 M^n_t(\phi)
 =\langle U^n_t,\phi\rangle-\langle u_0,\phi\rangle
 -\frac12\int_0^t\langle U^n_s,\phi''\rangle\,ds
\]
and
\[
 M^n_t(\phi)M^n_t(\psi)
 -\int_0^t\int_\T q_n(s,x)\phi(x)\psi(x)\,dx\,ds
\]
satisfy the corresponding martingale increment identities.  {Here we test} them
against bounded continuous functions of finitely many past $U$-coordinates
and past $q$-integrals from the preceding countable family.  {For fixed $s<t$, truncate the martingale and compensated-product
increments at levels $\pm R$. The truncated expectations converge by
uniform convergence of $U^n$ and weak convergence of $q_n$, since the
bracket integrals are tested against
$\mathbf 1_{(s,t]}\phi\psi\in L^{p'}([0,T]\times\T)$.
The moment bounds \eqref{eq:exist-moment} and \eqref{eq:exist-q-bound}
give uniform integrability of the increments, including the products.
Thus the truncation error tends to zero uniformly in $n$ as $R\to\infty$,
and the original identities pass to the limit.}  A monotone-class
argument gives the martingale and bracket identities relative to
$\mathcal F^{U,q}${, hence
\eqref{eq:relaxed-martingale-new}--\eqref{eq:relaxed-bracket-new}
for all smooth test functions by approximation.}

{Fatou's lemma, \eqref{eq:exist-q-bound}, and weak lower semicontinuity
of the $L^p$ norm \cite[Proposition~3.5(iii)]{Brezis2011} give
\begin{equation}\label{eq:relaxed-q-moment}
 \E\|q\|_{L^p([0,T]\times\T)}^p<\infty.
\end{equation}

We next choose a predictable representative of $q$. Take $T\in\N$,
let $D=[0,T]\times\T$, and put $\delta_m=2^{-m}$ for $m\in\N$.
Define linear contractions $S_m,I_m$ on $L^p(D)$ by
\[
 (S_mg)(t,x)=
 \begin{cases}g(t-\delta_m,x),&t>\delta_m,\\0,&t\le\delta_m,\end{cases}
 \qquad
 (I_mg)(t,x)=\delta_m^{-1}
     \int_{(j-1)\delta_m}^{j\delta_m}g(s,x)\,ds
\]
for $(j-1)\delta_m<t\le j\delta_m$, $1\le j\le T2^m$, in the second
formula, and set $(I_mg)(0,x)=0$. Under normalized Lebesgue measure on
$D$, $I_mg$ is the conditional expectation of $g$ given the
$\sigma$-field $\mathcal D_m$ generated by the sets
$((j-1)\delta_m,j\delta_m]\times B$ with $B$ Borel in $\T$.

Let $H_m(\omega,t,\cdot)=(I_m S_m q(\omega))(t,\cdot)$.
This is a nonnegative predictable $L^p(\T)$-valued step process:
on each dyadic interval its value is the average of $q$ on the
preceding interval (zero on the first). This average is measurable
at the left endpoint by the defining past integrals of
$\mathcal F^{U,q}$ and separability of $L^p(\T)$.
Almost surely, with the norms below taken in $L^p(D)$,
\begin{equation}\label{eq:relaxed-dyadic-norm}
 \|H_m-q\|_p^p
  \le 2^{p-1}\big(\|S_mq-q\|_p^p+\|I_mq-q\|_p^p\big)
  \longrightarrow 0.
\end{equation}
The first term tends to zero by continuity of translations in $L^p$
after extending $q$ by zero in time. The second tends to zero by
$L^p$ martingale convergence for the increasing fields $\mathcal D_m$,
which generate the Borel field of $D$ up to null sets.
The right-hand side is bounded by $C_p\|q\|_p^p$. By
\eqref{eq:relaxed-q-moment} and dominated convergence,
$\E\int_0^T\|H_m(t,\cdot)-q(t,\cdot)\|_{L^p(\T)}^p\,dt\to0$.
Along a subsequence $H_m(t,\cdot)$ therefore converges to $q(t,\cdot)$
in $L^p(\T)$ for $\Pp\otimes dt$-almost every $(\omega,t)$.
Taking the $L^p(\T)$ limit where it exists and zero elsewhere gives a
nonnegative predictable $L^p(\T)$-valued version. Each step coefficient
admits a representative measurable in $(\omega,x)$ for the
left-endpoint $\sigma$-field and the spatial Borel field, by
approximation by simple $L^p(\T)$-valued random variables.
Thus a further subsequence has a pointwise limit
$\Pp\otimes dt\otimes dx$-almost everywhere. Taking that limit where
it exists and is finite, and zero elsewhere, gives a jointly
predictable-in-time, Borel-in-space representative. One diagonal
subsequence works for all integer $T$. We denote this version by $q$.}

To prove \eqref{eq:q-away-zero-new}, let $\chi$ be continuous and supported in
a compact subset of $(0,\infty)$. {Almost surely, $U^n\to U$ uniformly on $[0,T]\times\T$.
Proposition~\ref{prop:regularization-general} gives local uniform
convergence of $A_n$ to $A$ on $(0,\infty)$. Since $\chi$ has compact
support there, it follows that
\begin{equation}\label{eq:relaxed-cutoff-uniform}
 \chi(U^n)A_n(U^n)\longrightarrow\chi(U)A(U)
 \quad\text{uniformly on }[0,T]\times\T,\quad\text{a.s.}
\end{equation}
Also $\chi(U^n)\to\chi(U)$ uniformly and $q_n=A_n(U^n)\rightharpoonup q$
in $L^p$. Testing against $L^{p'}$ functions gives
$\chi(U^n)A_n(U^n)\rightharpoonup\chi(U)q$ in $L^p$.
The uniform convergence in \eqref{eq:relaxed-cutoff-uniform} identifies
this weak limit as $\chi(U)A(U)$. Taking cutoffs increasing to
$\mathbf 1_{(0,\infty)}$ and then letting the integer horizons
$T$ increase proves \eqref{eq:q-away-zero-new}.}

{Finally, we prove \eqref{eq:exist-relaxed-mild}. }The family $M(\phi)$ defines an orthogonal martingale measure{ as in \cite[Section~2]{Walsh1986}}. Its bracket
measure has density $q_s(x)$ with respect to $ds\,dx$. {On an enlarged space, integrate
$\mathbf1_{\{q>0\}}/\sqrt q$ against the martingale measure, taking the integrand
to be zero when $q=0$, and add independent white noise on $\{q=0\}$.
The resulting orthogonal martingale measure has covariance $ds\,dx$.
The characterization in \cite[Proposition~2.10]{Walsh1986}
gives a space-time white noise $W$ such that}
\[
 M_t(\phi)=\int_0^t\int_\T\phi(x)\sqrt{q_s(x)}\,W(ds,dx){,\qquad
 t\ge0,\quad \phi\in C(\T).}
\]
{For fixed $T>0$ and nonnegative $\psi\in L^{p'}([0,T]\times\T)$,
\eqref{eq:exist-linear-bound} gives
\[
 \int_0^T\!\int_\T q_n(s,x)\psi(s,x)\,dx\,ds
 \le C\int_0^T\!\int_\T (1+U^n_s(x))\psi(s,x)\,dx\,ds.
\]
On the representation space, let $n\to\infty$. Weak convergence of $q_n$
on the left and uniform convergence of $U^n$ on the right give
\[
 \int_0^T\!\int_\T q_s(x)\psi(s,x)\,dx\,ds
 \le C\int_0^T\!\int_\T (1+U_s(x))\psi(s,x)\,dx\,ds
 \qquad\text{a.s.}
\]
Using a countable dense subset of the nonnegative cone of $L^{p'}$ for each
integer $T$, we obtain these inequalities simultaneously for all nonnegative
$\psi$ and all integer $T$, almost surely. Letting $T\uparrow\infty$, we
conclude that, almost surely, $q_s(x)\le C(1+U_s(x))$ for Lebesgue-almost
every $(s,x)$. Replacing $q$ by $q\wedge C(1+U)$ makes this bound hold
for every $(s,x)$. The weak identities
\eqref{eq:relaxed-martingale-new}--\eqref{eq:relaxed-bracket-new} now give
\eqref{eq:exist-relaxed-mild} by the argument in the proof of
\cite[Theorem~2.1]{Shiga1994}, using the periodic heat kernel on $\T$
and the bound on $q$ in place of condition~(2.2) there.}
\end{proof}

\subsection{Vanishing of the bracket density on the zero set}

\begin{lemma}[Vanishing of the bracket density on the zero set]\label{lem:exist-tangency}
Let $(U,q,W)$ {be as in Proposition~\ref{prop:exist-relaxed}}. Then
\begin{equation}\label{eq:exist-tangency}
 q(t,x)\1_{\{U_t(x)=0\}}=0
\end{equation}
for $\Pp\otimes dt\otimes dx$-almost every $(\omega,t,x)$.
\end{lemma}

\begin{proof}
Fix ${\delta,}T>0$ and write ${C_T}=(0,T)\times\T$. It suffices to show
that the expected space-time measure
\begin{equation}\label{eq:tangency-mass}
 m_\delta=\int_{{C_T}}\Pp(U_t(x)=0,\ q_t(x)\ge\delta)\,\dd x\,\dd t
\end{equation}
is zero. {The corresponding random space-time measure then vanishes almost surely.} We first explain why looking at the last $r$ units of time
can detect this event. Take $0<r<\min\{1,T\}$ and $r<t<T$. Splitting
the mild formula \eqref{eq:exist-relaxed-mild} at $t-r$ gives
\begin{equation}\label{eq:tangency-restart}
 U_t(x)=(S_rU_{t-r})(x)+\int_{t-r}^t\!\int_\T
 p_{t-s}(x-y)\sqrt{q_s(y)}\,W(ds,dy).
\end{equation}
Freeze $q_s(y)$ at its value $q_{t-r}(x)$ at the start of the interval.
The resulting approximation to $U_t(x)$ is
\[
 Y_r(t,x)=(S_rU_{t-r})(x)+\sqrt{q_{t-r}(x)}
            \int_{t-r}^t\!\int_\T p_{t-s}(x-y)\,W(ds,dy).
\]
Given $\cF_{t-r}$, both the first term and the coefficient of the integral
are known. The integral is centered Gaussian and independent of $\cF_{t-r}$.
Thus the conditional mean of $Y_r(t,x)$ is $(S_rU_{t-r})(x)$ and its
conditional variance is $q_{t-r}(x)\int_{t-r}^t\int_\T p_{t-s}(x-y)^2\,\dd y\,\dd s$.
By symmetry and the semigroup property,
$\int_\T p_u(z)^2\,\dd z=p_{2u}(0)\asymp u^{-1/2}$ for $0<u\le1$.
Integrating over $0<u<r$ gives
\begin{equation}\label{eq:tangency-kernel-mass}
 c\sqrt r\le\int_0^r\!\int_\T p_u(z)^2\,\dd z\,\dd u\le C\sqrt r .
\end{equation}
Thus, on $\{q_{t-r}(x)\ge\delta/2\}$, \eqref{eq:tangency-kernel-mass}
bounds the conditional standard deviation of $Y_r(t,x)$ from below by
$c\sqrt{\delta}\,r^{1/4}$. {For fixed} $\lambda>0$, the Gaussian density bound
{therefore gives}
{
\begin{equation}\label{eq:tangency-gaussian-bound}
 \Pp\!\left(-\lambda r^{1/4}\le Y_r(t,x)\le\lambda r^{1/4}
                \,\middle|\,\cF_{t-r}\right)
 \le \frac{C\lambda}{\sqrt{\delta}}{,\qquad \text{a.s. on }\{q_{t-r}(x)\ge\delta/2\}.}
\end{equation}}
Write ${C_{r,T}}=(r,T)\times\T$. The error made by replacing $U_t(x)$
with $Y_r(t,x)$ is

\[
 R_r(t,x):=U_t(x)-Y_r(t,x).
\]
 On $\{U_t(x)=0\}$
we have $Y_r(t,x)=-R_r(t,x)$. Hence, for $b=\lambda r^{1/4}$,
{
\begin{equation}\label{eq:tangency-event-split}
 \begin{aligned}
 \{{q_t(x)\ge\delta,\ }U_t(x)=0\}
 &\subseteq \{{q_t(x)\ge\delta,\ }|Y_r(t,x)|\le b\}\ \cup\ \{|R_r(t,x)|>b\}\\
 &{\subseteq \{|q_t(x)-q_{t-r}(x)|\ge\delta/2\}
     \cup \{q_{t-r}(x)\ge\delta/2,\ |Y_r(t,x)|\le b\}}\\
 &\qquad {{}\cup \{|R_r(t,x)|>b\}.}
 \end{aligned}
\end{equation}}
{The contribution to $m_\delta$ from the middle event in
\eqref{eq:tangency-event-split} will be bounded using
\eqref{eq:tangency-gaussian-bound}. We will show that the contributions
from the other two events tend to zero as $r\downarrow0$, starting
with the last event.}

\smallskip\noindent
\emph{Step 1. Estimate $\int_{{C_{r,T}}}\E|R_r(t,x)|^2\,\dd x\,\dd t$.}

Subtracting the formula for $Y_r(t,x)$ from \eqref{eq:tangency-restart} gives
\[
 R_r(t,x)=\int_{t-r}^{t}\!\int_\T p_{t-s}(x-y)
       \bigl(\sqrt{q_s(y)}-\sqrt{q_{t-r}(x)}\bigr)\,W(ds,dy).
\]
The frozen coefficient $\sqrt{q_{t-r}(x)}$ is $\cF_{t-r}$-measurable, so
the integrand is predictable on $(t-r,t]$. Proposition~\ref{prop:exist-relaxed} gives
\begin{equation}\label{eq:tangency-proof-MT}
 {\mu_T}:=\E\int_{{C_T}}q_t(x)\,\dd x\,\dd t<\infty .
\end{equation}
Together with \eqref{eq:tangency-kernel-mass}, this
gives square integrability of $R_r(t,x)$ for almost every
$(t,x)\in {C_{r,T}}$. To estimate
$\int_{{C_{r,T}}}\E|R_r(t,x)|^2\,\dd x\,\dd t$, define
\[
 D(s,z)=\E\int_s^T\!\int_\T
 |q_{t-s}(x-z)-q_t(x)|\,\dd x\,\dd t,\qquad 0<s<T.
\]
We claim that
\begin{equation}\label{eq:tangency-translation-limit}
 \lim_{(s,z)\to(0,0)}D(s,z)=0 .
\end{equation}
Fix $\omega$ with $\int_{{C_T}}q_t(x,\omega)\,\dd x\,\dd t<\infty$.
Given $\varepsilon>0$, choose a smooth $g$ on $[0,T]\times\T$ such that
$\int_{{C_T}}|q_t(x,\omega)-g(t,x)|\,\dd x\,\dd t<\varepsilon$.
Inserting $g(t-s,x-z)$ and $g(t,x)$ gives
\[
 \begin{aligned}
 &\int_s^T\!\int_\T |q_{t-s}(x-z,\omega)-q_t(x,\omega)|\,\dd x\,\dd t\\
 &\qquad\le 2\varepsilon+
   \int_s^T\!\int_\T |g(t-s,x-z)-g(t,x)|\,\dd x\,\dd t .
 \end{aligned}
\]
The displayed
integral involving $g$ tends to zero by uniform continuity. Letting
$\varepsilon\downarrow0$ proves convergence for this $\omega$.
The left side is bounded by $2\int_{{C_T}}q_t(x,\omega)\,\dd x\,\dd t$,
which has finite expectation $2{\mu_T}$ by \eqref{eq:tangency-proof-MT}.
Dominated convergence now proves \eqref{eq:tangency-translation-limit}.

For almost every $(t,x)\in {C_{r,T}}$, It\^o's isometry on $(t-r,t]$ gives
\[
 \E|R_r(t,x)|^2
 =\int_{t-r}^t\!\int_\T p_{t-s}(x-y)^2
    \E\big|\sqrt{q_s(y)}-\sqrt{q_{t-r}(x)}\big|^2\,\dd y\,\dd s .
\]
Using $|\sqrt a-\sqrt b|^2\le |a-b|$ and inserting $q_t(x)$, we obtain
\[
 \E|R_r(t,x)|^2\le
 \int_{t-r}^t\!\int_\T p_{t-s}(x-y)^2
 \Bigl(\E|q_s(y)-q_t(x)|+\E|q_t(x)-q_{t-r}(x)|\Bigr)\,\dd y\,\dd s .
\]
To integrate in $(t,x)$, set $u=t-s$ and $z=x-y$. The time lag $u$ now
runs between $0$ and $r$ for every $t\in(r,T)$. At each fixed $(u,z)$,
\[
 \begin{aligned}
 \int_{{C_{r,T}}}\E|q_{t-u}(x-z)-q_t(x)|\,\dd x\,\dd t&\le D(u,z),\\
 \int_{{C_{r,T}}}\E|q_t(x)-q_{t-r}(x)|\,\dd x\,\dd t&=D(r,0).
 \end{aligned}
\]
Indeed, $r<t<T$ is contained in $u<t<T$ for the first integral,
and the second has exactly the integration range in $D(r,0)$.
Tonelli's theorem gives
\begin{equation}\label{eq:tangency-integrated-error}
 \int_{{C_{r,T}}}\E|R_r(t,x)|^2\,\dd x\,\dd t
 \le\int_0^r\!\int_\T p_u(z)^2\bigl(D(u,z)+D(r,0)\bigr)\,\dd z\,\dd u{=:I_r} .
\end{equation}
Given $\eta>0$, use \eqref{eq:tangency-translation-limit} to choose $a>0$ so that $D(u,z)\le\eta$ for $0<u<a$ and
$d_\T(z,0)\le a$. For $r<a$, the contribution {to $I_r$} from this
neighborhood is at most $C\eta\sqrt r$ by \eqref{eq:tangency-kernel-mass}.
Outside it, the triangle inequality in the definition of $D$ bounds
$D(u,z)$ by $2{\mu_T}$. The Gaussian heat-kernel bound gives
\[
 \begin{aligned}
 \int_0^r\!\int_{\{d_\T(z,0)>a\}}p_u(z)^2\,\dd z\,\dd u
 &{\le \int_0^r\!\left(\int_\T p_u(z)\,\dd z\right)
 C u^{-1/2}\exp\{-a^2/(Cr)\}\,\dd u}\\
 &\le C\sqrt r\,\exp\{-a^2/(Cr)\}.
 \end{aligned}
\]
For fixed $a$ this tail is $o(\sqrt r)$. Since $\eta$ is arbitrary
and $D(r,0)\to0$,
\eqref{eq:tangency-integrated-error} {and \eqref{eq:tangency-kernel-mass} yield}
\begin{equation}\label{eq:tangency-remainder-small}
 \int_{{C_{r,T}}}\E|R_r(t,x)|^2\,\dd x\,\dd t=o(\sqrt r)
 \qquad\text{as }r\downarrow0.
\end{equation}

\smallskip\noindent\emph{Step 2. Bound  $m_\delta$.}\\
{Let}
\[
 E_\delta(t,x)=\{U_t(x)=0,\ q_t(x)\ge\delta\},\qquad (t,x)\in {C_T}.
\]
Fix $(t,x)\in {C_{r,T}}$. {By \eqref{eq:tangency-event-split},}
\begin{equation}\label{eq:tangency-probability-split}
 \Pp(E_\delta(t,x))\le I_r^1(t,x)+I_r^2(t,x)+I_r^3(t,x),
\end{equation}
where
\[
 \begin{aligned}
 I_r^1(t,x)&=\Pp\bigl(|q_t(x)-q_{t-r}(x)|\ge\delta/2\bigr),\\
 I_r^{{3}}(t,x)&=\Pp\bigl(|R_r(t,x)|>\lambda r^{1/4}\bigr),\\
 I_r^{{2}}(t,x)&=\Pp\bigl(q_{t-r}(x)\ge\delta/2,\,
                       |Y_r(t,x)|\le\lambda r^{1/4}\bigr).
 \end{aligned}
\]
Markov's inequality and \eqref{eq:tangency-translation-limit} give
{
\begin{equation}\label{eq:tangency-est-translation}
 \begin{aligned}
 \int_{{C_{r,T}}} I_r^1(t,x)\,\dd x\,\dd t
 &\le\frac{2}{\delta}
       \int_{{C_{r,T}}}\E|q_t(x)-q_{t-r}(x)|\,\dd x\,\dd t\\
 &=\frac{2D(r,0)}{\delta}\longrightarrow0
       \qquad\text{as }r\downarrow0.
 \end{aligned}
\end{equation}}
Chebyshev's inequality and \eqref{eq:tangency-remainder-small} give
{
\begin{equation}\label{eq:tangency-est-remainder}
 \int_{{C_{r,T}}} I_r^{{3}}(t,x)\,\dd x\,\dd t
 \le\frac{1}{\lambda^2\sqrt r}
        \int_{{C_{r,T}}}\E|R_r(t,x)|^2\,\dd x\,\dd t
 \longrightarrow0\qquad\text{as }r\downarrow0.
\end{equation}}

For $I_r^{{2}}(t,x)$, condition on $\cF_{t-r}$ {and use \eqref{eq:tangency-gaussian-bound} to see that}
\[
 \begin{aligned}
 I_r^{{2}}(t,x)
 &=\E\!\left[\1_{\{q_{t-r}(x)\ge\delta/2\}}\,
       \Pp\!\left(|Y_r(t,x)|\le\lambda r^{1/4}
                   \,\middle|\,\cF_{t-r}\right)\right]\\
 &\le\frac{{C}\lambda}{\sqrt\delta}.
 \end{aligned}
\]
Thus
{
\begin{equation}\label{eq:tangency-est-gaussian}
 \int_{{C_{r,T}}} I_r^{{2}}(t,x)\,\dd x\,\dd t
 \le \frac{{C}(T-r)\lambda}{\sqrt\delta}
 \le \frac{{C}T\lambda}{\sqrt\delta}.
\end{equation}}
The strip $(0,r]\times\T$ has space-time measure $r$. Using
\eqref{eq:tangency-probability-split}{, \eqref{eq:tangency-est-translation}, \eqref{eq:tangency-est-remainder}, and \eqref{eq:tangency-est-gaussian}}, we obtain
\begin{equation}\label{eq:tangency-measure-bound}
 \begin{aligned}
 m_\delta
 &\le {\limsup_{r\downarrow0}}\int_{{C_{r,T}}}\bigl(I_r^1(t,x)+I_r^2(t,x)+I_r^3(t,x)\bigr)
                     \,\dd x\,\dd t{\le \frac{CT\lambda}{\sqrt\delta}.}
 \end{aligned}
\end{equation}
Letting $\lambda\downarrow0$ yields $m_\delta=0${, as required.}
\end{proof}

\begin{remark}[Why occupation formulas for spatial averages are not enough]
\label{rem:interior-tangency}
For a smooth nonnegative test function $\phi$, the spatial average
$Y_t^\phi=\langle U_t,\phi\rangle$ is a nonnegative continuous
semimartingale, with
\[
 d\langle Y^\phi\rangle_t
 =\left(\int_\T q_t(x)\phi(x)^2\,\dd x\right)\dd t.
\]
The scalar occupation formula makes this bracket vanish when
$Y_t^\phi=0$. Since $U\ge0$, that condition means that $U_t$ vanishes
throughout the support of $\phi$. Thus this direct argument identifies
$q=0$ on the spatial interior of the zero set, but does not cover its
spatial boundary. Lemma~\ref{lem:exist-tangency} treats the whole zero
set by looking at the recent noise in the value $U_t(x)$ itself.
Its Gaussian argument does not require any spatial continuity of $q$.
Fournier and Printems \cite[Section~4, Theorem~4.1]{FournierPrintems2010}
also freeze the noise coefficient over a short time interval. They assume
that the noise coefficient $\sigma$ is H\"older continuous with exponent
$\theta\in(1/2,1]$. Under their hypotheses, for each $t>0$ and
$x\in[0,1]$ the law of $U(t,x)$ has a density on $\{r:\sigma(r)\ne0\}$. Here
$L^1$ translation continuity of the relaxed bracket yields the
space-time assertion \eqref{eq:exist-tangency}.

\end{remark}

\begin{proof}[Proof of the existence assertion in Theorem~\ref{thm:main}]
Proposition~\ref{prop:exist-relaxed} gives a {weak} limit $(U,q)$.
Equation \eqref{eq:q-away-zero-new} identifies $q=A(U)$ {a.e.} on $\{U>0\}${, a.s.}, while
Lemma~\ref{lem:exist-tangency} gives $q=0$ {a.e.} on $\{U=0\}${, a.s.} Since $A(0)=0$,
\[
 q=A(U)\qquad\Pp\otimes dt\otimes dx\text{-a.e.}
\]
Substitution into \eqref{eq:exist-relaxed-mild} gives the exact mild equation
\eqref{eq:mild}.
\end{proof}

\subsection{A quantitative consequence for occupation of the zero set}
\label{sec:zero-occupation}

Assume $a_*=A(0+)>0$ and write
\[
 \mathsf Z_t=\{x\in\T:U_t(x)=0\}.
\]

Let
\[
 \mathsf M_t=\int_\T U_t(x)\,dx,\qquad
 \mathcal O_{a,T}=\int_a^{a+T}|\mathsf Z_s|\,ds,
 \qquad \mathcal O_T=\mathcal O_{0,T},
\]
where $a\ge0$, $T>0$, and $|\cdot|$ denotes Lebesgue measure on the unit
torus.  Then $\mathsf M$ is nonnegative and continuous, $\mathsf M-\mathsf M_0$
is a local martingale, and
\[
 \langle \mathsf M\rangle_T
 =\int_0^T\int_\T A(U_s(x))\,dx\,ds
 \ge a_*(T-\mathcal O_T).
\]
Let $\tau^B_{-\mathsf M_0}$ be the first time a standard Brownian motion started at
zero hits $-\mathsf M_0$.  The Dambis--Dubins--Schwarz representation
\cite{RevuzYor1999} gives the clock constraint
\begin{equation}\label{eq:zero-clock}
 a_*(T-\mathcal O_T)\le\langle \mathsf M\rangle_T
 \le\tau^B_{-\mathsf M_0}.
\end{equation}
Let $\Phi_{\mathrm N}$ denote the standard normal distribution function.
For deterministic initial mass $\mathsf M_0$, the reflection principle gives
\begin{equation}\label{eq:zero-occupation-prob}
 \Pp(\mathcal O_T=0)
 \le2\Phi_{\mathrm N}\left(
   \frac{\mathsf M_0}{\sqrt{a_*T}}\right)-1<1.
\end{equation}
The shifted Dambis--Dubins--Schwarz representation and the strong Markov
property of its Brownian motion give, for every $a\ge0$ and $T>0$,
\[
 \Pp(\mathcal O_{a,T}=0)
 \le \E\left[
  2\Phi_{\mathrm N}\left(
    \frac{\mathsf M_a}{\sqrt{a_*T}}\right)-1\right]<1.
\]
Taking $a=0$ gives the bound for random initial mass $\mathsf M_0$.
Thus every positive deterministic time interval has strictly positive
probability of positive space-time occupation of the zero set.  If
$\zeta=\inf\{t\ge0:\mathsf M_t=0\}$ denotes the extinction time, this does not
imply positive zero-set measure at every deterministic time on
$\{t<\zeta\}$.

\clearpage
\appendix
\phantomsection
\addcontentsline{toc}{part}{Appendices}

\begin{center}
 {\Large\bfseries Appendices}
\end{center}
\medskip

\section{Proof of Lemma~\ref{lem:finite-scalar-semigroups}}
\label{app:scalar}

This appendix records the scalar derivative calculus used in
Lemma~\ref{lem:finite-scalar-semigroups}, including the boundary values and
bounded-test extension needed by the split approximation.
Differentiability preservation at a square-root boundary is classical
\cite{Dorea1976,Ethier1978}; the CIR special case has explicit
higher-derivative formulas through zero
\cite{Alfonsi2005,AlfonsiLombardo2024}.
We give the specialization for the full nonlinear $A_\nu$ because its
second derivative produces a nonconstant killing potential.
For the chord approximation, $A_\nu$ is exactly linear on a neighborhood of zero.
The semigroup still depends on the coefficient at all heights.

Fix $\nu\in(0,1]$, abbreviate $a=A_\nu$, and first take unit rate.  On smooth
functions set
\begin{equation}\label{eq:scalar-app-operators}
 \begin{aligned}
  L_0f&=\frac12af'',\\
  L_1g&=\frac12ag''+\frac12a'g'
       =\frac12(ag')',\\
  L_2k&=\frac12ak''+a'k'+\frac12a''k
       =\left(\frac12ak'+\frac12a'k\right)'.
 \end{aligned}
\end{equation}
These operators are forced by differentiation:
\begin{equation}\label{eq:scalar-app-generator-intertwinings}
 D(L_0f)=L_1(Df),\qquad D^2(L_0f)=L_2(D^2f).
\end{equation}
The diffusion parts of $L_1$ and $L_2$ are the generators of the auxiliary
processes $Y^{[1]}$ and $Y^{[2]}$ from
Section~\ref{sec:solution-class}, at unit
rate; the zeroth-order term $a''/2$ in $L_2$ is represented by the
Feynman--Kac factor.  If $Q^{[0]},Q^{[1]},Q^{[2]}$ denote the resulting
unit-rate semigroups, the desired identities are
\begin{equation}\label{eq:scalar-app-target}
 DQ_t^{[0]}f=Q_t^{[1]}Df,
 \qquad
 D^2Q_t^{[0]}f=Q_t^{[2]}D^2f.
\end{equation}
The calculation in \eqref{eq:scalar-app-generator-intertwinings} explains
the formulas but does not by itself justify differentiation at the
degenerate boundary point $0$.  We do that below by differentiating resolvent
equations and then using the Euler approximation for strongly continuous
semigroups.  The general rate $c=\lambda_i$ in
Lemma~\ref{lem:finite-scalar-semigroups} follows at the end by the time
change $t\mapsto ct$.

For $k=0,1,2$, let $C_b^k([0,\infty))$ be the functions with bounded
continuous derivatives through order $k$, with right derivatives at zero.
Let $C_0^k([0,\infty))$ consist of those functions for which the function
and its derivatives through order $k$ vanish at infinity.  The assumptions
on $A_\nu$ give
\begin{equation}\label{eq:scalar-app-a-properties}
 \begin{gathered}
 a\in C^3([0,\infty)),\qquad a(0)=0,\qquad a'(0)>0,\\
 a'\ge0,\qquad a''\le0,
 \qquad a',a'',a'''\ \hbox{bounded},
 \end{gathered}
\end{equation}
and, as $x\downarrow0$,
\begin{equation}\label{eq:scalar-app-a-asymptotic}
 a(x)=a'(0)x+O(x^2),
 \qquad
 0\le a(x)\le a'(0)x,
 \qquad
 0\le a'(x)\le a'(0).
\end{equation}

\subsection{The three scalar semigroups}

For $m=0,1,2$, consider
\begin{equation}\label{eq:scalar-app-sdes}
 dX_t^{[m]}=\frac m2a'(X_t^{[m]})\,dt
             +\sqrt{a(X_t^{[m]})}\,dB_t.
\end{equation}
For $m=0$, zero is absorbing.  For $m=1,2$, the solution started from zero
is the entrance solution selected by \eqref{eq:scalar-app-sdes}.  Write
$\widehat Q^{[m]}$ for the transition semigroup of $X^{[m]}$, so that
$Q^{[0]}=\widehat Q^{[0]}$ and $Q^{[1]}=\widehat Q^{[1]}$, and define
\begin{equation}\label{eq:scalar-app-Q2}
 Q_t^{[2]}g(x)
 =\E_x\left[
   \exp\left\{\frac12\int_0^t a''(X_s^{[2]})\,ds\right\}
   g(X_t^{[2]})
 \right].
\end{equation}

\begin{proposition}[$C_0$-semigroup framework]
\label{prop:scalar-app-C0}
For every $m=0,1,2$, equation \eqref{eq:scalar-app-sdes} has a unique
nonnegative nonexplosive strong solution from every $x\ge0$, and
$\widehat Q^{[m]}$ is a strongly continuous positive contraction semigroup
on $C_0([0,\infty))$.  For $m=1,2$, zero is inaccessible from the interior,
and the solution started from zero is the canonical Feller entrance
extension.  The operators $Q^{[2]}$ in \eqref{eq:scalar-app-Q2} form a
strongly continuous sub-Markov contraction semigroup on
$C_0([0,\infty))$.
\end{proposition}

\begin{proof}
For fixed $\nu$, the drifts $ma'/2$ are bounded and globally Lipschitz, and
\[
 \left|\sqrt{a(x)}-\sqrt{a(y)}\right|^2
 \le a'(0)|x-y|.
\]
Extend the coefficients to the line by $a(x)=a(x^+)$ and
$a'(x)=a'(x^+)$.  The scalar Yamada--Watanabe argument gives pathwise
uniqueness, while continuous coefficients of linear growth give weak
existence.  Applying It\^o's formula to smooth approximations of the
negative part shows that solutions started in $[0,\infty)$ stay there.
Weak existence and pathwise uniqueness therefore give the unique strong
solutions in the proposition.  It\^o's formula, the boundedness of the
drift, the bound $a(x)\le C_\nu(1+x)$, BDG, and Gronwall yield
\begin{equation}\label{eq:scalar-app-moment-bound}
 \E_x\sup_{s\le T}(1+(X_s^{[m]})^2)
 \le C_{T,\nu}(1+x^2),
\end{equation}
so the solutions do not explode.

Synchronous coupling and the same Yamada--Watanabe estimate give, for fixed
$T$,
\begin{equation}\label{eq:scalar-app-initial-cont}
 \sup_{t\le T}\E|X_t^{[m],x}-X_t^{[m],y}|
 \le C_{T,\nu}|x-y|.
\end{equation}
The SDE itself, using boundedness of the drift and BDG for the martingale
part, also gives for each $R<\infty$
\begin{equation}\label{eq:scalar-app-time-cont}
 \sup_{0\le x\le R}\E_x|X_t^{[m]}-x|^2
 \le C_{R,\nu}(t+t^2)\longrightarrow0
 \qquad(t\downarrow0).
\end{equation}
Together, \eqref{eq:scalar-app-initial-cont} and
\eqref{eq:scalar-app-time-cont} give stochastic continuity locally uniformly
in the initial point, and hence the transition operators are Feller.  Moreover,
\begin{equation}\label{eq:scalar-app-escape-infinity}
 \E|X_t^{[m],x}-x|^2\le C_{t,\nu}(1+x).
\end{equation}
For each fixed $R$, Chebyshev's inequality therefore gives
\[
 \sup_{x>2R}\Pp_x(X_t^{[m],x}\le R)
 \le \sup_{x>2R}
 \frac{C_{t,\nu}(1+x)}{(x-R)^2}
 \longrightarrow0
 \qquad(R\to\infty).
\]
It follows that $\widehat Q_t^{[m]}$ maps $C_0$ into itself.  The local-uniform
stochastic continuity just proved and the preceding tail estimate imply
strong continuity on $C_0$.

For completeness, the scale and speed densities for the diffusion with
generator
\[
 \frac12a\partial_{xx}+\frac m2a'\partial_x,
 \qquad m=1,2,
\]
are, up to constants,
\begin{equation}\label{eq:scalar-app-scale-speed}
 s_m'(x)=a(x)^{-m},\qquad \mathfrak m_m'(x)=2a(x)^{m-1}.
\end{equation}
By \eqref{eq:scalar-app-a-asymptotic}, $s_m(0+)=-\infty$, so zero is
inaccessible from the interior, whereas
\[
 \int_0^c\left(\int_0^y\mathfrak m_m'(z)\,dz\right)s_m'(y)\,dy<\infty.
\]
Thus zero is an entrance boundary.  Continuity in the starting point from
\eqref{eq:scalar-app-initial-cont} shows that the solutions started from
zero give the canonical Feller entrance extensions.

Finally, $a''/2$ is bounded, continuous, and nonpositive.  The standard
Feynman--Kac construction therefore shows that $Q^{[2]}$ preserves $C_0$,
is sub-Markov, and is strongly continuous.  For example,
\[
 \|Q_t^{[2]}f-f\|_\infty
 \le \|\widehat Q_t^{[2]}f-f\|_\infty
 +(1-e^{-t\|a''/2\|_\infty})\|f\|_\infty.
\]
\end{proof}

\begin{lemma}[Locally uniform scalar moments]
\label{lem:scalar-app-local-moments}
For $m=0,1,2$, every compact $K\subset[0,\infty)$, every $T<\infty$, and
every $p\ge2$,
\[
 \sup_{x\in K}\E_x\sup_{s\le T}(1+(X_s^{[m]})^p)<\infty.
\]
The same statement applies to the underlying $m=2$ diffusion in the
Feynman--Kac semigroup.
\end{lemma}

\begin{proof}
Apply It\^o's formula to $(1+X^2)^{p/2}$, use boundedness of the drift and
$a(x)\le C_\nu(1+x)$, and then apply BDG and Gronwall.
\end{proof}

\subsection{Resolvent derivative identities on the closed half-line}

For $r=0,1,2$, let
\begin{equation}\label{eq:scalar-app-resolvents}
 R_\lambda^{[r]}f
 :=\int_0^\infty e^{-\lambda t}Q_t^{[r]}f\,dt.
\end{equation}
The resolvent turns the parabolic problem into an ordinary differential
equation and makes the boundary flux explicit.  We first record the
uniqueness statement that will identify its solutions.

\begin{lemma}[Uniqueness of the scalar resolvent problems]
\label{lem:scalar-app-resolvent-unique}
Fix $\lambda>0$.
\begin{enumerate}[label=\textup{(\roman*)}]
\item If $w\in C([0,\infty))\cap C^2((0,\infty))$ has at most linear
growth, satisfies $(\lambda-L_0)w=0$, and $w(0)=0$, then $w\equiv0$.
\item If $w\in C([0,\infty))\cap C^2((0,\infty))$ has at most linear
growth and satisfies $(\lambda-L_1)w=0$, then $w\equiv0$.
\end{enumerate}
\end{lemma}

\begin{proof}
Put $c_\nu=a'(0)$ and $\Psi(x)=K+1+x^2$, where $K$ is large enough that
\begin{equation}\label{eq:scalar-app-global-barrier}
 (\lambda-L_m)\Psi\ge0,
 \qquad m=0,1.
\end{equation}
Such a $K$ exists because $0\le a(x)\le c_\nu x$ and
$0\le a'(x)\le c_\nu$.  Optional stopping of
$e^{-\lambda t}\Psi(X_t)$ gives
\begin{align}
 \E_x[e^{-\lambda\tau_R};\tau_R<\tau_0]
 &\le\frac{\Psi(x)}{\Psi(R)}
 &&\text{for the absorbed $L_0$ diffusion},
 \label{eq:scalar-app-hit-L0}\\
 \E_x[e^{-\lambda\tau_R};\tau_R<\infty]
 &\le\frac{\Psi(x)}{\Psi(R)}
 &&\text{for the entrance $L_1$ diffusion}.
 \label{eq:scalar-app-hit-L1}
\end{align}

For part~\textup{(i)}, stop first on $[\varepsilon,R]$.  The bounded-interval
Feynman--Kac formula yields
\[
 w(x)=w(R)\E_x[e^{-\lambda\tau_R};\tau_R<\tau_\varepsilon]
 +w(\varepsilon)\E_x[e^{-\lambda\tau_\varepsilon};
                        \tau_\varepsilon<\tau_R].
\]
Letting $\varepsilon\downarrow0$ and using $w(0)=0$ gives
\[
 w(x)=w(R)\E_x[e^{-\lambda\tau_R};\tau_R<\tau_0].
\]
Since $|w(R)|=O(R)$ and $\Psi(R)\asymp R^2$, letting $R\to\infty$ in
\eqref{eq:scalar-app-hit-L0} gives $w(x)=0$.

For part~\textup{(ii)}, apply It\^o's formula up to
$t\wedge\tau_\varepsilon\wedge\tau_R$.  Since zero is an entrance
boundary, $\tau_\varepsilon\uparrow\infty$ almost surely as
$\varepsilon\downarrow0$.  The discount and the linear-growth moment bound
remove the lower-boundary and terminal terms as $\varepsilon\downarrow0$
and then $t\uparrow\infty$.  Hence
\[
 w(x)=w(R)\E_x[e^{-\lambda\tau_R};\tau_R<\infty],
\]
and \eqref{eq:scalar-app-hit-L1} again gives $w\equiv0$ after
$R\to\infty$.
\end{proof}

\begin{proposition}[Resolvent derivative intertwinings]
\label{prop:scalar-app-resolvent-intertwinings}
For $f\in C_0^1([0,\infty))$,
\begin{equation}\label{eq:scalar-app-resolvent-D1}
 D R_\lambda^{[0]}f=R_\lambda^{[1]}Df.
\end{equation}
For $g\in C_0^1([0,\infty))$,
\begin{equation}\label{eq:scalar-app-resolvent-D2}
 D R_\lambda^{[1]}g=R_\lambda^{[2]}Dg.
\end{equation}
Both derivatives at zero are right derivatives.
\end{proposition}

\begin{proof}
We first take smooth compactly supported data.  The general case follows by
$C_0^1$ approximation and the contraction bounds for the resolvents.  On
each interval $[\varepsilon,R]\subset(0,\infty)$, the coefficients are
uniformly elliptic and smooth, so the resolvents are classical solutions and
the following differentiations are legitimate.

Let $v=R_\lambda^{[1]}f'$.  Then
\[
 \lambda v-\frac12(av')'=f'.
\]
The flux $av'/2$ has a finite limit at zero because its derivative is
$\lambda v-f'$.  A nonzero limit would imply $|v'(x)|\asymp x^{-1}$ near
zero, contradicting the continuity and boundedness of $v$.  Therefore
\begin{equation}\label{eq:scalar-app-first-flux-zero}
 \lim_{x\downarrow0}a(x)v'(x)=0.
\end{equation}
Define
\[
 u(x)=\frac{f(0)}\lambda+\int_0^xv(y)\,dy.
\]
Integrating the equation for $v$ from zero to $x$ and using
\eqref{eq:scalar-app-first-flux-zero} gives
\[
 (\lambda-L_0)u=f,
 \qquad
 u(0)=\frac{f(0)}\lambda.
\]
The difference $u-R_\lambda^{[0]}f$ has at most linear growth and satisfies
Lemma~\ref{lem:scalar-app-resolvent-unique}\textup{(i)}, so it vanishes.
This proves \eqref{eq:scalar-app-resolvent-D1}.

For the second identity, let $z=R_\lambda^{[2]}g'$.  Then
\begin{equation}\label{eq:scalar-app-second-resolvent-div}
 \lambda z-\left(\frac12az'+\frac12a'z\right)'=g'.
\end{equation}
The flux in parentheses has a finite limit at zero.  Since
$a'(x)z(x)\to a'(0)z(0)$, the quantity $a(x)z'(x)$ also has a finite limit.
A nonzero limit would force logarithmic divergence of $z$, so
\begin{equation}\label{eq:scalar-app-second-flux-zero}
 \lim_{x\downarrow0}a(x)z'(x)=0,
 \qquad
 \lim_{x\downarrow0}
 \left(\frac12a(x)z'(x)+\frac12a'(x)z(x)\right)
 =\frac12a'(0)z(0).
\end{equation}
Set
\[
 C_\lambda
 =\frac{g(0)+\frac12a'(0)z(0)}\lambda,
 \qquad
 w(x)=C_\lambda+\int_0^xz(y)\,dy.
\]
Integrating \eqref{eq:scalar-app-second-resolvent-div} gives
$(\lambda-L_1)w=g$.  The difference $w-R_\lambda^{[1]}g$ has at most
linear growth and satisfies
Lemma~\ref{lem:scalar-app-resolvent-unique}\textup{(ii)}.  Thus it is zero,
and differentiation proves \eqref{eq:scalar-app-resolvent-D2}.
\end{proof}

\subsection{Passage from resolvents to semigroups}

\begin{proof}[Proof of Lemma~\ref{lem:finite-scalar-semigroups}]
We first work at unit rate.  For $t>0$ put $\lambda_n=n/t$.  By
Proposition~\ref{prop:scalar-app-C0} and the Euler formula for strongly
continuous contraction semigroups,
\begin{equation}\label{eq:scalar-app-Euler}
 (\lambda_nR_{\lambda_n}^{[r]})^n
 \longrightarrow Q_t^{[r]}
 \quad\text{strongly on }C_0([0,\infty)),
 \qquad r=0,1,2.
\end{equation}
For $f\in C_0^1$, iteration of
\eqref{eq:scalar-app-resolvent-D1} gives
\[
 D(\lambda_nR_{\lambda_n}^{[0]})^nf
 =(\lambda_nR_{\lambda_n}^{[1]})^nDf.
\]
Both the functions and their derivatives converge uniformly, so closedness
of differentiation under uniform convergence gives
$DQ_t^{[0]}f=Q_t^{[1]}Df$, including the right derivative at zero.  If
$f\in C_0^2$, apply \eqref{eq:scalar-app-resolvent-D2} once more to obtain
\[
 D^2(\lambda_nR_{\lambda_n}^{[0]})^nf
 =(\lambda_nR_{\lambda_n}^{[2]})^nD^2f,
\]
and \eqref{eq:scalar-app-Euler} gives
$D^2Q_t^{[0]}f=Q_t^{[2]}D^2f$.

To extend the identities to bounded data, choose
$\chi_R\in C_c^\infty([0,\infty))$ with $\chi_R=1$ on $[0,R]$,
$\chi_R=0$ on $[2R,\infty)$, and
$|D^k\chi_R|\le C_kR^{-k}$, and put $f_R=\chi_Rf$.  The functions $f_R$
and their required derivatives are bounded uniformly in $R$.  For every
compact $K$ and time horizon $T$, Lemma~\ref{lem:scalar-app-local-moments}
implies
\[
 \sup_{x\in K}\Pp_x\left(\sup_{s\le T}X_s^{[m]}>R\right)
 \longrightarrow0,
 \qquad m=0,1,2.
\]
The identities for $f_R$ therefore converge locally uniformly in the
initial state to the corresponding identities for $f\in C_b^1$ or
$f\in C_b^2$.  Applying the fundamental theorem of calculus on each compact
interval, once for the first derivative and once more for the second,
closes differentiation under these locally uniform limits and retains the
right derivatives at zero.  Because $Q^{[1]}$ is Markov and $Q^{[2]}$ is
sub-Markov,
\begin{equation}\label{eq:scalar-app-contractions}
 \|DQ_t^{[0]}f\|_\infty\le\|Df\|_\infty,
 \qquad
 \|D^2Q_t^{[0]}f\|_\infty\le\|D^2f\|_\infty.
\end{equation}

At general rate $c=\lambda_i$, the three generators in
\eqref{eq:scalar-app-operators} are multiplied by $c$ and their semigroups
are obtained from the unit-rate semigroups by the time change $t\mapsto ct$.
Thus \eqref{eq:scalar-app-target} becomes exactly
\eqref{eq:finite-scalar-intertwinings}, and the Markov, sub-Markov, Feller,
and boundary assertions in Lemma~\ref{lem:finite-scalar-semigroups} follow
from Proposition~\ref{prop:scalar-app-C0}.
\end{proof}

\section{Proof of Proposition~\ref{prop:finite-trotter}}
\label{app:trotter}

We prove that the state--label construction represents the first two
derivatives of the diffusion semigroup on the closed orthant.
The separation of migration and independent coordinate diffusions has
classical precedents \cite[Section~2.3]{CoxFleischmannGreven1996}.
Once the fixed-label diffusion semigroups and the bounded killing potential
are constructed, the auxiliary expectation semigroup is an instance of the
finite-state random evolutions of Griego and Hersh
\cite{GriegoHersh1969,GriegoHersh1971}.
That abstract construction does not identify the auxiliary semigroup with
the Hessian of $P_t^\nu f$. The joint convergence and the passage to
initial-state derivatives below provide that identification, including
right derivatives and the initial trace. Ordinary convergence of the
state semigroup alone would not suffice.

\paragraph{Relation to known boundary regularity.}
Fix a finite $E$ and $\nu$. Write
\[
 \cL_\nu=\sum_i\bigl[z_i c_i(z_i)\partial_{ii}+(Qz)_i\partial_i\bigr],
 \qquad c_i(r)=\frac{\lambda_i A_\nu(r)}{2r},\quad
 c_i(0)=\frac{\lambda_i A_\nu'(0)}2>0.
\]
The quotient is smooth at zero and positive on compact height intervals.
Moreover, $(Qz)_i=\sum_{j\ne i}q_{ij}z_j\ge0$ on $z_i=0$.
Thus the local operator has the generalized Kimura form of
\cite[Assumption~3.1]{Pop2017}.
For a global application, flatten $A_\nu$ smoothly to a positive constant
beyond a large height $R$, keeping it unchanged below $R$, and replace
$(Qz)_i$ by $\sum_{j\ne i}q_{ij}[\psi_R(z_j)-\psi_R(z_i)]$, where
$\psi_R\ge0$ is smooth, bounded, and equals the identity below $R$.
These bounded modifications preserve the boundary sign and agree with the
original coefficients on the height box $[0,R]^E$.
The modified PDE solution is its diffusion expectation, by It\^o's formula
and uniqueness. Coupling up to exit from the box and compact containment
then give local-uniform convergence of the expectations as $R\to\infty$.
Apply Pop's Theorem~1.1 on a fixed smaller box using one fixed admissible
extension of its local coefficients. Its constants are then independent of
the large cutoff $R$, since all modified solutions satisfy the same PDE
there. Together with Theorem~1.5 and the supremum bound, this yields
positive-time regularity through every coordinate face.
For smooth compactly supported initial data, Theorems~1.2 and~1.4 give the
same conclusion through the initial time, in particular convergence of
the first two derivatives to those of the initial data.
This is a localization consequence of the cited results. Their constants
may depend on the fixed configuration dimension $|E|$, $Q$, and $\nu$;
they do not assert our mesh-uniform Hessian-index modulus.
The argument below additionally identifies the derivative semigroup and
handles the stated bounded $C^2$ class directly.

Throughout the construction and the convergence statement, fix the
finite-dimensional diffusion setting from Section~\ref{sec:solution-class}:
a finite set $E$, its
conservative symmetric generator $Q$, positive coordinate rates
$(\lambda_k)_{k\in E}$, and a regularization parameter $\nu\in(0,1]$.

\subsection{The split construction}

The full generator is the sum of deterministic migration and independent
coordinate-noise generators.  The Lie--Trotter approximation alternates these
two evolutions on each short interval.  We call it the \emph{split
approximation}.  No state is split into particles and no label branches.

First consider migration alone.  Starting from
$z=(z_k)_{k\in E}\in\R_+^E$, let
\begin{equation}\label{eq:migration-flow-ode}
 \dot m(s)=Qm(s),\qquad m(0)=z.
\end{equation}
Its solution is
\begin{equation}\label{eq:migration-flow-kernel}
 m(s)=e^{sQ}z,\qquad
 (e^{sQ}z)_k=\sum_{\ell\in E}p_s(k,\ell)z_\ell,
 \qquad p_s(k,\ell):=(e^{sQ})_{k\ell}.
\end{equation}
If $Y$ is the continuous-time chain with generator $Q$, then
\begin{equation}\label{eq:migration-random-walk-average}
 (e^{sQ}z)_k=\E_k[z_{Y_s}].
\end{equation}
Thus $e^{sQ}$ is a deterministic averaging map: it replaces the value at
$k$ by a weighted average of the initial coordinate values.  In particular,
\begin{equation}\label{eq:migration-small-time-average}
 (e^{sQ}z)_k
 =z_k+s\sum_{\ell\ne k}q_{k\ell}(z_\ell-z_k)+o(s).
\end{equation}
The random walk in \eqref{eq:migration-random-walk-average} represents the
kernel; it is not an additional state variable.  The map preserves
nonnegativity, and symmetry and conservativity of $Q$ imply that it preserves
$\sum_kz_k$.

The migration and coordinate-noise semigroups on state functions are
\[
 \mathsf M_sf(z)=f(e^{sQ}z),\qquad
 \mathsf N_s^\nu=\bigotimes_{k\in E}T_{s,k}^{\nu,[0]}.
\]
Equivalently, if independent scalar diffusions $Y^{[0],k}$ start from $z_k$
and have rate $\lambda_k$, then
\begin{equation}\label{eq:noise-semigroup-action}
 (\mathsf N_s^\nu f)(z)
 =\E\!\left[f\!\left((Y_s^{[0],k})_{k\in E}\right)\right].
\end{equation}
For a product function this reads
\begin{equation}\label{eq:noise-semigroup-product-action}
 \mathsf N_s^\nu\!\left(\prod_{k\in E}g_k\right)(z)
 =\prod_{k\in E}(T_{s,k}^{\nu,[0]}g_k)(z_k).
\end{equation}
Both operators act only on $z\in\R_+^E$.  For fixed terminal time $t$, put
$\delta=t/n$ and
\[
 S_{t,n}=(\mathsf M_\delta\mathsf N_\delta^\nu)^n.
\]
Operationally, one cycle first sends the current state to $e^{\delta Q}z$
and then runs the independent scalar coordinate diffusions for time $\delta$.
After $n$ cycles,
\begin{equation}\label{eq:alternating-state-meaning}
 S_{t,n}f(z)=\E_z[f(z^{(n)})].
\end{equation}
The state space in this definition is still only $\R_+^E$.

Labels enter only after differentiating.  Indeed,
\[
 \partial_i\mathsf M_sf(z)
 =\sum_{k\in E}(e^{sQ})_{ki}\partial_kf(e^{sQ}z).
\]
By symmetry, the sum is the expectation over a chain $I$ started at $i$:
\begin{equation}\label{eq:migration-one-label-explanation}
 \partial_i\mathsf M_sf(z)
 =\E_i[\partial_{I_s}f(e^{sQ}z)].
\end{equation}
Likewise,
\begin{equation}\label{eq:migration-two-label-explanation}
 \partial_{ij}\mathsf M_sf(z)
 =\E_{i,j}[\partial_{I_sJ_s}f(e^{sQ}z)],
\end{equation}
where $I$ and $J$ are independent $Q$-chains started at $i$ and $j$.
These are the elementary random-walk gradient and Hessian identities: a
label records the current coordinate of a transported derivative index.

We now define the one-cycle kernels used below.  Put
\[
 \mathsf E_0=\R_+^E,\qquad
 \mathsf E_1=\R_+^E\times E,\qquad
 \mathsf E_2=\R_+^E\times E^2\times[0,1].
\]
For $m=0$, $K_\delta^{[0]}=\mathsf M_\delta\mathsf N_\delta^\nu$ is the
state cycle just described.  For $m=1$, its migration substep sends the state
to $e^{\delta Q}X$ and moves $I$ from its current site according to
$p_\delta$; its noise substep fixes $I$ and evolves the state for time
$\delta$ according to \eqref{eq:finite-one-label-state} with $b$ omitted.
For $m=2$, the migration substep sends the state to $e^{\delta Q}X$, moves
$I$ and $J$ independently from their current sites according to $p_\delta$,
and leaves $R$ fixed.  During the noise substep the labels are fixed, the
state follows \eqref{eq:finite-two-label-state} with $b$ omitted, and
\[
 dR_s=\frac12R_s\1_{\{I=J\}}\lambda_I
 A_\nu''(X_I(s))\,ds.
\]
For $m=1,2$, $K_\delta^{[m]}\Phi$ is the expectation of $\Phi$ after this
complete migration--noise cycle.  Labels always move from their current
sites and are never reset.  Recording the augmented state after each cycle
and keeping it constant until the next grid time gives the right-continuous
path approximations in the proposition below.

\begin{proposition}[Technical convergence of the split approximants]
\label{prop:trotter-technical}
Fix $0<T<\infty$.  Let $Z^{[0]}=X$, $Z^{[1]}=(X,I)$, and
$Z^{[2]}=(X,I,J,R)$ denote the corresponding limiting processes, and write
\[
 P_s^{[m]}\Phi(y):=\E_y[\Phi(Z_s^{[m]})].
\]
Then the following assertions hold.

\begin{enumerate}[label=\textup{(\roman*)}]
\item For each fixed $t\in[0,T]$ and every $f\in C_b(\R_+^E)$,
\begin{equation}\label{eq:fixed-time-trotter-app}
 S_{t,n}f=(K_{t/n}^{[0]})^nf
 \longrightarrow P_t^\nu f
 \quad\text{locally uniformly on }\R_+^E
 \quad\text{as }n\to\infty.
\end{equation}
Thus the mesh in the fixed-time semigroup approximation is $t/n$.

\item For the path approximation on $[0,T]$, put $\delta_n=T/n$.  Let
$Z^{n,m}$ be the right-continuous step process obtained by applying
$K_{\delta_n}^{[m]}$ at the grid times $k\delta_n$ and keeping the recorded
value constant between consecutive grid times.  For every
$y\in\mathsf E_m$,
\begin{equation}\label{eq:path-trotter-app}
 Z^{n,m}\Longrightarrow Z^{[m]}
 \quad\text{in }D([0,T],\mathsf E_m)
 \text{ with the Skorokhod $J_1$ topology},
 \qquad m=0,1,2.
\end{equation}
The state coordinate of every limit is continuous, and the weight coordinate
in the two-label limit is continuous.  Only the finite-state label
coordinates may jump.

\item Each limiting process $Z^{[m]}$ is Feller.  In addition, for
$\Phi\in C_b(\mathsf E_m)$ the map
\[
 (s,y)\longmapsto P_s^{[m]}\Phi(y)
\]
is continuous for $s>0$.  Moreover, for every compact
$C\subset\mathsf E_m$,
\begin{equation}\label{eq:terminal-local-uniform-app}
 \sup_{y\in C}
 \left|
  \E_y[\Phi(Z_T^{n,m})]-P_T^{[m]}\Phi(y)
 \right|\longrightarrow0,
 \qquad m=0,1,2.
\end{equation}
Here $Z^{n,m}$ uses the path mesh $T/n$, as in part \textup{(ii)}.
\end{enumerate}
\end{proposition}

The proof occupies Subsections~\ref{sec:trotter-state-spaces}--
\ref{sec:trotter-feller}.  Compact containment and Aldous tightness give
relative compactness; local convergence of the one-step generators
identifies every limit; well-posedness of the three limiting martingale
problems gives convergence of the full sequences.  The argument is unchanged
for a finite symmetric matrix $Q$: in the periodic notation used below,
replace $\Delta_h/2$ by $Q$ and $h^{-1}$ by the coordinate rates
$\lambda_k$.  The compact-set contradiction at the end of
Subsection~\ref{sec:trotter-feller} proves
\eqref{eq:terminal-local-uniform-app}.  Taking $T=t$ in the $m=0$ statement
proves \eqref{eq:fixed-time-trotter-app}; this is why its mesh is $t/n$,
whereas a process constructed on the fixed path interval $[0,T]$ uses
$T/n$.

\subsection*{Passage from the split identities to Proposition~\ref{prop:finite-trotter}}

We now use the convergence proposition only to close differentiation under
the limit.  Fix $t>0$.  In this paragraph the split processes are constructed
on $[0,t]$, and therefore their substep length is $t/n$.  For
$f\in C_b^1(\R_+^E)$ define
\begin{align*}
 G_{t,n}^i(z)
 &:=\E_{z,i}\!
 \left[\partial_{I_t^{n,[1]}}f(X_t^{n,[1]})\right],
 &
 G_t^i(z)
 &:=\E_{z,i}^{[1]}\!
 \left[\partial_{I_t}f(X_t)\right].
\end{align*}
For $f\in C_b^2(\R_+^E)$ also define
\begin{align*}
 G_{t,n}^{ij}(z)
 &:=\E_{z,i,j,1}\!
 \left[R_t^{n,[2]}\partial_{I_t^{n,[2]}J_t^{n,[2]}}
 f(X_t^{n,[2]})\right],
 &
 G_t^{ij}(z)
 &:=\E_{z,i,j}^{[2]}\!
 \left[R_t\partial_{I_tJ_t}f(X_t)\right].
\end{align*}
The exact scalar intertwinings and the migration chain rules give, for every
$n$,
\begin{equation}\label{eq:split-derivatives-general-app}
 \partial_iS_{t,n}f=G_{t,n}^i,
 \qquad
 \partial_{ij}S_{t,n}f=G_{t,n}^{ij}.
\end{equation}
The terminal functions
\[
 (x,k)\longmapsto\partial_kf(x),
 \qquad
 (x,k,\ell,r)\longmapsto r\partial_{k\ell}f(x)
\]
are bounded and continuous on $\mathsf E_1$ and $\mathsf E_2$,
respectively.  Hence \eqref{eq:terminal-local-uniform-app}, with $T=t$,
gives
\begin{equation}\label{eq:G-local-uniform-app}
 G_{t,n}^i\longrightarrow G_t^i,
 \qquad
 G_{t,n}^{ij}\longrightarrow G_t^{ij}
 \quad\text{locally uniformly in }z.
\end{equation}

For $r\ge0$, the fundamental theorem of calculus and
\eqref{eq:split-derivatives-general-app} give
\begin{equation}\label{eq:FTC-first-app}
 S_{t,n}f(z+re_i)-S_{t,n}f(z)
 =\int_0^rG_{t,n}^i(z+se_i)\,ds.
\end{equation}
Use \eqref{eq:fixed-time-trotter-app} on the left and
\eqref{eq:G-local-uniform-app} on the compact line segment on the right to
obtain
\[
 P_t^\nu f(z+re_i)-P_t^\nu f(z)
 =\int_0^rG_t^i(z+se_i)\,ds.
\]
Thus $\partial_iP_t^\nu f=G_t^i$.  This is the right derivative when
$z_i=0$; using both signs of $r$ gives the ordinary derivative in the
interior.

For $f\in C_b^2(\R_+^E)$, apply the same argument to the first split
derivative:
\begin{equation}\label{eq:FTC-second-app}
 G_{t,n}^i(z+re_j)-G_{t,n}^i(z)
 =\int_0^rG_{t,n}^{ij}(z+se_j)\,ds.
\end{equation}
Passing to the limit in \eqref{eq:FTC-second-app} gives
\[
 G_t^i(z+re_j)-G_t^i(z)
 =\int_0^rG_t^{ij}(z+se_j)\,ds,
\]
and therefore $\partial_{ij}P_t^\nu f=G_t^{ij}$.  Again this is a right
derivative on a coordinate face and the ordinary mixed derivative in the
interior.  Continuity of $G_t^i$ and $G_t^{ij}$ follows from the explicit
$C_b$-continuity assertion in Proposition~\ref{prop:trotter-technical}\textup{(iii)}.
We have proved
\eqref{eq:finite-one-label-formula}--
\eqref{eq:finite-two-label-formula}, including their boundary statements,
and hence Proposition~\ref{prop:finite-trotter}.

The identities also give the initial derivative trace for the bounded
classes used here. As $t\downarrow0$, the state converges to its initial
value in probability, locally uniformly in that value, the probability
of a label jump tends to zero, and $R_t\to1$ uniformly since its
logarithmic rate is bounded for fixed $E,\nu$.
Continuity of $Df,D^2f$ on compact sets and their global boundedness
therefore imply
\[
 \partial_iP_t^\nu f\longrightarrow\partial_i f,\qquad
 \partial_{ij}P_t^\nu f\longrightarrow\partial_{ij}f
 \quad\text{locally uniformly on }\R_+^E.
\]
These statements include all coordinate faces. For smooth data they agree
with the Kimura initial-time regularity cited above; the representation
supplies them for the full bounded $C^1$ and $C^2$ test classes.

We now give the detailed periodic-lattice proof of
Proposition~\ref{prop:trotter-technical}.  Throughout the remainder of this
appendix $h>0$, $\nu\in(0,1]$, and $N=h^{-1}$ are fixed.  Constants may depend on
$h,\nu,N$ and the time horizon $T$, but not on the splitting mesh.

\subsection{State spaces, subgenerators, and one-step kernels}
\label{sec:trotter-state-spaces}

Let $\Lambda=\{0,\ldots,N-1\}$.  Here and in Appendix~\ref{app:hessian-modulus},
\begin{equation}\label{eq:lattice-heat-semigroup}
 H_t^h:=e^{t\Delta_h/2},\qquad
 (H_t^hz)_i=\sum_{k\in\Lambda}H_t^h(i,k)z_k,
\end{equation}
where $H_t^h(i,k)$ is the transition probability of the periodic
continuous-time lattice walk generated by $\Delta_h/2$.  Set
\[
 \mathsf E_0=\R_+^N,
 \qquad
 \mathsf E_1=\R_+^N\times\Lambda,
 \qquad
 \mathsf E_2=\R_+^N\times\Lambda^2\times[0,1].
\]
When a function has one or two label arguments, the superscripts in
$\Delta_h^{(i)}$ and $\Delta_h^{(j)}$ mean that the periodic discrete
Laplacian acts on the indicated label while every other argument is held
fixed.  For example,
\[
 \Delta_h^{(i)}G(x,i,j,r)
 =h^{-2}\bigl[G(x,i+1,j,r)-2G(x,i,j,r)+G(x,i-1,j,r)\bigr],
\]
with label indices interpreted modulo $N$.
The last coordinate in $\mathsf E_2$ is the Markovized Feynman--Kac weight.
For a fixed horizon $T$, the limiting martingale problems are posed on
\[
 \mathcal X_0=C([0,T],\R_+^N),
\]
\[
 \mathcal X_1=C([0,T],\R_+^N)\times D([0,T],\Lambda),
\]
and
\[
 \mathcal X_2=C([0,T],\R_+^N)\times D([0,T],\Lambda^2)
 \times C([0,T],[0,1]).
\]
The split chains live initially in $D([0,T],\mathsf E_m)$; the vanishing-jump
estimates below force every subsequential limit into $\mathcal X_m$.  On a
smooth function $F$, the noise and migration operators act as follows.

For $m=0$,
\[
 \mathcal A_N^{[0]}F(x)
 =\frac1{2h}\sum_k A_\nu(x_k)\partial_{kk}F(x),
 \qquad
 \mathcal A_M^{[0]}F(x)
 =\frac12\sum_k(\Delta_hx)_k\partial_kF(x).
\]
For $m=1$,
\begin{align}
 \mathcal A_N^{[1]}F(x,i)
 &=\frac{1}{2h}\sum_k A_\nu(x_k)\partial_{kk}F(x,i)
   +\frac{A_\nu'(x_i)}{2h}\partial_{x_i}F(x,i),\label{eq:AN1-app}\\
 \mathcal A_M^{[1]}F(x,i)
 &=\frac12\sum_k(\Delta_hx)_k\partial_kF(x,i)
   +\frac12\Delta_h^{(i)}F(x,i).\label{eq:AM1-app}
\end{align}
\begin{samepage}
For $m=2$, writing the weight coordinate as $r$,
\begin{align}
 \mathcal A_N^{[2]}F(x,i,j,r)
 &=\frac{1}{2h}\sum_k A_\nu(x_k)\partial_{kk}F
   +\frac{A_\nu'(x_i)}{2h}\partial_{x_i}F
   +\frac{A_\nu'(x_j)}{2h}\partial_{x_j}F\notag\\
 &\quad+\1_{\{i=j\}}\frac{A_\nu''(x_i)}{2h}\,r\partial_rF,\label{eq:AN2-app}\\
 \mathcal A_M^{[2]}F(x,i,j,r)
 &=\frac12\sum_k(\Delta_hx)_k\partial_kF
   +\frac12(\Delta_h^{(i)}+\Delta_h^{(j)})F.\label{eq:AM2-app}
\end{align}
If $i=j$, the two displayed $A_\nu'/2h$ drifts add, as required. Since $A_\nu''\le0$, the weight remains in $[0,1]$.
\end{samepage}

Let $\mathbf N_t^{[m]}$ and $\mathbf M_t^{[m]}$ be the Feller semigroups generated by $\mathcal A_N^{[m]}$ and $\mathcal A_M^{[m]}$, respectively. For the noise semigroup the labels are fixed. The state solves the diagonal SDE corresponding to \eqref{eq:AN1-app} or \eqref{eq:AN2-app}; in the two-label case the weight solves the linear ODE in \eqref{eq:AN2-app}. For the migration semigroup the state is sent to $H_t^hx$, the labels evolve as independent continuous-time random walks with generator $\Delta_h/2$, and the weight is unchanged.

For a splitting step $\delta>0$, put
\[
 K_\delta^{[m]}=\mathbf M_\delta^{[m]}\mathbf N_\delta^{[m]}.
\]
At the grid times $k\delta$ let $Z_k^{n,m}$ be the Markov chain with transition kernel $K_\delta^{[m]}$, where $\delta=T/n$. We embed it as the right-continuous step process
\[
 Z_t^{n,m}=Z_{\lfloor t/\delta\rfloor}^{n,m},\qquad 0\le t\le T.
\]
For $m=2$ the weight may equivalently be linearly interpolated between grid times; the two embeddings have the same limits because the maximal one-step weight increment tends to zero.

The exact scalar derivative intertwinings and the migration chain rules imply, at the grid time $T=n\delta$,
\begin{align}
 \partial_i S_{T,n}f(x)
 &=\E_{x,i}\bigl[\partial_{I_T}f(X_T^{n,1})\bigr],\label{eq:split-one-exact-app}\\
 \partial_{ij}S_{T,n}f(x)
 &=\E_{x,i,j,1}\bigl[R_T^{n,2}\partial_{I_TJ_T}f(X_T^{n,2})\bigr].\label{eq:split-two-exact-app}
\end{align}
The purpose of the appendix is to identify the limits of the processes on the right.

\subsection{Uniform moment bounds and compact containment}

Write
\[
 \Sigma(x)=\sum_{k=0}^{N-1}x_k,
 \qquad
 V_p(x)=(1+\Sigma(x))^p,
 \qquad p\ge2.
\]
The migration semigroup preserves $\Sigma$. During a noise substep the number of derivative labels at a coordinate is at most two. Since $A_\nu'$ is bounded for fixed $\nu$ and
\[
 A_\nu(r)\le A_\nu' (0)r,
\]
It\^o's formula gives, for $m=0,1,2$,
\begin{equation}\label{eq:V-drift-app}
 \mathcal A_N^{[m]}V_p(x)\le C_pV_p(x).
\end{equation}
The label and weight coordinates do not alter this estimate. Dynkin's formula and the fact that migration preserves $V_p$ therefore yield
\begin{equation}\label{eq:one-step-V-app}
 K_\delta^{[m]}V_p\le e^{C_p\delta}V_p.
\end{equation}
Let
\[
 \tau_R^n=\inf\{k\delta:\Sigma(X_k^{n,m})\ge R\}.
\]
The discrete optional-stopping argument applied to $e^{-C_pk\delta}V_p(X_k^{n,m})$ gives
\begin{equation}\label{eq:compact-containment-app}
 \sup_n\Pp_x\left(\sup_{t\le T}\Sigma(X_t^{n,m})\ge R\right)
 \le \frac{e^{C_pT}V_p(x)}{(1+R)^p}.
\end{equation}
The bound is uniform when $x$ ranges over a compact subset of $\R_+^N$. This is compact containment for the state coordinate. The label spaces are finite and the weight lies in $[0,1]$.

We also need increment estimates. Stop the chain at $\tau_R^n$. For one complete split step, the SDE estimates for the noise part, the boundedness of $\Delta_h$ for fixed $h$, and BDG give
\begin{align}
 \left|\E[\Delta X_k^n\mid\mathcal F_k]\right|&\le C_R\delta,\label{eq:inc-mean-app}\\
 \E[|\Delta X_k^n|^2\mid\mathcal F_k]&\le C_R\delta,\label{eq:inc-second-app}\\
 \E[|\Delta X_k^n|^4\mid\mathcal F_k]&\le C_R\delta^2,\label{eq:inc-fourth-app}
\end{align}
where $\Delta X_k^n=X_{k+1}^{n,m}-X_k^{n,m}$ and the estimates are understood before $\tau_R^n$. To check these bounds, suppose the grid step starts with mass below $R$.
Migration preserves the mass and displaces the state by at most
$C_h\delta\|X_k^{n,m}\|$. During the subsequent noise substep write
$Y(u)$ for its state and $V=\int_0^\delta h^{-1}\sum_j A_\nu(Y_j(u))\,du$
for the sum of its brackets. Applying \eqref{eq:V-drift-app} with $p=2$
at each $u\le\delta$ gives
$\E[(1+\Sigma(Y(u)))^2\mid\mathcal F_k]\le C_{R,T}$.
Linear growth and Cauchy--Schwarz in time now yield
\[
 \E[V\mid\mathcal F_k]\le C_R\delta,\qquad
 \E[V^2\mid\mathcal F_k]\le C_R\delta^2 .
\]
Conditional BDG gives the second and fourth moments of the noise
martingale increment. Its conditional mean is zero, and the label drift
is bounded by $C_{h,\nu}\delta$. This proves
\eqref{eq:inc-mean-app}--\eqref{eq:inc-fourth-app} for the whole
increment, including the step that first reaches the exit level.
Define the stopped step process
\[
 \overline X_t^{n,m}:=X_{t\wedge\tau_R^n}^{n,m}.
\]
Its one-step increment is
\[
 \overline\Delta X_k^n
 =\1_{\{k\delta<\tau_R^n\}}\Delta X_k^n.
\]
Write
\[
 \overline\Delta X_k^n=A_k^n+\xi_k^n,
 \qquad
 A_k^n:=\E[\overline\Delta X_k^n\mid\mathcal F_k],
 \qquad
 \E[\xi_k^n\mid\mathcal F_k]=0.
\]
Equations \eqref{eq:inc-mean-app}--\eqref{eq:inc-second-app} imply
\[
 |A_k^n|\le C_R\delta,
 \qquad
 \E[|\xi_k^n|^2\mid\mathcal F_k]\le C_R\delta.
\]
\begin{samepage}
Let $\sigma_n$ be a stopping time taking values in the splitting grid and let $\theta_n\downarrow0$. Put $\ell_n=\lceil\theta_n/\delta\rceil$, so that $\ell_n\delta\le\theta_n+\delta$. Orthogonality of the martingale differences and Cauchy--Schwarz for the predictable part give, on every fixed time horizon,
\begin{align}
 &\E\left|
 \overline X_{\sigma_n+\ell_n\delta}^{n,m}
 -\overline X_{\sigma_n}^{n,m}
 \right|^2\notag\\
 &\quad\le
 2\E\left|\sum_{k=\sigma_n/\delta}^{\sigma_n/\delta+\ell_n-1}A_k^n\right|^2
 +2\E\left|\sum_{k=\sigma_n/\delta}^{\sigma_n/\delta+\ell_n-1}\xi_k^n\right|^2\notag\\
 &\quad\le C_R\bigl((\ell_n\delta)^2+\ell_n\delta\bigr)
 \le C_{R,T}(\theta_n+\delta).
 \label{eq:Aldous-state-app}
\end{align}
\end{samepage}
For the natural step filtration one may round a stopping time up to the
next grid time. The discrepancy in the state is at most one grid jump.
By \eqref{eq:inc-fourth-app}, including the first exit increment,
\[
 \Pp\!\left(\max_{k<T/\delta}|\overline\Delta X_k^n|>\varepsilon\right)
 \le C_{R,T}\delta/\varepsilon^4 .
\]
Thus \eqref{eq:Aldous-state-app} gives Aldous tightness for the stopped
state, and its largest jump tends to zero in probability. Compact
containment \eqref{eq:compact-containment-app} then gives tightness of
the original state and continuity of every subsequential state limit.
During one migration step a label changes with probability at most $C_h\delta$. The usual finite-state-chain estimate therefore gives Aldous tightness of the label coordinates. Finally, for fixed $\nu$,
\[
 \left|\frac{A_\nu''(x_i)}{2h}\right|\le C_{h,\nu},
\]
so the weight increment over one noise step is at most $C_{h,\nu}\delta$. The weight processes are tight and every limit is continuous. Combining this with \eqref{eq:compact-containment-app} proves tightness on the product Skorokhod spaces.

\subsection{Uniform local generator convergence}

Choose smooth cutoffs $\chi_R\in C_c^\infty(\R^N)$, $R\in\N$, with
$\chi_R=1$ on the Euclidean ball of radius $R$ and $\chi_R=0$ outside the
ball of radius $R+1$.  Also choose
$\vartheta_R\in C_c^\infty([0,\infty))$ with
\[
 \vartheta_R=1\ \hbox{ on }[0,R],\qquad
 \vartheta_R=0\ \hbox{ on }[R+1,\infty).
\]
Let $\widehat\vartheta_R\in C_c^\infty(\R^N)$ be a smooth extension whose
restriction to $\R_+^N$ equals $\vartheta_R(\Sigma(x))$.
Choose a countable algebra $\mathcal C_3\subset C_c^3(\R^N)$ with rational
coefficients which is dense on every compact set in the $C^3$ topology,
separates points, and contains
\[
 \chi_Rx_k,\qquad \chi_Rx_kx_\ell,
 \qquad \widehat\vartheta_R,
 \qquad R\in\N,\quad 1\le k,\ell\le N.
\]
Restrict these functions to $\R_+^N$. Let $\mathcal D_0$ be the rational linear span of $\mathcal C_3\cup\{1\}$. Let $\mathcal D_1$ be the rational linear span of functions $f(x)\mathbf1_{\{i=\ell\}}$, with $f\in\mathcal C_3\cup\{1\}$ and $\ell\in\Lambda$. Let $\mathcal D_2$ be the rational linear span of
\[
 f(x)\mathbf1_{\{i=\ell_1,j=\ell_2\}}p(r),
\]
where $f\in\mathcal C_3\cup\{1\}$, $\ell_1,\ell_2\in\Lambda$, and $p$
belongs to a fixed countable polynomial algebra with rational coefficients
containing $1,r,r^2$.  Each $\mathcal D_m$ is countable, contains the
constants and the localized coordinate and quadratic-coordinate tests needed
below, separates points of $\mathsf E_m$, and is convergence determining.
Because $\mathcal C_3$ is an algebra, for every $F\in\mathcal D_m$ it also
contains the continuously localized test
\begin{equation}\label{eq:continuous-cutoff-test-app}
 F_R(z):=\vartheta_R(\Sigma(x))F(z),\qquad R\in\N.
\end{equation}
Since the state functions are compactly supported and the label and weight
spaces are finite or compact,
$\mathcal G_{h,\nu}^{[m]}F\in C_b(\mathsf E_m)$ for every
$F\in\mathcal D_m$.

For $F\in\mathcal D_m$, Dynkin's formula for a noise substep gives, uniformly when the initial point ranges over a compact set $K\subset\mathsf E_m$,
\begin{equation}\label{eq:noise-gen-app}
 \sup_{z\in K}
 \left|
 \frac{\mathbf N_\delta^{[m]}F(z)-F(z)}{\delta}
 -\mathcal A_N^{[m]}F(z)
 \right|\longrightarrow0.
\end{equation}
Indeed, the substep SDE remains in a slightly larger compact set with probability tending to one uniformly over $K$, and $\mathcal A_N^{[m]}F$ is continuous there. The same argument applies when coordinate $k$ starts at zero. Its diffusion coefficient vanishes, and
its drift during the noise substep is $n_k A_\nu'(0)/(2h)$, where
$n_k$ is the number of labels at $k$. When both labels occupy $k$, this
drift is $A_\nu'(0)/h$ as in \eqref{eq:AN2-app}.

For the migration substep, the deterministic flow and the finite-state label chain give
\begin{equation}\label{eq:migration-gen-app}
 \sup_{z\in K}
 \left|
 \frac{\mathbf M_\delta^{[m]}F(z)-F(z)}{\delta}
 -\mathcal A_M^{[m]}F(z)
 \right|\longrightarrow0.
\end{equation}
Since $\mathbf M_\delta^{[m]}G\to G$ locally uniformly for every continuous $G$, \eqref{eq:noise-gen-app}--\eqref{eq:migration-gen-app} imply
\begin{equation}\label{eq:product-gen-app}
 \sup_{z\in K}
 \left|
 \frac{K_\delta^{[m]}F(z)-F(z)}{\delta}
 -\mathcal G_{h,\nu}^{[m]}F(z)
 \right|\longrightarrow0,
\end{equation}
where
\[
 \mathcal G_{h,\nu}^{[m]}=\mathcal A_N^{[m]}+\mathcal A_M^{[m]}.
\]
For $m=2$ this is the Markovized generator with the term
\[
 \1_{\{i=j\}}\frac{A_\nu''(x_i)}{2h}\,r\partial_rF.
\]
Thus the Feynman--Kac weight is part of the ordinary Markov state and no separate continuity argument for the time integral is required.

\subsection{Identification of subsequential limits}

First identify the label coordinates without using the limiting martingale
problem.  During each migration substep their grid transition is exactly the
time-$\delta$ transition of the autonomous finite-state chain with generator
$\Delta_h/2$ (one independent copy for each label).  Couple the split labels
to the grid skeleton of this exact chain.  Its right-continuous grid
interpolation converges in Skorokhod topology to the chain itself.  Hence every
subsequential label limit already has the autonomous chain law and, in
particular, has no jump at any prescribed deterministic time.

For $F\in\mathcal D_m$, define the exact one-step generator
\[
 A_n^{[m]}F:=\frac{K_\delta^{[m]}F-F}{\delta}
\]
and, at grid times $k\delta$,
\begin{equation}\label{eq:exact-discrete-martingale}
 \widetilde M_F^n(k\delta)
 :=F(Z_{k\delta}^{n,m})-F(Z_0^{n,m})
 -\sum_{j=0}^{k-1}\delta\,A_n^{[m]}F(Z_{j\delta}^{n,m}).
\end{equation}
This is an exact discrete-time martingale. For deterministic
$0\le t_1<\cdots<t_q\le s<t\le T$, let $\Phi$ be a bounded continuous
function of the states at $t_1,\ldots,t_q$. Evaluate the step processes
at the preceding grid points. Then
\begin{equation}\label{eq:cutoff-martingale-identity-app}
 \E\!\left[\Phi(Z_{t_1}^{n,m},\ldots,Z_{t_q}^{n,m})
 \bigl(\widetilde M_F^n(t)-\widetilde M_F^n(s)\bigr)\right]=0 .
\end{equation}
We pass directly to the limit in the discrete martingale identities.
For $F\in\mathcal D_m$ both subgenerators applied to $F$ are bounded.
Dynkin's formula and contraction of the two Markov operators give
\[
 \|A_n^{[m]}F\|_\infty
 \le\|\mathcal A_N^{[m]}F\|_\infty+\|\mathcal A_M^{[m]}F\|_\infty .
\]
On a compact mass region \eqref{eq:product-gen-app} therefore lets us
replace the grid sum in \eqref{eq:exact-discrete-martingale} by the time
integral of $\mathcal G_{h,\nu}^{[m]}F$ along the embedded chain, with
an error tending uniformly to zero. Rounding the endpoints costs
$O(\delta)$. Off this region the error is bounded on $[0,T]$, and its
expected contribution tends to zero as the mass cutoff increases by
\eqref{eq:compact-containment-app}. Along a convergent subsequence the
time integral of the bounded continuous generator passes to the limit,
since Skorokhod convergence gives convergence at almost every time.
The cylinder evaluations also pass at the prescribed times, where the
limiting labels almost surely do not jump. The limit thus satisfies
the martingale identity for $F$ against every bounded continuous past
cylinder. A monotone-class argument gives the martingale problem on
the path class $\mathcal X_m$.
For $m=0$, well-posedness is Lemma~\ref{lem:finite-regularized} with
$E=\Lambda_h$, $Q=\Delta_h/2$, and $\lambda_k=h^{-1}$.  More explicitly,
the vanishing-jump estimate in Subsection~B.3 makes every $m=0$ state limit
continuous, while the localized coordinate and quadratic-coordinate tests in
$\mathcal D_0$ reconstruct the drift and diagonal brackets of
Lemma~\ref{lem:finite-regularized}; its SDE uniqueness therefore identifies
the law on this countable domain.  For $m=1,2$,
use the extension $x\mapsto x^+$ from
Lemma~\ref{lem:finite-regularized} in all state coefficients.
For every fixed label configuration, the continuous-state equation on $\R^N$ is
\begin{equation}\label{eq:conditional-label-sde-app}
 dX_k(t)=\left[\frac12{(\Delta_h(X(t)^+))_k}
 +\frac{n_k(t)}{2h}A_\nu'(X_k(t)^+)\right]dt
 +h^{-1/2}\sqrt{A_\nu(X_k(t)^+)}\,dB_k(t),
\end{equation}
where $n_k(t)\in\{0,1,2\}$. The drift is globally Lipschitz with linear growth, because $A_\nu''$ is bounded for fixed $\nu$, and the diagonal diffusion satisfies
\[
 \left|h^{-1/2}\sqrt{A_\nu(x^+)}-h^{-1/2}\sqrt{A_\nu(y^+)}\right|^2
 \le h^{-1}A_\nu'(0)|x-y|.
\]
Weak existence and the coordinatewise Yamada--Watanabe argument therefore
give a unique strong solution for every deterministic c\`adl\`ag label path.
The autonomous label paths are chosen independently of the Brownian
motions. Hence enlarging the initial sigma-field by their complete paths
preserves the Brownian property. The same strong construction consequently
allows two occupation-number paths to be driven by a common Brownian
family, conditionally on all labels. This is the conditional construction
used in the synchronous comparison in Appendix~\ref{app:hessian-modulus}.
At $x_k=0$ both the migration drift and the added label drift in coordinate $k$ are nonnegative. Lemma~\ref{lem:finite-regularized} thus gives a nonnegative solution between successive label jumps.

The label generator is finite-state, bounded, autonomous, and independent of
the continuous state. We give a direct construction rather than appealing to
a switching-diffusion theorem. Construct the one or two independent label
chains first. Their jump times are locally finite almost surely. Between
consecutive label jump times the occupation numbers $n_k(t)$ are constant,
and the state equation is the finite-dimensional SDE
\eqref{eq:conditional-label-sde-app} with fixed coefficients. Weak existence
and the coordinatewise Yamada--Watanabe argument give a unique strong solution
on each such interval. Concatenating these solutions at the label jump times
gives a measurable strong solution of the switching SDE. The same synchronous
estimate as in the proof of Lemma~\ref{lem:finite-regularized}, now with the globally
Lipschitz derivative-label drift, gives continuous dependence on the initial
state. Thus the constructed state--label process is strong Markov and Feller.
The conditional construction also applies to each marginal in the
synchronous comparison of Appendix~\ref{app:hessian-modulus}. There the
first label is independent of a pair of alternative labels coupled to
move together after meeting. Given all label paths, the two state equations
are constructed with the same Brownian motions. Each marginal retains
its required two-independent-label law; the state processes themselves
need not coincide after the alternative labels meet.

Conversely, let a law on $\mathcal X_m$ solve the martingale problem on
$\mathcal D_m$. The continuity estimate above puts every possible
split limit in this class. Label tests identify the autonomous chain's
jump compensators relative to the full filtration.
Using the localized functions $\chi_Rx_k$ and
$\chi_Rx_kx_\ell$ and then letting $R\uparrow\infty$, we obtain
\begin{equation}\label{eq:MP-state-decomposition}
 X_k(t)=X_k(0)+\int_0^t\left[\frac12(\Delta_hX(s))_k+
 \frac{n_k(s)}{2h}A_\nu'(X_k(s)^+)\right]ds+M_k(t),
\end{equation}
where the $M_k$ are continuous local martingales because $X$ is continuous
on $\mathcal X_m$. The quadratic-coordinate tests identify their predictable
covariations. For continuous local martingales these equal their quadratic
covariations, so
\begin{equation}\label{eq:MP-state-bracket}
 [M_k,M_\ell]_t=\mathbf1_{\{k=\ell\}}\int_0^t h^{-1}A_\nu(X_k(s)^+)\,ds.
\end{equation}
In particular these martingales have zero covariation with the purely
discontinuous compensated label martingales.
On an extension carrying independent
Brownian motions $(\widetilde B_k)$, define
\[
 B_k(t)=\int_0^t\1_{\{A_\nu(X_k(s)^+)>0\}}
       \sqrt{\frac{h}{A_\nu(X_k(s)^+)}}\,dM_k(s)
 +\int_0^t\1_{\{A_\nu(X_k(s)^+)=0\}}\,d\widetilde B_k(s).
\]
The vector $B$ has bracket matrix $tI$ and is Brownian relative to the enlarged joint filtration by L\'evy's characterization.  To see that the drivers have the required joint law, write $L$ for the
label vector and $Q_L$ for its generator. For bounded $g$ and $s<t$,
$(e^{(t-u)Q_L}g)(L_u)$, $s\le u\le t$, is a martingale with purely
discontinuous martingale part. Its covariation with the continuous martingale
$\exp\{i\theta\cdot(B_u-B_s)+|\theta|^2(u-s)/2\}$ is zero. The product formula therefore gives
\[
 \E[e^{i\theta\cdot(B_t-B_s)}g(L_t)\mid\mathcal F_s]
 =e^{-|\theta|^2(t-s)/2}(e^{(t-s)Q_L}g)(L_s).
\]
The exponential has bounded modulus on this interval.
Iterating the identity identifies the joint finite-dimensional laws
of the Brownian increments and the autonomous labels as the product
laws for deterministic initial labels. Between successive label jumps
the state is the pathwise-unique solution driven by this Brownian vector.
Concatenation therefore determines its joint law with the labels.
For $m=2$, apply the tests $r$ and $r^2$. They show that
\[
 N_t:=R_t-R_0-\frac1{2h}\int_0^t\mathbf1_{\{I_s=J_s\}}
 A_\nu''(X_{I_s}(s))R_s\,ds
\]
is a local martingale, while comparison with the $r^2$ martingale relation gives $[N]_t=0$. Therefore $N\equiv0$ and
\begin{equation}\label{eq:weight-functional-app}
 R_t=r_0\exp\left\{\frac{1}{2h}\int_0^t
 \mathbf1_{\{I_s=J_s\}}A_\nu''(X_{I_s}(s))\,ds\right\}.
\end{equation}
Thus the weight is continuous and uniquely determined by the state and
labels, which proves well-posedness of the full state--label--weight
martingale problem with state space $\mathsf E_2$ (and laws supported on
$\mathcal X_2$).

Every subsequential limit satisfies the martingale problem on $\mathcal X_m$,
where its law has just been identified. Tightness thus gives convergence
of the full sequence to the corresponding original, one-label, or
two-label process.
\subsection{Feller continuity and local uniformity in the initial state}
\label{sec:trotter-feller}

We finally record the continuity asserted in
Proposition~\ref{prop:finite-trotter}.  Couple two extended processes with
the same Brownian motions and the same label paths.  The coordinatewise
Yamada--Watanabe estimate, now including the globally Lipschitz
derivative-label drift, yields
\begin{equation}\label{eq:extended-initial-cont-app}
 \E\sum_k|X_k^x(t)-X_k^y(t)|
 \le C_{h,\nu,T}\sum_k|x_k-y_k|.
\end{equation}
Since $A_\nu'''$ is bounded for fixed $\nu$, the coefficient in the weight
ODE is globally Lipschitz in the state.  Couple the finite-rate label chains
by the same jump clocks.  Then \eqref{eq:extended-initial-cont-app}, integrated
in time in the weight coefficient and combined with
\eqref{eq:weight-functional-app}, shows that
$Z_{t_n}^{y_n}\to Z_t^y$ in probability whenever $t_n\to t\ge0$ and
$y_n\to y$; here we also use continuity of the state and weight paths and
the fact that a finite-state chain has no jump at a prescribed time almost
surely.  It follows that
$(t,y)\mapsto P_t^{[m]}\Phi(y)$ is continuous for every
$\Phi\in C_b(\mathsf E_m)$.

For completeness, these transition operators have the full $C_0$-Feller
property.  If $\Sigma_t=\sum_kX_k(t)$, migration cancels in $\Sigma$, the total
derivative-label drift is nonnegative and bounded for fixed $h,\nu$, and
the noise bracket is bounded by a constant times $\Sigma_t$.  Consequently,
for every fixed $T$,
\[
 \sup_{t\le T}\E_y|\Sigma_t-\Sigma_0|^2
 \le C_{h,\nu,T}(1+\Sigma_0).
\]
As in the migration mass estimate following Lemma~\ref{lem:finite-regularized}, Chebyshev's inequality shows
that a process started with $\Sigma_0\to\infty$ cannot enter a fixed compact set
at a fixed time with nonvanishing probability.  Since the label and weight
coordinates are compact, $P_t^{[m]}$ therefore preserves
$C_0(\mathsf E_m)$.  The stochastic continuity just proved, locally uniform
on compact sets of initial states, gives strong continuity at zero.  Thus
the limiting semigroups are $C_0$-Feller.  The path-space convergence used
above comes from the martingale-problem argument, not from this fixed-time
estimate.

Let $C\subset\mathsf E_m$ be compact and let $G$ be bounded and continuous. If convergence of the split terminal expectations to the limiting expectation were not uniform on $C$, there would be $z_n\in C$ with $z_n\to z$ along a subsequence and a fixed positive discrepancy. The compact-containment and Aldous estimates above are uniform on $C$, so a further subsequence of the split processes started from $z_n$ converges. The local generator argument identifies its limit with the unique process started from $z$. Hence the split expectations converge to $P_T^{[m]}G(z)$. Feller continuity also gives $P_T^{[m]}G(z_n)\to P_T^{[m]}G(z)$, a contradiction. Thus convergence is locally uniform in deterministic initial states.

This proves Proposition~\ref{prop:trotter-technical}.

\section{Global comparison of nearby Hessian entries}
\label{app:hessian-modulus}

This appendix proves Proposition~\ref{prop:collision}. Throughout, $\nu$ is
fixed, $a=A_\nu$, $M_j=\|a^{(j)}\|_\infty$ for $j=1,2,3$, and
$Q_h=\Delta_h/2$. We use $a'\ge0$ and $a''\le0$ as well as these finite
derivative bounds. The argument treats the full nonlinear coefficient $a$.
The constants may depend on $\nu,T,\varphi$, but not on the lattice mesh,
the initial labels, or the nonnegative initial configuration.

\subsection{One-dimensional walk estimates}

Let $p_s^h(k,\ell)$ be the transition probability kernel of $Q_h$ on
$\Lambda_h$. Two copies $J^{(0)},J^{(1)}$ are run independently until
their meeting time $\sigma_h$ and together afterward. Write
$d=d_\T(\xi_i,\xi_j)$ for their initial physical separation.

\begin{lemma}[Heat kernel, meeting time, and distance]
\label{lem:label-coupling}
Uniformly in $h=N^{-1}$, $N\ge2$, and all starting sites, for $s>0$,
\begin{equation}\label{eq:coupling-time-new}
 p_s^h(k,\ell)\le Ch(1+s^{-1/2}),\qquad
 \Pp(\sigma_h>s)\le\min\{1,Cd/\sqrt s\}.
\end{equation}
Moreover,
\begin{equation}\label{eq:label-distance-contract}
 \E\,d_\T(\xi_{J_s^{(0)}},\xi_{J_s^{(1)}})\le d.
\end{equation}
\end{lemma}

\begin{proof}
The Fourier eigenvalues of $Q_h$ are
$-2h^{-2}\sin^2(\pi m/N)$, $0\le m<N$. Hence
\[
 p_s^h(k,\ell)
 \le h\sum_{m=0}^{N-1}
       e^{-2sh^{-2}\sin^2(\pi m/N)}
 \le Ch\left(1+\sum_{m\ge1}e^{-csm^2}\right)
 \le Ch(1+s^{-1/2}).
\]
For the meeting estimate, lift the independent walks to $h\Z$ and orient
their initial difference as $rh=d$, with $1\le r\le N/2$ when $d>0$.
The physical lifted difference is a symmetric nearest-neighbor walk.
Its first hitting time of $\{0,1\}$ is no later than its first hitting time of zero on the
line, and it equals the torus meeting time up to that first hit.
For the integer-valued difference walk, the reflection principle writes
the probability of avoiding zero as a sum of $2r$ free transition
probabilities. The free kernel has supremum at most
$C\min\{1,h/\sqrt s\}$, by its Fourier integral. Thus the survival
probability is at most $Cd/\sqrt s$; combining with the bound one gives
\eqref{eq:coupling-time-new}. If $d=0$, couple identically from time zero.

Finally, the distance to zero of the difference walk on the cycle, absorbed
at zero, is harmonic except at zero and the furthest vertex or vertices.
At those furthest vertices its generator is nonpositive. The distance is
therefore a bounded nonnegative supermartingale, which proves
\eqref{eq:label-distance-contract}. This argument includes even and odd
$N$, as well as $N=2$.
\end{proof}

\subsection{Synchronous states conditional on the label paths}

Take an autonomous first label $I$, started at $i$, independent of the
coupled pair $(J^{(0)},J^{(1)})$ started at $(i,j)$. Construct independent
Brownian motions $(B_k)$, independent of all label paths. For $r=0,1$, let
$X^{(r)}$, started at the same $z\in\R_+^{\Lambda_h}$, solve
\begin{equation}\label{eq:synchronous-label-states}
 dX_k^{(r)}(s)=\left[(Q_hX^{(r)}(s))_k+
 \frac{n_k^{(r)}(s)}{2h}a'(X_k^{(r)}(s))\right]\dd s
 +h^{-1/2}\sqrt{a(X_k^{(r)}(s))}\,dB_k(s),
\end{equation}
where
\[
 n_k^{(r)}(s)=\1_{\{I_s=k\}}+\1_{\{J_s^{(r)}=k\}}.
\]
For each $r$, its marginal is precisely the two-label state process in
\eqref{eq:K-two-label}. The conditional construction follows from
\eqref{eq:conditional-label-sde-app}; the two marginals use the same
Brownian motions, rather than a change of measure.

Let $\mathcal L$ be the sigma-field of all label paths. Initial enlargement
by $\mathcal L$ preserves Brownian motion because these paths are
independent of $(B_k)$. Conditional on $\mathcal L$, the label coefficients
are deterministic, piecewise constant functions of time. We write $\E_B$
for this conditional expectation. Conservation of migration and
$\sum_kn_k^{(r)}=2$ give, by stopping and then Fatou's lemma,
\begin{equation}\label{eq:conditional-label-mass}
 \E_B\sum_kX_k^{(r)}(s)
 \le\sum_kz_k+M_1s/h.
\end{equation}
Since $a(x)\le M_1x$, the conditional quadratic-variation integrals are
finite on bounded time intervals. This also justifies the martingale
expectations below, for every finite nonnegative $z$.

Put $D_k=X_k^{(1)}-X_k^{(0)}$ and $m_k(s)=\E_B|D_k(s)|$.
The estimate
\[
 h^{-1}\bigl|\sqrt{a(x)}-\sqrt{a(y)}\bigr|^2
 \le (M_1/h)|x-y|
\]
implies that the local time of $D_k$ at zero vanishes, by the usual
Yamada--Watanabe approximation to Tanaka's formula. In the label drift,
write
\[
 \begin{aligned}
 n_k^{(1)}a'(X_k^{(1)})-n_k^{(0)}a'(X_k^{(0)})
 ={}&n_k^{(1)}[a'(X_k^{(1)})-a'(X_k^{(0)})]\\
 &+(n_k^{(1)}-n_k^{(0)})a'(X_k^{(0)}).
 \end{aligned}
\]
After multiplication by $\operatorname{sgn}(D_k)$, the first term is
nonpositive because $a'$ is decreasing. The absolute value of the second
is bounded by
\[
 M_1\1_{\{s<\sigma_h\}}
       (\1_{\{J_s^{(0)}=k\}}+\1_{\{J_s^{(1)}=k\}}).
\]
The off-diagonal entries of $Q_h$ are nonnegative. Tanaka's formula
therefore gives the coordinatewise differential inequality
\[
 dm_k(s)\le (Q_hm(s))_k\,\dd s
 +\frac{M_1}{2h}\1_{\{s<\sigma_h\}}
       (\1_{\{J_s^{(0)}=k\}}+\1_{\{J_s^{(1)}=k\}})\,\dd s,
 \qquad m_k(0)=0,
\]
in the integrated distributional sense. Variation of constants with the
positive migration semigroup yields
\begin{equation}\label{eq:conditional-state-heat-bound}
 m_k(s)\le\frac{M_1}{2h}\int_0^s\1_{\{r<\sigma_h\}}
 \bigl[p_{s-r}^h(J_r^{(0)},k)+p_{s-r}^h(J_r^{(1)},k)\bigr]\,\dd r.
\end{equation}
The right side is independent of the entire path of $I$. This fact is
essential when the weight is compared below. Stopping, using
\eqref{eq:conditional-label-mass}, and passing through the Tanaka
approximations justifies the integrated inequality without height cutoffs.

\subsection{Comparison of the killing weights}

For each state-label pair set
\[
 R_t^{(r)}=\exp\left\{\frac1{2h}\int_0^t
 \1_{\{I_s=J_s^{(r)}\}}a''(X_{J_s^{(r)}}^{(r)}(s))\,\dd s\right\}.
\]
Both weights lie in $(0,1]$. Therefore
$|R_t^{(1)}-R_t^{(0)}|\le
 |\log R_t^{(1)}-\log R_t^{(0)}|$.
Write $q(s)=1+s^{-1/2}$ for $s>0$ and first suppose $d>0$.

Before $\sigma_h$, boundedness of $a''$ and independence of $I$ from the
coupled alternative labels give
\begin{align}
 B_t&:=\frac{M_2}{2h}\int_0^t
 \E\!\left[\1_{\{s<\sigma_h\}}
 (\1_{\{I_s=J_s^{(0)}\}}+\1_{\{I_s=J_s^{(1)}\}})\right]\dd s\notag\\
 &\le C M_2\int_0^t q(s)\Pp(\sigma_h>s)\,\dd s
 \le C_{\nu,T}\omega_{\log}(d),\qquad 0\le t\le T.
 \label{eq:weight-before-meeting}
\end{align}
Indeed, split the integral at $d^2$ and use
\eqref{eq:coupling-time-new}. The integral below $d^2$ is $O(d)$,
whereas the singular part above $d^2$ is bounded by
$Cd\int_{d^2}^T s^{-1}\,\dd s$ when $T>d^2$.

After $\sigma_h$, the alternative labels agree; denote their common value
by $J_s$. Since $|a''(x)-a''(y)|\le M_3|x-y|$, the remaining logarithm
difference is bounded in expectation by
\[
 A_t:=\frac{M_3}{2h}\int_0^t
 \E\!\left[\1_{\{\sigma_h\le s\}}
             \1_{\{I_s=J_s\}}|D_{J_s}(s)|\right]\dd s.
\]
Apply \eqref{eq:conditional-state-heat-bound} first. Its right side does
not depend on $I$, so conditional on the alternative label paths, the
indicator $\1_{\{I_s=J_s\}}$ can now be averaged as $p_s^h(i,J_s)$.
Using \eqref{eq:coupling-time-new} on this kernel and on each kernel in
\eqref{eq:conditional-state-heat-bound} gives
\begin{equation}\label{eq:weight-after-meeting}
 A_t\le C M_1M_3\int_0^t q(s)
       \int_0^s q(s-r)\Pp(\sigma_h>r)\,\dd r\,\dd s.
\end{equation}
The two factors $h$ from the heat kernels cancel the factor $h^{-2}$
from the weight and the state source. There is no remaining mesh factor.
Furthermore,
\[
 \int_0^s q(s-r)\Pp(\sigma_h>r)\,\dd r
 \le Cd\int_0^s\frac{1+(s-r)^{-1/2}}{\sqrt r}\,\dd r
 =Cd(2\sqrt s+\pi).
\]
The function $q(s)(2\sqrt s+\pi)$ is integrable on $(0,T]$.
Consequently $A_t\le C_{\nu,T}d$, and
\begin{equation}\label{eq:global-weight-modulus}
 \E|R_t^{(1)}-R_t^{(0)}|
 \le A_t+B_t\le C_{\nu,T}\omega_{\log}(d).
\end{equation}
All integrations are over strictly positive times up to null endpoints;
the displayed singularities are integrable as indicated.

\subsection{Terminal factors and completion of the proof}

Sum \eqref{eq:conditional-state-heat-bound} over $k$ and use the total
mass one of $p_s^h$. Averaging the labels and applying the meeting-time
estimate gives
\begin{equation}\label{eq:global-state-l1}
 h\E\sum_k|D_k(t)|
 \le M_1\E(t\wedge\sigma_h)
 \le C M_1d\sqrt t.
\end{equation}
For the Fourier test,
\[
 |F_h^\varphi(x)-F_h^\varphi(y)|
 \le h\|\varphi\|_\infty\sum_k|x_k-y_k|.
\]
Thus its expected state discrepancy is at most $C_{\nu,T,\varphi}d$.
Also \eqref{eq:label-distance-contract} gives
\begin{equation}\label{eq:terminal-label-modulus}
 \E|\varphi(\xi_{J_t^{(1)}})-\varphi(\xi_{J_t^{(0)}})|
 \le\Lip(\varphi)d.
\end{equation}

Use the two marginals of \eqref{eq:K-two-label} under this common
coupling. Since $0\le R^{(r)}\le1$ and $|F_h^\varphi|=1$,
\[
 \begin{aligned}
 |K_{ij}^{h,\nu}(t,z)-K_{ii}^{h,\nu}(t,z)|
 \le{}&\|\varphi\|_\infty^2\E|R_t^{(1)}-R_t^{(0)}|\\
 &+\|\varphi\|_\infty\Lip(\varphi)d\\
 &+\|\varphi\|_\infty^2
      \E|F_h^\varphi(X_t^{(1)})-F_h^\varphi(X_t^{(0)})|.
 \end{aligned}
\]
Equations \eqref{eq:global-weight-modulus}--\eqref{eq:terminal-label-modulus}
prove \eqref{eq:collision-bound-new} for $d>0$, uniformly in
$z\ge0$, $h$, and $0\le t\le T$. For $d=0$ use identical labels and
states. No estimate uniform in $\nu$ is asserted or needed: the mixed
defect is removed at fixed $\nu$ before the coefficient regularization is
removed.

\end{document}